\documentclass[12pt]{article}
\usepackage{latexsym,amsmath,amssymb}
\usepackage{amsthm,enumerate,soul}
\usepackage{graphicx}
\usepackage{placeins}
\usepackage{float}
\graphicspath{{figures/}}
\usepackage{tikz}
\usetikzlibrary{arrows.meta}
\usepackage{array}
\definecolor{mapred}{HTML}{B71C1C}
\definecolor{mapblue}{HTML}{0D47A1}
\definecolor{mapgreen}{HTML}{1B7A3D}
\definecolor{maphot}{HTML}{D97706}
\usepackage{xcolor}
\usepackage[colorlinks]{hyperref}
\usepackage[utf8]{inputenc}

\newenvironment{letteredlist}[1]{%
  \begin{enumerate}[({#1}.1)]%
  \renewcommand{\theenumi}{#1.\arabic{enumi}}%
}{\end{enumerate}}

\newfont{\bb}{msbm10 at 12pt}

\def\B{\hbox{\bb B}}
\def\R{\mathbb{R}}

\def\D{\hbox{\bb D}}
\def\N{\hbox{\bb N}}
\def\Z{\hbox{\bb Z}}

\def\G{\Gamma}
\def\g{\gamma}

\def\a{\alpha}
\def\be{\beta}
\def\de{\delta}
\def\S{\Sigma}
\def\cR{\mathcal{R}}
\def\l{{\lambda}}
\newcommand{\Past}{\mathcal{P}^*}
\def\esf{\mathbb{S}}
\newcommand{\desf}{d_{\esf ^3}}
\newcommand{\meta}[2]{\langle #1,#2 \rangle }

\newcommand{\set}[1]{\left\{#1\right\}}
\newcommand{\ba}{\mathbf{a}}
\newcommand{\bB}{\mathbf{b}}
\newcommand{\bx}{\mathbf{x}}
\newcommand{\by}{\mathbf{y}}
\newcommand{\bz}{\mathbf{z}}

\newcommand{\bk}{\mathbf{k}}
\newcommand{\bi}{\mathbf{i}}
\newcommand{\bj}{\mathbf{j}}
\newcommand{\bp}{\mathbf{p}}
\newcommand{\bq}{\mathbf{q}}
\newcommand{\bee}{\mathbf{e}}
\newif\ifrevisionnotes
\revisionnotesfalse 

\newtheorem{theorem}{Theorem}[section]
\newtheorem{lemma}[theorem]{Lemma}
\newtheorem{proposition}[theorem]{Proposition}
\newtheorem{remark}[theorem]{Remark}
\newtheorem{definition}[theorem]{Definition}
\newtheorem{conjecture}[theorem]{Conjecture}

\begin{document}

\begin{title}
{Genus two embedded minimal surfaces in $\esf^3$ with bidihedral
symmetry}
\end{title}

\begin{author}
{Jos\'e M. Espinar 
	and Joaqu\'in P\'erez}
\end{author}

\maketitle


\begin{abstract}
The isometry group of the Lawson minimal surface $\xi_{2,1}\subset \esf^3$ of genus two is isomorphic to $S_3\times D_4$, where $S_3$ is the permutation group of three elements and $D_4$ is the dihedral group of order $8$; it contains the {\it bidihedral} group $D_{4h}=\Z_2\times D_4$ as a subgroup of index $3$. We prove that, up to ambient isometry,  $\xi_{2,1}$ is the unique closed embedded minimal surface of genus two in $\esf^3$ invariant under the action of $D_{4h}$ described in Section~\ref{sec2.1}.

In genus two, the symmetry group we prescribe has smaller order than those in the characterizations by Kapouleas--Wiygul and by Kusner--L\"u--Wang, and our proof is of a different nature. Under $D_{4h}$-symmetry alone, the surface can no longer be cut a priori into geodesic quadrilaterals with prescribed vertices, so the uniqueness of the Plateau solution for a rigid contour is not available. Instead, the fundamental piece is only known to be bounded by three geodesics of reflective symmetry and one great circle arc, and the conjugate of this piece, doubled by a suitable reflection of $\esf^3$, is bounded by a right-angled geodesic pentagon; these pentagons form a genuinely two-parameter family $\mathcal P_{l,\omega}$.

The proof therefore consists of solving the Plateau problem $\Sigma _{l,\omega}$ for that whole family of right-angled geodesic pentagons $\mathcal P_{l,\omega}$, and then of showing that the surface closes up, i.e., the conjugate of $\Sigma _{l,\omega}$ is the doubled fundamental piece of an embedded genus-two minimal surface, precisely when two period conditions hold: $L(l,\omega)=\pi/2$ and, on the curve of parameters where this holds, $\Theta =0$.

We show that the first condition, $L(l,\omega)=\pi/2$, cuts out an analytic arc of parameters, and we prove
that along it the angle $\Theta$ is strictly increasing at each of its zeros; the Lawson surface provides the unique one. 
\par
\vspace{.2cm}
\begin{center}{\em Devoted to the memory of William H. Meeks III.}
	\end{center}
\end{abstract}


\section{Introduction}
The existence and classification of closed embedded minimal surfaces in compact three-manifolds is one of the classical themes of differential geometry, and the round three-sphere $\esf ^3$ remains one of its most subtle settings.

A foundational theorem of Almgren~\cite{alm3} states that every closed immersed minimal surface of genus zero in $\esf^3$ is a totally geodesic equator. In his seminal 1970 paper~\cite{la3}, Lawson developed the basic theory of compact minimal surfaces in $\esf^3$ and produced infinitely many embedded and immersed examples; in particular, he constructed a family $\xi_{m,k}\subset \esf^3$, $m,k\in \N$, of closed embedded minimal surfaces of genus $mk$. For $(m,k)=(1,1)$ one recovers the Clifford torus, whose uniqueness among embedded minimal tori in $\esf^3$ was proved by Brendle~\cite{bren1}. Another landmark is the solution by Marques and Neves~\cite{mane1} of the Willmore conjecture, which implies that among all closed minimal surfaces of positive genus in $\esf^3$ the Clifford torus has the smallest area.

The next case in complexity is the Lawson surface $\xi_{2,1}$ of genus two. It has a remarkably rich symmetry group inside $O(4)$, $\mbox{Iso}(\xi_{2,1})\cong S_3\times D_4 $, of order $48$. No explicit parametrization of $\xi_{2,1}$ is known and, at present, $\xi _{2,1}$ is the only closed embedded minimal surface of genus two in $\esf ^3$ that anybody has produced. This leads to the natural question:
\begin{quote}
Is $\xi_{2,1}$ the unique closed embedded minimal surface of genus two in $\esf^3$?
\end{quote}
The question is open, and uniqueness is known to fail in higher genus: Karcher, Pinkall and Sterling~\cite{kps1} combined tessellations of $\esf^3$ with conjugate surface techniques to construct further embedded examples of genera $3,5,6,7,11,17,19,73,601$, and Choe and Soret~\cite{cs16} and Bai, Wang and Wang~\cite{BWW21} produced more by related methods. Other mechanisms are available, typically in high genus: gluing and doubling (Kapouleas and Yang~\cite{kapya}, Kapouleas and McGrath~\cite{KaMcGr1}, Wiygul~\cite{Wiy20}, Kapouleas and Wiygul~\cite{KapWiy22}), equivariant min-max (Ketover~\cite{Ket16}), and extremal eigenvalue problems under symmetry constraints, which produce minimal immersions into spheres and free boundary minimal immersions into balls; see Takahashi~\cite{taka1}, El Soufi and Ilias~\cite{sl1}, Montiel and Ros~\cite{mro2}, Nadirashvili~\cite{na2}, Jakobson, Levitin, Nadirashvili, Nigam and Polterovich~\cite{jako}, Jakobson, Nadirashvili and Polterovich~\cite{jako1}, Cianci, Karpukhin and Medvedev~\cite{ckm1}, Petrides~\cite{ptr2}, Karpukhin, Petrides and Stern~\cite{kapeSt1}, and Karpukhin, Kusner, McGrath and Stern~\cite{KaKuMGSt}.

As for uniqueness, very little is known beyond genus $0$ and $1$. Kapouleas and Wiygul~\cite{KaWiy0} characterized the Lawson surfaces $\xi_{m,k}$ among closed embedded minimal surfaces in $\esf ^3$ by imposing both the genus and the full isometry group; later, Kusner, L\"u and Wang~\cite{kuluwa1} obtained an analogous characterization assuming invariance under certain index-two subgroups of $\mbox{Iso}(\xi_{m,k})$. Further rigidity properties of $\xi_{m,k}$ have recently been established by Kusner and Wang~\cite{KuWa26},
who proved that each $\xi_{m,k}$ is the unique Willmore
minimizer in its conformal class, up to M\"obius transformations,
and that $\xi_{g,1}$, $g\geq 2$, is strongly Willmore stable in
$\esf^n$ for every $n\geq 3$.
In relation to these uniqueness results, it is natural to ask how much of the symmetry can be dropped while keeping the topology. Motivated by the conjectural picture discussed in~\cite{KaKuMGSt}, one is led to the following Klein four-group formulation.

\begin{conjecture}[{reformulation of \cite[Conjecture~1.20(1)]{KaKuMGSt}}]
\label{conj1}
$\xi_{g,1}$ is the unique closed, embedded minimal surface $M$ of genus $g\geq 2$ in $\esf^3$ whose isometry group contains a Klein subgroup $\Z_2\times \Z_2=\langle \phi,\phi'\rangle$ generated by reflections $\phi,\phi'$ across respective orthogonal spheres $S,S'\subset \esf^3$, such that the closures $\Omega^+,\Omega^-=\phi(\Omega^+)$ of the components of $M\setminus S$ have genus zero, and all the boundary components of $\partial \Omega^+=\partial \Omega^-$ intersect the great circle $S\cap S'$.
\end{conjecture}

In this paper, we prove uniqueness of $\xi_{2,1}$ under bidihedral symmetry. We call a surface {\it $D_{4h}$-symmetric} when its isometry group contains the bidihedral group $D_{4h}=\Z _2\times D_4$ described in Section~\ref{sec2.1}.

\begin{theorem}\label{mainthm}
$\xi_{2,1}$ is the unique closed embedded $D_{4h}$-symmetric minimal surface of genus two in $\esf ^3$, up to ambient isometry.
\end{theorem}

Kapouleas and Wiygul~\cite{KaWiy0} assume the full isometry group,
of order $48$ in genus two, whereas Kusner, L\"u and Wang~\cite{kuluwa1} assume
invariance under three different index-two subgroups, of order $24$. In both cases the assumed
symmetries prescribe the boundary contour of a fundamental piece, and
the classification reduces to the uniqueness of the solution of one
single Plateau problem. The bidihedral group has order $16$ and does
not prescribe that contour: it leaves two free parameters. The
difficulties created by a variable contour are precisely the ones
discussed in \cite[Remark~4.6]{KaWiy0} and
\cite[Remark~4.3]{kuluwa1}. Very recently, Karpukhin and Schulz~\cite{kash1} proved that, for every $k\geq3$, any closed, embedded minimal surface of genus $k-1$ in $\mathbb S^3$
which is invariant under a certain index-two subgroup
 of the full symmetry
group of $\xi_{k-1,1}$ has Morse index $2k+1$ and nullity $6$. This nullity value implies infinitesimal uniqueness of $\xi_{k-1,1}$, and the authors point out that global uniqueness under this symmetry group remains open. In the genus-two case, their subgroup and the bidihedral group $D_{4h}$ considered here are distinct
and non-comparable subgroups of $\operatorname{Iso}(\xi_{2,1})$. The Karpukhin--Schulz subgroup is not among the index-two subgroups treated in~\cite{kuluwa1}.

Let us describe the proof of Theorem~\ref{mainthm}. Let $\Sigma^*$ be a closed embedded
$D_{4h}$-symmetric minimal surface of genus two. The symmetries of $D_{4h}$ divide $\Sigma ^*$ into sixteen congruent copies of a
fundamental disk $\mathcal F^*$, whose boundary consists of three arcs
$\de ^*,\be ^*,\a ^*$ along which $\Sigma ^*$ meets three distinct spheres of reflective symmetry orthogonally, and of one arc $\g ^*$ of a great circle
contained in $\Sigma ^*$ (Proposition~\ref{lem3.2}). Our first task is
to prove that these three arcs are short, which is the content of Lemma~\ref{EstimatesN}.

Conjugation exchanges arcs of reflective symmetry with geodesics and
preserves angles. Hence the conjugate of the doubled disk
$\mathcal F^*\cup \mathcal R^*_+(\mathcal F^*)$, where $\mathcal R^*_+$ is the rotation 
of angle $\pi$ about the great circle containing $\gamma^*$, is a symmetric minimal disk
bounded by a geodesic pentagon all of whose five angles are right. In
Section~\ref{SectPlw} we construct the required pentagons in a
two-parameter family $\mathcal P_{l,\omega}$, where $l$ is the common
length of the two edges issuing from one distinguished vertex and
$\omega$ is the angle at which the next edge leaves the totally
geodesic two-sphere that contains them. The bounds of Lemma~\ref{EstimatesN} are the first step towards identifying that contour as one of the $\mathcal P_{l,\omega}$ with $(l,\omega)\in\mathfrak C_1=(0,\pi/2)^2$ (Proposition~\ref{conjugateContourC1}).

Conversely, for each $(l,\omega )\in \mathfrak C_1$ we solve in
Section~\ref{SectPlateau} the Plateau problem with boundary
$\mathcal P_{l,\omega}$. Its solution $\Sigma_{l,\omega}$ is a graph, and it is the only compact minimal
surface with boundary $\mathcal P_{l,\omega}$ inside the convex polyhedron spanned by the pentagon
(Theorem~\ref{thm3.30}); it also depends analytically on the two
parameters (Proposition~\ref{analyticdependence}). This last uniqueness identifies the conjugate
of the doubled disk of $\Sigma ^*$ with one of the $\Sigma_{l,\omega}$
(Proposition~\ref{candidatePlateauIdentification}). We are thus left
with the converse question: for which parameters does the conjugate
surface $\Sigma^*_{l,\omega}$ close up, by repeated Schwarz reflection,
into a closed surface of genus two? Two periods must vanish. The symmetry
arc $\g_{l,\omega}$ of $\Sigma_{l,\omega}$, which corresponds to $\g^*$, must have length $L(l,\omega )=\pi/2$. Once this condition is met, 
a second period, expressed by the vanishing of a signed 
angle $\Theta$, ensures that the reflection sphere containing 
the arc corresponding to $\be^*$ coincides with the 
corresponding mirror of the prescribed $D_{4h}$-configuration. 
We call these two conditions the closing equations, and Theorem~\ref{mainthm} amounts to the assertion that they have exactly one solution.

\begin{figure}[!ht]
\centering
\resizebox{0.62\textwidth}{!}{%
\begin{tikzpicture}[
 font=\fontsize{9}{11}\selectfont,
 box/.style={rounded corners=3pt,draw,text width=2.75cm,minimum height=1cm,align=center,inner sep=5pt,line width=.7pt},
 arr/.style={-{Latex[length=2mm]},line width=.8pt,mapblue!85!black,shorten >=2pt,shorten <=2pt},
 lab/.style={fill=white,inner sep=2pt,font=\fontsize{8}{10}\selectfont,align=center},
 conclusion/.style={-{Latex[length=2mm]},line width=1pt,mapred,dashed,shorten >=2pt,shorten <=2pt}]
\def\RoadmapRadius{4.75}
\node[box,fill=mapred!9,draw=mapred] (S) at (90:\RoadmapRadius)
 {$\Sigma^*$\\closed, embedded\\genus two, $D_{4h}$ symmetry};
\node[box,fill=mapred!9,draw=mapred] (F) at (38.6:\RoadmapRadius)
 {$\mathcal F^*$\\fundamental disk\\Section~\ref{SectAnti}};
\node[box,fill=mapblue!9,draw=mapblue] (Fc) at (-12.9:\RoadmapRadius)
 {$\mathcal F$\\conjugate disk};
\node[box,fill=mapblue!9,draw=mapblue] (D) at (-64.3:\RoadmapRadius)
 {$\mathcal F\cup\mathcal R_2(\mathcal F)$\\ right-angled\\geodesic pentagon};
\node[box,fill=mapgreen!11,draw=mapgreen] (P) at (-115.7:\RoadmapRadius)
 {$\mathcal P_{l,\omega}$\\$(l,\omega)\in\mathfrak C_1$\\Section~\ref{SectPlw}};
\node[box,fill=mapgreen!11,draw=mapgreen] (Sig) at (-167.1:\RoadmapRadius)
 {$\Sigma_{l,\omega}$, $\partial \Sigma_{l,\omega} = \mathcal P_{l,\omega}$\\Plateau disk\\Section~\ref{SectPlateau}};
\node[box,fill=maphot!16,draw=maphot,line width=1pt] (C) at (141.4:\RoadmapRadius)
 {\textbf{Closing equations}\\$L=\pi/2,\quad\Theta=0$\\Sections~\ref{secConjugacy} and~\ref{secLgamma}};
\node[align=center,text=mapred,font=\fontsize{11}{14}\selectfont] at (0,.25)
 {$\boldsymbol{\Sigma^*\cong\xi_{2,1}}$\\[3pt]\fontsize{9}{11}\selectfont Theorem~\ref{mainthm}};
\draw[arr] (S) to[bend left=22] node[lab] {symmetry} (F);
\draw[arr] (F) to[bend left=22] node[lab] {conjugation} (Fc);
\draw[arr] (Fc) to[bend left=22] node[lab] {$\mathcal R_2$-reflection} (D);
\draw[arr] (D) to[bend left=22] node[lab,below=5pt] {$l<\pi/2$\\Proposition~\ref{conjugateContourC1}} (P);
\draw[arr] (P) to[bend left=22] node[lab] {Plateau identification\\Proposition~\ref{candidatePlateauIdentification}} (Sig);
\draw[arr] (Sig) to[bend left=22] node[lab] {conjugation\\and periods} (C);
\draw[conclusion] (C) to[bend left=22] (S);
\node[lab,text=mapred] at (-3.2,4.95) {unique zero\\Section~\ref{secuniq}};
\end{tikzpicture}%
}
\caption{The argument, read clockwise. Red: the symmetries
cut the surface into fundamental disks. Blue: conjugation and reflection
produce the pentagonal contour. Green: Proposition~\ref{conjugateContourC1} places the parameters of the contour in
$\mathfrak C_1$, and Plateau uniqueness identifies $\mathcal F\cup\mathcal R_2(\mathcal F)$ with $\Sigma_{l,\omega}$.
Amber: conjugating back gives the two closing equations. The dashed arrow
is the uniqueness step; the Lawson surface supplies a solution. The labels
on the nodes and arrows indicate the sections and propositions used.}
\label{roadmap}
\end{figure}
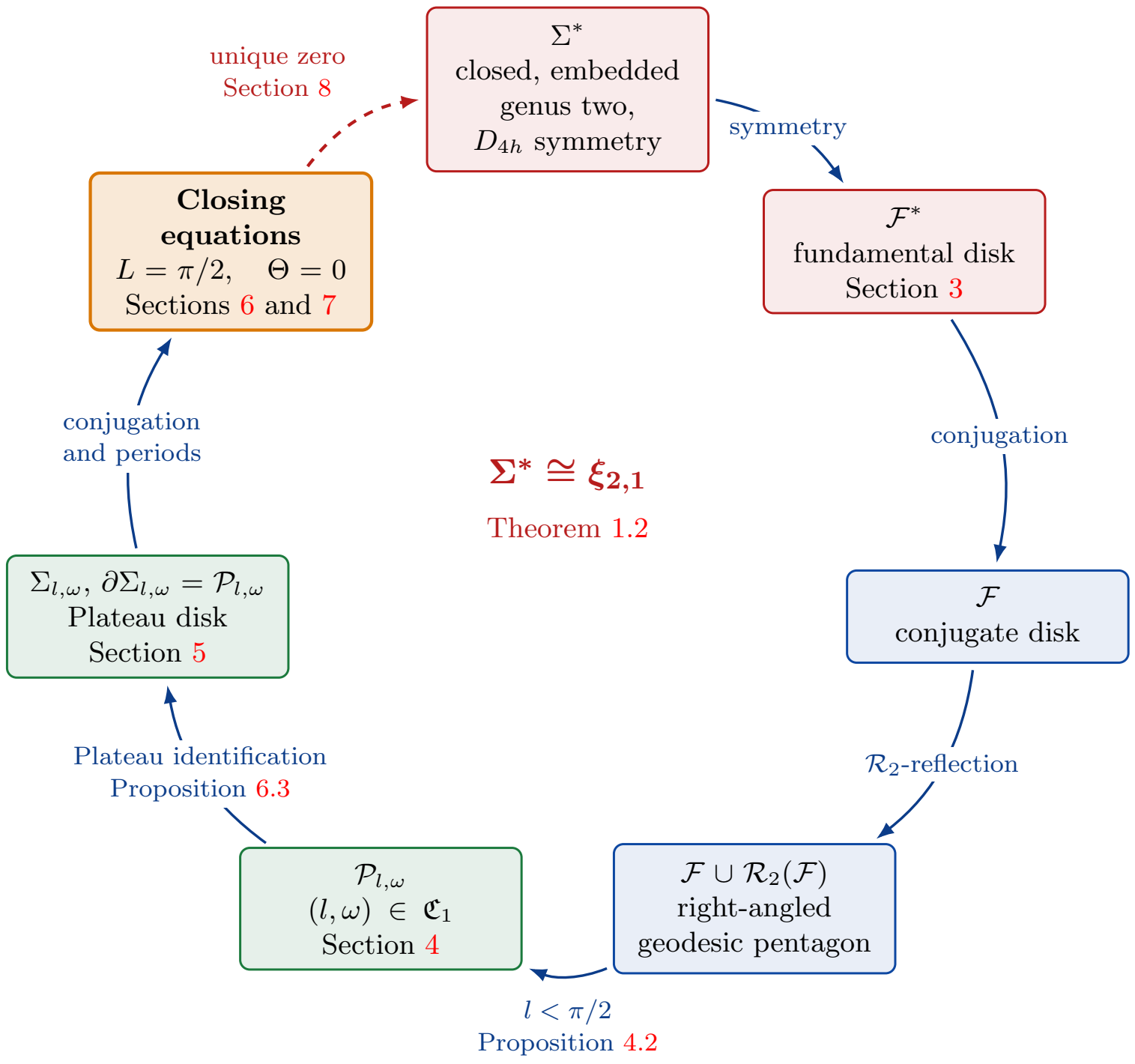

The Lawson surface provides one such solution. To see that there are no others we
first show that a closing parameter must satisfy $l+\omega >\pi/2$
(Lemma~\ref{reduceT-}); we write $\mathfrak T^+$ for this half of the
square. On $\mathfrak T^+$ the equation $L=\pi/2$ defines an analytic
arc, which we parametrize by $\tau$, and it remains to see that
$\Theta$ has a single zero along it. We prove that
$\dot \Theta >0$ at every zero of $\Theta$; for this, three ingredients enter. At a zero of $\Theta$ the
conjugate surface does close up, and it does so into an embedded
surface of genus two (Theorem~\ref{thmEmbeddedClosing}); this feeds
back into the geometry of the contour and bounds from below the rotation of the unit normal to
$\Sigma_{l,\omega}$ along the arc $\a_+$ (Lemma~\ref{normalcierre}).
Next, the derivative $\dot \Theta$ is computed from the
variation of the area $\mathcal A$ of $\Sigma_{l,\omega}$ by the identity
$\dot{\mathcal A}=-\Phi \, \dot \Theta$, where $\Phi >0$ at a closing
parameter. Finally, two helicoidal barriers, with axes \(\de_+\) and \(\be_+\), bound the Jacobi field and the area variation in a suitable direction. This yields
\(\dot\Theta>0\), and hence the uniqueness of the zero of \(\Theta\),
which completes the proof of Theorem~\ref{mainthm} in Section~\ref{secuniq}. Figure~\ref{roadmap} summarizes the logical structure of the argument.

\FloatBarrier
\section{Preliminaries}\label{SectPreliminaries}

In this section we fix the notation and basic properties used throughout the paper. We use the model $\esf ^3 = \set{ \bp = (p_1 ,p_2 ,p_3 ,p_4) \in \R^4 \, | \, \, \meta{\bp}{\bp} =1 }$ with the round metric induced by the Euclidean product $\langle \cdot ,\cdot \rangle$ of $\R^4$, and set
\[
{\bf e}=(1,0,0,0), \ {\bf i}=(0,1,0,0), \ {\bf j}=(0,0,1,0), \ {\bf k}=(0,0,0,1).
\]

Given ${\bf p}, {\bf q} \in \esf ^3$, the spherical distance $d_{\esf^3}(\bp,\bq)$ is given by $\cos d_{\esf^3}(\bp,\bq) = \meta{\bp}{\bq}$.
If $d_{\esf^3}(\bp,\bq)<\pi$, we denote by $[\bp , \bq]$ the minimizing geodesic segment joining $\bp$ and $\bq$ (end points are included), and by
$(\bp,\bq):=[\bp,\bq]\setminus\{\bp,\bq\}$
the corresponding open geodesic segment. Given $n$ ordered points ${\bf p}_1,\ldots ,{\bf p}_n\in \esf^3$ with $d_{\esf^3}({\bf p}_i,{\bf p}_{i+1})<\pi$ for each $i$ (for $i=n$ we set $i+1=1$), we denote by $[{\bf p}_1,\ldots ,{\bf p}_n]$
the closed geodesic polygon in $\esf^3$ with ordered vertices ${\bf p}_1,\ldots ,{\bf p}_n$. In the particular case that $n=3$ and the points ${\bf p}_1,{\bf p}_2,{\bf p}_3$ do not lie in the same great circle, we denote by $T({\bf p}_1,{\bf p}_2,{\bf p}_3)\subset \esf^3$ the spherical geodesic triangle with vertices at ${\bf p}_1,{\bf p}_2,{\bf p}_3$, i.e. the convex hull of $\{{\bf p}_1,{\bf p}_2,{\bf p}_3 \}$ (edges are included). Thus, $\partial T({\bf p}_1,{\bf p}_2,{\bf p}_3)=[{\bf p}_1,{\bf p}_2,{\bf p}_3]$.

We write $U\esf^3=\{({\bf p},{\bf v})\in\esf^3\times\esf^3:
\meta{{\bf p}}{{\bf v}}=0\}$ for the unit tangent bundle.
For ${\bf p}=(p_1,p_2,p_3,p_4)$, we also use the coordinate names
$(p_e,p_i,p_j,p_k)=(p_1,p_2,p_3,p_4)$.
For a unit vector field $N$ along an immersion $X$, we identify the
section $p\mapsto(X(p),N(p))$ of $U\esf^3$ with its vector
component $N(p)\in\R^4$.

Given $({\bf p},{\bf v})\in U\esf^3$, let $\G=\G_{{\bf p},{\bf v}}=\mbox{Span}\{ {\bf p},{\bf v}\}\cap \esf^3$ be the great circle passing through ${\bf p}$ tangent to ${\bf v}$, parameterized by arc-length by
\begin{equation}
\label{circmax}
\G_{{\bf p},{\bf v}}(t)=\cos t \, {\bf p}+\sin t\, {\bf v}, \quad t\in \R/2\pi\Z.
\end{equation}

Let $({\bf q},{\bf w})\in U\esf^3$ be such that $\{ {\bf p},{\bf v},{\bf q},{\bf w}\}$ form an orthonormal basis of $\R^4$. Then,
the polar great circle $\G^{\perp}$ to $\G$ is
\[
\G^{\perp}=\{ \ba\in \esf^3\ | \ d_{\esf^3}(\ba,\bB)=\pi/2,\ \forall \bB\in \G\}=
\esf^3\cap \mbox{Span}\{ {\bf p},{\bf v}\}^{\perp}=\G_{{\bf q},{\bf w}},
\]
where $\perp$ denotes orthogonal complement in $(\R^4,\langle ,\rangle)$.

Let 
\begin{equation}
	\label{S2tg}
	\esf^2_{{\bf p},{\bf v}}:=\esf^3\cap \{ {\bf v}\}^{\perp}
\end{equation}
be the totally geodesic two-sphere in $\esf^3$ passing through ${\bf p}$ with normal vector ${\bf v}$ at ${\bf p}$. Thus, the tangent plane to $\esf^2_{{\bf p},{\bf v}}$ and its normal line (in $T_{\ba}\esf^3$) at any $\ba\in \esf^2_{{\bf p},{\bf v}}$ are 
\begin{equation}\label{TpS2tg}
T_{\ba}\esf^2_{{\bf p},{\bf v}}=[\mbox{Span}\{ \ba,{\bf v}\}]^{\perp},
\qquad 
T_{\ba}^{\perp}\esf^2_{{\bf p},{\bf v}}=\mbox{Span}\{ {\bf v}\}.
\end{equation}

Given ${\bf p}\in \esf^3$ and $d\in (0,\pi)$, 
\[
\B({\bf p},d) := \set{\bq \in \esf ^3 \ | \  d_{\esf ^3}(\bp , \bq) < d },
\quad 
(\text{resp. } \overline{\B}({\bf p},d) := \set{\bq \in \esf ^3 \ | \  d_{\esf ^3}(\bp , \bq) \leq d }),
\]
will stand for the open (resp. closed) geodesic ball in $\esf ^3$ centered at $\bp$ of radius $d$.

Given $j = 1,2,3,4$, we denote by $\Pi _j\subset \R^4$ the coordinate hyperplane $\set{x_j =0}$ and $\mathcal S _j $ the totally geodesic two-sphere in $\esf ^3$ associated to $\Pi_j$; i.e., $\mathcal S _j =\esf ^3 \cap \Pi _j $. We will also let 
$\B_j^+=\{ {\bf p}\in \esf^3\ | \ p_j>0\}$, $\B_j^-=\{ {\bf p}\in \esf^3\ | \ p_j< 0\}$ be the corresponding open hemispheres and $\overline{\B^+_j}, \overline{\B^-_j}$ their respective closures.

Consider the orthonormal basis of $T_{\bf k}\mathcal{S}_3=\mbox{Span}\{ {\bf k},{\bf j}\} ^{\perp}$ given by
\begin{equation}\label{vpm}
{\bf v}_ \pm =(\cos (\pi /4) , \pm \sin (\pi /4) , 0,0).
\end{equation}
 
For $j=1,\ldots ,4$, let $\mathcal{R}_j\colon \R^4\to \R^4$ be the Euclidean reflection with respect to $\Pi_j$, whose restriction to $\esf^3$ produces an orientation-reversing isometry of $\esf^3$ (also denoted by $\cR_j$). We also denote by $\cR^*_{\G}\colon \esf^3\to \esf^3$ the rotation of angle $\pi$ about a great circle $\G\subset \esf^3$, which is also an isometry of $\esf^3$.

\begin{figure}[!h]
	\begin{center}
		\includegraphics[height=5cm]{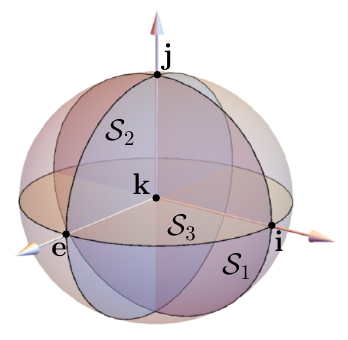}
		\caption{In the conformal model, the intersection of $\overline{\B_4^+}$ with the
			totally geodesic two-spheres $\mathcal{S}_1=\esf^3\cap \{{\bf e}\}^{\perp}$,
			$\mathcal{S}_2=\esf^3\cap \{ {\bf i}\}^{\perp}$, $\mathcal{S}_3
			=\esf^3\cap \{ {\bf j}\} ^{\perp}$. The boundary of $\overline{\B_4^+}$
			is $\mathcal{S}_4$.}
		\label{Fig1}
	\end{center}
\end{figure}

Our figures of objects in $\esf^3$ are drawn after the stereographic projection of $\esf^3\setminus \{ -{\bf k}\}$ from $-{\bf k}$ onto $\R^3$. This projection is conformal, and it maps ${\bf k}$ to the origin, $\mathcal{S}_4$ to the unit sphere and $\mathcal{S}_1,\mathcal{S}_2,\mathcal{S}_3$ to the coordinate planes (see Figure~\ref{Fig1}).

\subsection{Rotation Killing fields}\label{secKilling}
Let $\{{\bf p},{\bf v},{\bf q},{\bf w}\}$ be a positively oriented orthonormal basis of $\R^4$. For ${\bf a},{\bf b},{\bf c}\in \R^4$, we denote by ${\bf a}\wedge {\bf b}\wedge {\bf c}\in \R^4$ the vector defined by $\langle {\bf a}\wedge {\bf b}\wedge {\bf c},{\bf d}\rangle =\det ({\bf a},{\bf b},{\bf c},{\bf d})$ for every ${\bf d}\in \R^4$.

The rotations of $\R^4$ fixing $\mbox{Span}\{ {\bf p},{\bf v}\}$ pointwise are generated by the Killing vector field of $\R^4$
\begin{equation}\label{Krot1}
\mathbf{K}(\ba)=\langle {\bf w},\ba\rangle {\bf q} -\langle {\bf q},\ba\rangle {\bf w} = -\ba\wedge {\bf p}\wedge {\bf v},\quad
\forall \ba\in \R^4.
\end{equation}
Since $\langle \mathbf{K}(\ba),\ba\rangle=0$ for every $\ba\in\R^4$, $\mathbf{K}$ is tangent to $\esf^3$ and restricts to a Killing vector field on $\esf^3$, also denoted by $\mathbf{K}$.
For $({\bf p},{\bf v})$ as above we write $\mathbf{K}_{{\bf p},{\bf v}}$ for the
Killing field \eqref{Krot1}, that is, for the infinitesimal rotation about
the great circle $\G_{{\bf p},{\bf v}}$.
For instance, taking $({\bf q},{\bf w})=(\bee,\bk)$, so that $\{\bi,\bj,\bee,\bk\}$ is positively oriented, $\mathbf{K}_{\bi,\bj}(\ba)=\langle \bk,\ba\rangle \bee-\langle \bee,\ba\rangle \bk$.

\subsection{Minimal surfaces in $\esf ^3$}

Let $\Sigma\subset\esf^3$ be a connected minimal surface which is not totally geodesic, and let $N$ be a unit normal to $\Sigma$. The umbilic points of $\Sigma$ are the zeros of its Hopf differential, which is holomorphic; hence they are isolated~\cite[Lemmas~1.2 and~1.4]{la3}, and their number is finite if $\Sigma$ is closed. The index of each interior umbilic point $p$ of $\Sigma$ (i.e., the index of the principal directions field of $\Sigma$ around $p$) is negative, and this index equals the half-integer
\begin{equation}\label{index}
i(p)=\frac{2-n}{2}\leq 0,
\end{equation}
where $n=n(p)\in \N$, $n\geq 3$, is the number of local analytic arcs
crossing at $p$ in the equiangular system
$\Sigma\cap \esf^2_{p,N(p)}$. Indeed, if the Hopf differential has a zero of order $m\geq 0$ at an interior point $p$ of $\Sigma$, then the index of the principal directions field at $p$ is $-m/2$ (see~\cite{hf1}) and $\Sigma\cap \esf^2_{p,N(p)}$ consists locally of $m+2$ analytic arcs crossing at $p$~\cite[proof of Proposition~1.5 and Remark~1.7]{la3}; in particular, of two arcs if $p$ is not umbilic.

We use the following notion from~\cite{my2}.
\begin{definition}\label{def3.28}
{\rm 
A {\it Meeks--Yau type domain} is a compact Riemannian three-manifold $U$ with
boundary $\partial U$, such that $U$ can be embedded as a closed 
subdomain in another Riemannian manifold $\widetilde{U}$ and $\partial U$
consists of finitely many compact smooth surfaces with piecewise smooth boundary $S_1,\ldots,S_k$ with the following properties:
\begin{letteredlist}{A}
\item \label{list:mean-convex-1} Each $S_i$ is a $C^2$ surface whose mean curvature vector points into $U$ or vanishes. 
\item \label{list:mean-convex-2} Each $S_i$ is embedded in a smooth surface $\widetilde{S}_i$ in 
$\widetilde{U}$ where $\widetilde{S}_i\cap U=S_i$
and $\partial \widetilde{S}_i\subset \partial \widetilde{U}$.
\end{letteredlist}
}
\end{definition}

In what follows, we will denote by $\overline{\D}$ the closed unit disk in the plane, and by $\D$ its interior.
\begin{theorem}[Meeks--Yau~{\cite[Theorems~1 and~2]{my2}}]
	\label{thm3.29}
Given a Jordan curve $\mathcal{P}$ in the boundary of a 
Meeks--Yau type domain $U$, such that $\mathcal{P}$ is contractible in $U$,
there exists a branched minimal immersion 
$f\colon \overline{\D}\to U$
with boundary $f(\partial \D)=\mathcal{P}$, 
which is smooth in $\D$ and has minimal area among all such maps; in fact, $f$ is obtained in the proof of~\cite[Theorem~1]{my2} as a limit of least-area disks given by Morrey's theorem, so it has minimal area among all piecewise $C^1$ maps $\overline{\D}\to U$ whose restriction to $\partial \D$ is a monotone parameterization of $\mathcal{P}$. Furthermore:
\begin{enumerate}[1.]
\item Any area-minimizing branched minimal immersion as above is an embedding; in particular, it has no interior branch points.
\item Let $\Sigma=f(\overline{\D})$. Then, either $\Sigma \subset \partial U$ or
$\Sigma \cap \partial U=\mathcal{P}$. In the second alternative, the differential of $f$ does
not vanish at any point of $\partial \D$ around which $f$ is of class $C^1$ up to the
boundary; that is, $f$ has no boundary branch points there.
 \end{enumerate}
 \end{theorem}
 
When $\mathcal P$ is a geodesic polygon of $\esf^3$ with a right angle at each vertex, $f$ is real analytic in $\D$~\cite[Lemma~1.1]{la3} and analytic up to the open edges of $\mathcal P$~\cite[p.~342]{la3}. Consequently, if $\Sigma\cap\partial U=\mathcal P$, item~2 of Theorem~\ref{thm3.29} implies that $f$ has
no branch points on the open edges. Moreover, $\Sigma$ extends analytically across each open edge by rotation through angle $\pi$ about the great circle containing it~\cite[Proposition~3.1]{la3}. The behavior at the vertices, which is not covered by this argument, is addressed in Theorem~\ref{thm3.30}.

\subsubsection{Minimal helicoids}\label{SectHelicoid}

Let $\{ {\bf p},{\bf v}, {\bf q},{\bf w}\} $ be an 
orthonormal basis of $\R^4$, and $\l\in \R\setminus \{0\}$. We define the 
{\it helicoid $\mathcal{H}_{\l}$ with axis $\G_{{\bf p},{\bf v}}$ and pitch $\l$} as the 
surface in $\esf^3$ obtained after rotating a great circle orthogonal to $\G_{{\bf p},{\bf v}}$ at constant speed $\l$ along $\G_{{\bf p},{\bf v}}$; i.e. 
$\mathcal{H}_{\l}$ is parameterized by
\[
\mathcal{H}_{\l}(s,t)=\cos s\, \G_{{\bf p},{\bf v}}(t)+\sin s\left( \cos (\l t)\, {\bf q}+\sin (\l t)\, {\bf w}\right),\qquad (s,t)\in [-\pi,\pi)\times \R.
\]

For every value of $\l$, $\mathcal{H}_{\l}$ is clearly an immersion. The {\it rules} of $\mathcal{H}_{\l}$ are the great circles $\mathcal{H}_{\l}([-\pi,\pi)\times 
\{ t\})$. $\mathcal{H}_{\l}$ is minimal, because the rotation of angle $\pi$ about every rule leaves $\mathcal{H}_{\l}$ invariant and reverses its mean curvature vector.

\subsubsection{The Lawson minimal surface of genus 2}\label{SectLawsonP}

\begin{figure}[!h]
\begin{center}
\includegraphics[height=6cm]{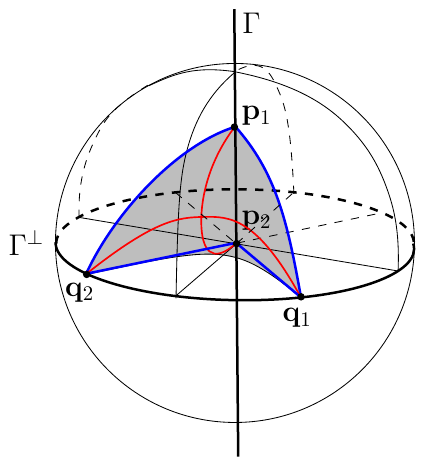}
\caption{The gray disk $\mathcal{D}_{\mathcal{L}}$ produces the Lawson surface $\xi_{2,1}$ after Schwarz reflection in the blue geodesic arcs. The red arcs are geodesics in $\mathcal{D}_{\mathcal{L}}$ of reflective symmetry.}
\label{Lawson1}
\end{center}
\end{figure}

To introduce $\xi_{2,1}$, Lawson used the following construction~\cite[Section~6]{la3}: consider two points ${\bf p}_1,{\bf p}_2$ at distance $\pi/3$ along a great circle $\G\subset \esf^3$ and other two points ${\bf q}_1,{\bf q}_2$ at distance $\pi/2$ along the polar great circle $\G^{\perp}$. Let  $[{\bf p}_1,{\bf q}_1,{\bf p}_2,{\bf q}_2]\subset \esf^3$ be the geodesic quadrilateral whose (ordered) vertices are ${\bf p}_1,{\bf q}_1,{\bf p}_2,{\bf q}_2$. Lawson's construction uses an embedded least-area disk $\mathcal D_{\mathcal L}$ in the spherical convex hull of these vertices, with boundary $\partial\mathcal D_{\mathcal L} =[{\bf p}_1,{\bf q}_1,{\bf p}_2,{\bf q}_2]$; 
see Figure~\ref{Lawson1}.

$\mathcal{D}_{\mathcal{L}}$ is a fundamental piece of the Lawson surface $\xi_{2,1}$. This means that one can rotate $\mathcal{D}_{\mathcal{L}}$ by angle $\pi$ about each of its geodesic boundary arcs and iterate this process to obtain a closed, orientable, embedded minimal surface $\xi_{2,1}\subset \esf^3$ of genus 2~\cite[Proposition~6.1]{la3}.

\subsubsection{Conjugation of minimal surfaces in $\esf^3$}\label{secConjugation}

We recall the properties of conjugate minimal surfaces in $\esf^3$~\cite{la3} that we use. Let $\psi\colon \Sigma\looparrowright \esf^3$ be a minimal immersion of a simply connected surface, with induced metric $g$ and shape operator $A$. A minimal immersion $\psi^*\colon \Sigma\looparrowright \esf^3$ is {\it conjugate} to $\psi$ if it induces the same metric $g$ on $\Sigma$ and its shape operator is $J\circ A$, where $J$ is the rotation of angle $\pi/2$ in the tangent planes of $(\Sigma,g)$; see~\cite[Section~13]{la3} and~\cite[p.~172]{kps1}. The conjugate immersion $\psi^*$ exists and is unique up to ambient isometries of $\esf^3$, and $\psi$ (with the opposite unit normal) is in turn conjugate to $\psi^*$~\cite[Theorem~8 and Section~13]{la3}. As $|J\circ A|=|A|$, both immersions have the same umbilic points.

\begin{proposition}[Lawson~\cite{la3}, Karcher--Pinkall--Sterling~\cite{kps1}]\label{PropLawson}
Let $\psi,\psi^*\colon \Sigma\looparrowright \esf^3$ be two conjugate minimal immersions of a compact, simply connected surface with piecewise smooth boundary $\partial \S$, and let $\g\subset \partial \Sigma$ be an analytic arc. Then:
\begin{enumerate}
\item  $\psi(\g)$ is a great circle arc (equivalently, $\psi$ can be minimally extended by $\pi$-rotation in $\esf^3$ about $\psi(\g)$) if and only if $\psi^*(\g)$ is a geodesic of reflective symmetry (i.e. $\psi^*(\g)$ lies in a totally geodesic two-sphere $S^*\subset \esf^3$ and $\psi^*$ can be minimally extended by reflection across $S^*$).

\item Suppose $\psi(\g)$ is a great circle arc parameterized by arc-length by $t\in [0,L]$, $L>0$. Let $S,S^*\subset \esf^3$ be the totally geodesic two-spheres of $\esf^3$ determined by 
\begin{itemize}
\item $S$ passes through $\g(0)$ and is tangent to $\psi(\Sigma)$ at $\g(0)$. 
\item $\psi^*(\g)\subset S^*$.
\end{itemize}
Given $t\in [0,L]$, let $\rho(t)$ be the oriented angle at $\g(t)$ between the tangent plane to $\psi(\Sigma)$ and that of $S$, chosen continuous with $\rho(0)=0$. Then, $\rho'(t)=\kappa^*(t)$, where $\kappa^*$ is the geodesic curvature of $\psi^*(\gamma)$ in $S^*$ with respect to a suitable choice of the unit normal of $\psi^*(\g)$ in $S^*$. In particular, the angle turned by the unit normal $N$ to $\psi$ along $\g$ is the integral of the geodesic curvature of
$\psi^*(\g)$:
\begin{equation}\label{rhokappa}
\rho(L)=\int_0^L\kappa^*(t)\, dt.
\end{equation}
Moreover, $|\rho'(t)|$ is the absolute value of the principal curvatures of $\psi$ at $\g(t)$; hence $\rho'$ vanishes exactly at the umbilic points of $\psi$ on $\g$.
\end{enumerate}
\end{proposition}

Item~1 is~\cite[Proposition~13.1]{la3}. Item~2 is the identity
$\kappa_i=\alpha_i'$ of~\cite[p.~173]{kps1}; it follows from the structure
equations~\cite[(13.1)--(13.2)]{la3} by the computation in the proof of~\cite[Lemma~14.1]{la3}, carried out with (13.1*) in place of (14.3)
(compare~\cite[(14.5)]{la3}). The last assertion of item~2 holds because $\psi(\g)$ is an asymptotic line of the minimal immersion $\psi$, so that the principal curvatures of $\psi$ at $\g(t)$ are $\pm |(N\circ\g)'(t)|=\pm\rho'(t)$; compare~\cite[Lemma~14.2]{la3}.

Note that if $c_{i-1},c_{i}$ are two consecutive great circle arcs in $\psi (\partial\Sigma)$ meeting orthogonally at $c_i(0)$ and parameterized by arc-length so that $c_{i-1}(L_{i-1})=c_{i}(0)$ (here $L_{i-1}$ is the length of $c_{i-1}$), then: \begin{letteredlist}{B}
\item \label{list:lawson-frame-1} $\{ c_i(0),c_i'(0)\}$ is an orthonormal basis of the 2-plane in $\R^4$ whose intersection with $\esf^3$ is the great circle $\G_{c_i}$ that contains $c_i$.
	
\item \label{list:lawson-frame-2}  $\{ c_i'(0),c_{i-1}'(L_{i-1})\}$ is an orthonormal basis of $T_{c_i(0)}\psi (\Sigma)$.
	
\item  \label{4.C} $\{ c_{i-1}'(L_{i-1}),N(c_i(0))\}$ is an orthonormal basis of the 2-plane in $\R^4$ whose intersection with $\esf^3$ is the great circle $\G_{c_i}^{\perp}$ polar to $\G_{c_i}$, i.e., 
\[
\{ c_i(0),c_i'(0), \pm c_{i-1}'(L_{i-1}),N(c_i(0))\}
\]
is an orthonormal basis of $\R^4$; here, the sign of the third vector will be chosen to ensure that the basis is positive with respect to the orientation given by $\{ {\bf e},{\bf i},{\bf j}, {\bf k}\}$. 
	
\item \label{4.D} $N\in \mbox{Span}\{ c_{i-1}'(L_{i-1}),N(c_i(0))\}$ along the entire arc $c_i$. 
\end{letteredlist}

\subsection{The bidihedral group $D_{4h}$ as a subgroup of $O(4)$} \label{sec2.1}

As an index-three subgroup of $S_3\times D_4$ inside $O(4)$, the {\it bidihedral group} $D_{4h}$ of order $16$ can be seen (uniquely up to conjugacy) as the subgroup generated by the following isometries:
\begin{letteredlist}{C}
\item \label{list:bidihedral-symmetries-1} $\mathcal{R}_1$:  the reflection with respect to $\mathcal S_1$ (order 2).
\item \label{list:bidihedral-symmetries-2} $\mathcal{R}_4$:  the reflection with respect to $\mathcal S_4$ (order 2).
\item \label{list:bidihedral-symmetries-3}  $\mathcal{R}^*_+$: the rotation of angle $\pi$ about 
$\G_{{\bf k},{\bf v}_+}=\set{ x_1=x_2, \, x_3 =0}$ (order 2).
\end{letteredlist}

Observe that the rotation $\mathcal{R}^*_-$ of angle $\pi$ about 
$\G_{{\bf k},{\bf v}_-}=\set{ x_1=-x_2, \, x_3 =0}$ and the reflection 
$\mathcal{R}_2$ with respect to $\mathcal S_2$ can be respectively expressed as
\[
\mathcal{R}^*_-=\mathcal{R}_1\circ \mathcal{R}_+^*\circ \mathcal{R}_1,
\quad 
\mathcal{R}_2=\mathcal{R}_-^*\circ \mathcal{R}_1\circ \mathcal{R}_-^*.
\]
The group generated by $\{\mathcal{R}_1,\mathcal{R}^*_+\}$ is isomorphic to the dihedral group $D_4$ of $8$ elements and it is the index-two subgroup of $D_{4h}$ consisting of those isometries that preserve $\B_4^+$.
The isometry $\mathcal{R}_4$ interchanges $\B_4^-$ and $\B_4^+$, and so, $D_{4h} = \Z _2\times D_4$.

\begin{definition}
{\rm 
A (connected) surface $M\subset \esf^3$ is called {\it $D_{4h}$-symmetric} if, after an ambient isometry, it is invariant under the three isometries	{\rm (C.1)--(C.3)}.
}
\end{definition}

\section{The fundamental piece of a $D_{4h}$-symmetric minimal surface of genus two}
\label{SectAnti}
Throughout this section, $\Sigma ^* \subset \esf ^3$ will denote a closed, $D_{4h}$-symmetric, embedded minimal surface of genus two. Up to an isometry of $\esf^3$, we can assume that $D_{4h}$ is the group introduced in Section~\ref{sec2.1} and use the notation there. Let $N^*\colon \Sigma ^* \to U\esf^3$ be a unit normal for $\Sigma ^*$.

By the $\mathcal R_j$-invariance, $j\in\set{1,2,4}$, and the $\mathcal R^*_+$-invariance of $\Sigma^*$, the spheres $\mathcal S_1,\mathcal S_2,\mathcal S_3,\mathcal S_4$ divide $\Sigma^*$ into sixteen congruent pieces (a priori not necessarily connected). We will show that each of them is a disk, and describe its boundary and umbilic points.

Observe that: 
\begin{letteredlist}{D}
\item \label{C1}
Let $j\in \{ 1,2,4\}$. As $\Sigma ^*$ is $\mathcal{R}_j$-invariant, $\Sigma^*$ intersects
$\mathcal{S}_j$ orthogonally, each regular arc $\Lambda$ of $\Sigma ^*\cap
\mathcal S _j $ is a geodesic and a line of curvature of $\Sigma ^*$. 
Moreover, $N^*|_{\Lambda }$ coincides (up to choosing the correct orientation)
with the normal of $\Lambda $ as a curve in $\mathcal S _j$, 
and the absolute value of the geodesic curvature of $\Lambda $ in $\mathcal S_j$
agrees with the absolute value of the principal curvature of $\Lambda$ in 
$\Sigma ^*$. Also, since the normal $N^*$ is tangent to $\mathcal S_j$ along
$\Lambda$, two regular arcs of $\Sigma ^* \cap \mathcal S _j $ cannot intersect. 

\item \label{C2} Since $\Sigma ^*$ intersects $\mathcal{S}_1$ and $\mathcal{S}_2$ orthogonally and $\mathcal{S}_1\cap \mathcal{S}_2=\G_{{\bf j},{\bf k}}$, we have that at each intersection point of $\Sigma ^* \cap \Gamma _{{\bf j}, {\bf k}}$, $\Sigma ^*$ is orthogonal to $\Gamma _{{\bf j}, {\bf k}}$. Since $\Sigma^*$ is $\mathcal{R}_4$-invariant, we conclude that $\pm {\bf j}\notin\Sigma^*$.

\item \label{C3} Let $p\in\Sigma^*$ be a point lying on two of the spheres $\mathcal S_1,\mathcal S_2,\mathcal S_4$. By~(\ref{C2}), $p\neq\pm\bj$, so $p$ lies on exactly two of them. As these two spheres are orthogonal to each other and to $\Sigma^*$, their unit normals at $p$ span $T_p\Sigma^*$. Therefore, $\Sigma^*$ is orthogonal at $p$ to the great circle where the two spheres meet. Hence there are finitely many such points, and around each of them the two spheres divide $\Sigma^*$ into four sectors of angle $\pi/2$.
\end{letteredlist}

\begin{lemma}\label{lema3.1}

$\G_{{\bf k},{\bf v}_{\pm}}\subset \Sigma ^*$.
\end{lemma}
\begin{proof}
We do it for $\G_{\bf k,{\bf v}_+}$ (for $\G_{\bf k,{\bf v}_-}$ is analogous). As $\Sigma ^*$ is $\mathcal{R}^*_+$-invariant, then either $\G_{\bf k,{\bf v}_+}\subset \Sigma^*$ (equivalently, $\mathcal{R}^*_+$ induces on $\Sigma ^*$ an orientation-reversing isometry) or $\G_{\bf k,{\bf v}_+}$ intersects orthogonally $\Sigma ^*$ ($\mathcal{R}^*_+$ induces on $\Sigma ^*$ an orientation-preserving isometry). If $\bk\in\Sigma^*$, then $T_{\bk}\Sigma^*=\mbox{Span}\{\bee,\bi\}$ by~(\ref{C3}), which contains ${\bf v}_+$, so the second alternative cannot hold. Therefore, it suffices to show that $\bk \in\Sigma ^*$.

Let $O=\overline{\B_1^+}\cap\overline{\B_2^+}\cap\overline{\B_4^+}$ and $P=\Sigma^*\cap O$.
By~(\ref{C1}), $\Sigma^*$ is transversal to $\mathcal S_1,\mathcal S_2,\mathcal S_4$. Hence $P$
is a compact surface with piecewise smooth boundary $\partial P$, whose regular arcs are geodesics of
$\Sigma^*$ and whose vertices are the points of $\Sigma^*\cap O$ lying on two of these spheres,
that is, on $\G_{\bj,\bk}$, $\G_{\bi,\bj}$ or $\G_{\bee,\bj}$. By~(\ref{C3}),
$\partial P$ has finitely many vertices, and the exterior angle of $P$ at each
of them is $\pi/2$. Observe that the eight images of $P$ by the group generated by
$\mathcal R_1,\mathcal R_2,\mathcal R_4$ cover $\Sigma^*$ and overlap only along boundary arcs.

Let $\mathcal{V}$ be the set of vertices of $\partial P$. Applying Gauss--Bonnet to $P$ (see the proof of Theorem 11 in Ros-Vergasta~\cite{RoVe1995}), we get
\[
2\pi\chi(P)=-\frac{\pi}{2}+c\,\frac{\pi}{2},
\]
where $c := \# \mathcal V$ is the number of vertices of $\partial P$. In particular, $c$ is odd.

Since the rotation $\mathcal R^*_+(x_1,x_2,x_3,x_4)=(x_2,x_1,-x_3,x_4)$ preserves $O$ and
$\Sigma^*$, it induces an involution of $\mathcal{V}$. Observe that
$\mathcal R^*_+$ interchanges $\G_{\bi,\bj}\cap O$ with $\G_{\bee,\bj}\cap O$, and that $\bk$ is
its only fixed point in $\G_{\bj,\bk}\cap O$. As $c$ is odd, we deduce that $\bk$ is a vertex of
$\partial P$. Thus, $\bk\in\Sigma^*$ and so, $\G_{\bk,{\bf v}_+} \subset \Sigma ^*$.
\end{proof}

Since $\G_{\bf k,{\bf v}_+}\cup \G_{\bf k,{\bf v}_-}\subset \Sigma^*$ by
Lemma~\ref{lema3.1},
we have $T_{{\bf k}} \Sigma ^* =T_{\bf k}\mathcal S _3$ and we can fix the orientation $N^*$ such that 
\[
N^*({\bf k}) = - {\bf j}.
\]

\begin{figure}[!h]
\begin{center}
\includegraphics[height=6cm]{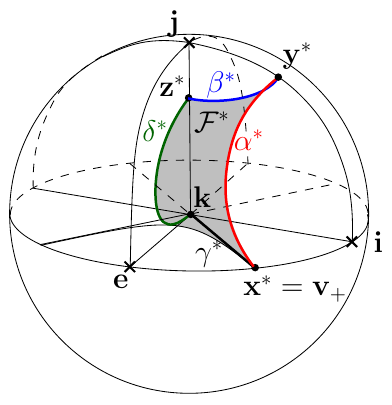}
\caption{Every embedded, $D_{4h}$-invariant minimal surface of genus two is made of 16 copies of the disk $\mathcal{F}^*$ shaded in gray, which is described in Proposition~\ref{lem3.2}.}
\label{piezaD4h}
\end{center}
\end{figure}

\begin{proposition}\label{lem3.2}
In the above situation, we have:
\begin{enumerate}
\item \label{lem3.2-1}
The umbilic points of $\Sigma ^*$ are $\{\pm {\bf v}_{\pm}\} $, and the  order of contact of $\Sigma^*$ with the tangent totally geodesic two-sphere at each of these points is 2. 
\end{enumerate}
In particular, \({\bf k}\) is not an umbilic point. For $i=1,2$, the curves in $\Sigma^*\cap\mathcal S_i$ through ${\bf k}$ are orthogonal lines of curvature of $\Sigma^*$. Since $\Sigma^*$ is minimal, their principal curvatures at ${\bf k}$ are nonzero and opposite. Therefore, for $\epsilon>0$ small, these two curves lie locally on opposite sides of the tangent sphere $\mathcal S_3$. Replacing $\Sigma^*$ by $\mathcal R_3(\Sigma^*)$ if necessary, we may assume that
\begin{equation}\label{eq:14}
	\left( \Sigma ^* \cap \B (\bk , \epsilon) \cap \mathcal S _1 \right)\setminus \set{ \bk} \subset \B_3 ^- \quad \mbox{ and }\quad \left( \Sigma ^* \cap \B (\bk , \epsilon) \cap \mathcal S _2 \right)\setminus \set{ \bk} \subset \B_3 ^+.
\end{equation}
\begin{enumerate}
\setcounter{enumi}{1}
\item \label{lem3.2-2}
$\Sigma ^*\cap \mathcal{S}_3=\G_{{\bf k},{\bf v}_+}\cup \G_{{\bf k},{\bf v}_-}$. 

\item \label{lem3.2-4}
$\mathcal{F}^*:=\Sigma^*\cap (\overline{\B_1^+}\cap \overline{\B_2^+}\cap \overline{\B_3^+}\cap \overline{\B_4^+})$ is topologically a disk, and $\Sigma ^*$ is the union of the 16 images of $\mathcal{F}^*$ under the elements of $D_{4h}$, glued along their common boundaries; see Figure~\ref{piezaD4h}.

\item \label{lem3.2-5}
The boundary of $\mathcal F ^*$ consists of four regular arcs with consecutive end points, $\partial \mathcal F ^* = \delta ^* \cup \beta ^* \cup  \alpha ^* \cup \gamma ^*$, where:
\begin{enumerate}[(a)]
\item $\delta ^*$ is a strictly convex embedded curve in $\mathcal S_2$ (in the sense that its geodesic curvature has no zeros), with end points ${\bf k}$ and a point ${\bf z}^* \in \G_{{\bf j,}{\bf k}}\cap \B_3^+\cap \B_4^+$. 

\item $\beta^*$ is a strictly convex embedded curve in $\mathcal S_1$ with end points ${\bf z}^*$ and a point ${\bf y}^* \in ({\bf i},{\bf j})$.

\item $\alpha ^*$ is a strictly convex embedded curve in $\mathcal S_4$ except at the end point ${\bf x}^*:={\bf v}_+$ (which is the only umbilic point of $\mathcal{F}^*$). The other end point of $\a^*$ is ${\bf y}^*$. Moreover, $\de^*,\be^*,\a^*$ are geodesic arcs in $\Sigma^*$ of reflective symmetry.

\item $\gamma^*:=\mathcal S_3\cap\partial\mathcal F^*=[{\bf k},{\bf x}^*]$
is an ambient geodesic. 
Parameterize it by arc length as
$\gamma^*(t)=\cos t\,{\bf k}+\sin t\,{\bf v}_+$,
$t\in[0,\pi/2]$, and let $\rho_{\gamma^*}(t)$ be the oriented angle at
$\gamma^*(t)$ between $T_{\gamma^*(t)}\Sigma^*$ and
$T_{\gamma^*(t)}\mathcal S_3$, that is, the continuous function on $[0,\pi/2]$ with $\rho_{\gamma^*}(0)=0$ such that
\begin{equation}\label{Ngammastar}
N^*(\gamma^*(t))
=-\cos\rho_{\gamma^*}(t)\,{\bf j}
 +\sin\rho_{\gamma^*}(t)\,{\bf v}_-,
\qquad 0\leq t\leq\pi/2.
\end{equation}
Then $\rho_{\gamma^*}$ is strictly increasing, with $\rho_{\gamma^*}'>0$ on $[0,\pi/2)$, and
$\rho_0:=\rho_{\gamma^*}(\pi/2)\in(0,\pi)$.

\item At each vertex ${\bf z}^*,{\bf y}^*,{\bf x}^*$, the exterior angle of $\mathcal{F}^*$ is $\pi /2$. The exterior angle of $\mathcal{F}^*$ at the
vertex ${\bf k}$ is $3\pi/4$.
\end{enumerate}
\end{enumerate}
\end{proposition}

\begin{proof}
Since $\Sigma ^*$ is minimal and not totally geodesic, the set $\mathcal{U} \subset \Sigma ^*$ of its umbilical points is finite, and the index $i(p)$ of each point $p\in \mathcal{U}$ is given by~\eqref{index}.

Since ${\bf v}_+\in \Sigma ^*$ (by Lemma~\ref{lema3.1}), by~(\ref{C1}) the tangent vector at ${\bf v}_+$ of $\Sigma ^*\cap \mathcal{S}_4$ is a principal direction of $\Sigma ^*$. As $\G_{{\bf k},{\bf v}_+}\subset \Sigma ^*$ (by Lemma~\ref{lema3.1})
and $\G_{{\bf k},{\bf v}_+}$ intersects orthogonally $\mathcal{S}_4$, we deduce that the tangent vector to $\G_{{\bf k},{\bf v}_+}$ at ${\bf v}_+$ is also a principal direction of $\Sigma ^*$. As $\G_{{\bf k},{\bf v}_+}$ is an ambient geodesic, it follows that ${\bf v}_+$ is an umbilic point of $\Sigma ^*$. Since $\Sigma ^*$ is invariant under $\mathcal{R}_1$ and $\mathcal{R}_2$, we deduce that $\pm {\bf v}_{\pm}\in \mathcal{U}$ and
\[
i(
{\bf v}_+)=i(-{\bf v}_+)=i({\bf v}_-)=i(-{\bf v}_-).
\]
From \eqref{index}, we have that $i ({\bf v}_+) \leq -1/2$. Using the Poincaré-Hopf index theorem, we have
\[
-2 = \chi (\Sigma ^*)=\sum _{p \in \mathcal U} i(p) =\mathcal{I}+4\, i({\bf v}_+)\leq \mathcal{I}-2\leq -2,
\]
where $\mathcal{I}=\sum_{p\in \mathcal{U}\setminus \{ \pm {\bf v}_{\pm}\}}i(p)$. This implies that $\mathcal{I}=0$ (i.e., $\mathcal{U}=\{ \pm {\bf v}_{\pm}\}$) and $i({\bf v}_+)=-1/2$. Thus, $n=3$ and item~\ref{lem3.2-1} is proved.

We next prove item~\ref{lem3.2-2}. Applying the two-piece property for minimal 
surfaces~\cite{ros6}, 
\[
\Sigma ^*\setminus \mathcal{S}_3=\Sigma ^*_{3,+}\dot{\cup}\Sigma ^*_{3,-} 
\qquad \mbox{(disjoint union),}
\]
where $\Sigma ^*_{3,\pm}$ is an open connected subset of $\Sigma ^*$, $\Sigma ^*_{3,-}=
\mathcal{R}^*_{\pm}(\Sigma^*_{3,+})$, and $\partial \Sigma ^*_{3,+}= \partial \Sigma ^*_{3,-}\subset \mathcal S _3$. Observe that the points where $\partial \Sigma ^*_{3,\pm}$ fails to be smooth (we will call such points {\it vertices} of $\partial \Sigma ^*_{3,\pm}$) are precisely those points where $\Sigma ^*$ intersects $\mathcal{S}_3$ tangentially. Let $\mathcal{V}_3$ be the set of vertices of $\partial \Sigma ^*_{3,\pm}$. By Lemma~\ref{lema3.1}, $\pm {\bf k}\in \mathcal{V}_3$. At every vertex $p\in \mathcal{V}_3$, 
$\Sigma ^*\cap \mathcal{S}_3$ is an equiangular system of $k=k(p)\geq 2$ analytic arcs crossing at $p$, and $p$ is an umbilic point of $\Sigma ^*$ if and only if $k\geq 3$.  
Since $\pm {\bf k}$ is not umbilic by item~\ref{lem3.2-1}, then $\Sigma ^*\cap \mathcal S_ 3$ consists, locally around $\pm {\bf k}$, of  just $\G_{{\bf k},{\bf v}_+}\cup \G_{{\bf k},{\bf v}_-}$. 

At a tangency point of $\Sigma^*$ with $\mathcal{S}_3$, the closure of $\Sigma^*_{3,+}$ fails to be locally a surface with boundary: it has several sectors meeting at the vertex. In what follows, we consider the intrinsic metric completion of $\Sigma^*_{3,+}$, so that the different sectors incident at a tangency point give distinct boundary vertices.
To prove item~\ref{lem3.2-2}, it suffices to show that $\mathcal{V}_3=\{\pm {\bf k}\}$ and $\chi(\Sigma ^*_{3,+})=0$. Indeed, in that case $\Sigma^*_{3,+}$, which is connected and has nonempty boundary, is an annulus, and one of its two boundary curves is contained in $\G_{{\bf k},{\bf v}_+}\cup \G_{{\bf k},{\bf v}_-}$, because the only vertices are $\pm{\bf k}$ and $\Sigma^*\cap\mathcal S_3$ reduces to these two great circles around them. Any other component $c$ of $\Sigma^*\cap\mathcal S_3$ would be a closed curve contained in one of the four components of $\mathcal S_3\setminus(\G_{{\bf k},{\bf v}_+}\cup \G_{{\bf k},{\bf v}_-})$, and either $\mathcal R_1$ or $\mathcal R_2$ maps this component to a different one; thus $c$ and its image would be two further boundary curves of $\Sigma^*_{3,+}$, which is impossible. So let us check that $\mathcal{V}_3=\{ \pm {\bf k}\}$ and $\chi(\Sigma^*_{3,+})=0$.
Since $\Sigma ^*$ is invariant under $\mathcal{R}_1$, $\mathcal{R}_2$ and $\mathcal{R}^*_+$, we deduce that the cardinality $\#(\mathcal{V}_3\setminus\{\pm {\bf k}\})=4m$, $m\in \N\cup \{0\}$.  Applying Gauss--Bonnet to $\Sigma ^*_{3,+}$ (see the proof of Theorem~11 in Ros--Vergasta~\cite[p.~31]{RoVe1995}), we get

\begin{equation}\label{33}
\int_{\Sigma ^*_{3,+}}K=2\pi \chi(\Sigma ^*_{3,+})-\int_{\partial \Sigma ^*_{3,+}}\kappa_g- \sum_{p\in \mathcal{V}_3}\theta_+(p),
\end{equation}
where $K$ is the Gaussian curvature function of $\Sigma ^*$, $\kappa_g$ is the geodesic curvature of $\partial \Sigma ^*_{3,+}$ and $\sum_{p\in \mathcal{V}_3}\theta_+(p)$ is the sum of the external angles of $\partial \Sigma ^*_{3,+}$. 
If we repeat the computation exchanging $\Sigma ^*_{3,+}$ by $\Sigma ^*_{3,-}$, then all terms in~\eqref{33} coincide for $\Sigma ^*_{3,+}$ and $\Sigma ^*_{3,-}$ except the integrals of the geodesic curvatures, which are opposite since the orientations along $\partial \Sigma ^*_{3,+}$ and $\partial \Sigma ^*_{3,-}$ are opposite. Adding both equalities and using Gauss--Bonnet on $\Sigma ^*$, we obtain

\begin{eqnarray}
-4\pi & =&\int_{\Sigma ^*}K=4\pi \chi(\Sigma ^*_{3,+})-2\sum_{p\in \mathcal{V}_3}\theta_+(p). \label{34}
\end{eqnarray}

At a vertex $p\in \mathcal{V}_3$, $\Sigma ^*_{3,+}$ has $k(p)$ sectors of angle $\pi /k(p)$, each with external angle $\pi -\pi /k(p)$; hence $\theta _+(p)=(k(p)-1)\pi$.  In particular,  $\theta_+(\pm {\bf k})=\pi$ and we can write~\eqref{34} as

\begin{equation} \label{35}
-4\pi =4\pi \chi(\Sigma ^*_{3,+})-4\pi -2\sum_{p\in \mathcal{V}_3\setminus\{\pm {\bf k}\} }\theta_ +(p). 
\end{equation}

Since $\Sigma^*_{3,+}$ is connected and has nonempty boundary,
$\chi(\Sigma^*_{3,+})\leq1$. Each of the $4m$ additional vertices contributes
at least $\pi$ to the sum in \eqref{35}, so $2m\leq\chi(\Sigma^*_{3,+})\leq1$.
Thus $m=0$, that is, $\mathcal{V}_3=\{\pm {\bf k}\}$, and \eqref{35} gives $\chi(\Sigma ^*_{3,+})=0$, which finishes the proof of item~\ref{lem3.2-2}.

We next prove item~\ref{lem3.2-4}. First we prove that
$\mathcal F^*$ is connected. Write $p=(p_e,p_i,p_j,p_k)\in\Sigma^*$ and set
\[
P(p)=\begin{cases}
(|p_e|,|p_i|,p_j,|p_k|),&p_j\geq0,\\
(|p_i|,|p_e|,-p_j,|p_k|),&p_j\leq0.
\end{cases}
\]
Each value is obtained from $p$ by the symmetries
$\mathcal R_1,\mathcal R_2,\mathcal R_4,\mathcal R^*_+$ and belongs to
$\mathcal F^*$. On $p_j=0$, item~\ref{lem3.2-2} gives $|p_e|=|p_i|$,
so the two expressions agree. Thus $P$ is continuous and
$P|_{\mathcal F^*}$ is the identity. As $\Sigma^*$ is connected,
$P(\Sigma^*)=\mathcal F^*$ is connected as well.

Observe that $\mathcal{F}^*$ is a compact topological surface with
(non-smooth) boundary. Applying Gauss--Bonnet to $\mathcal{F}^*$, 
\begin{equation}\label{36'}
2\pi\chi(\mathcal F ^*)=\int_{\mathcal F^*}K+\int_{\partial \mathcal F ^*}\kappa_g+\sum_{p\in \mathcal V^*}\theta(p), 
\end{equation}
where  $\kappa_g$ is the geodesic curvature of $\partial \mathcal{F}^*$,  $\mathcal V^*$ is the set of vertices of $\partial \mathcal F ^*$, and $\theta(p)$ is the external angle of $\mathcal{F}^*$ at $p\in \mathcal{V}^*$.

By~(\ref{C1}) and item~\ref{lem3.2-2}, each (regular) boundary component of $\partial \mathcal F ^*$ is a geodesic in $\mathcal F^*$. As the sixteen images of $\mathcal F^*$ under $D_{4h}$ cover $\Sigma^*$ and overlap only along their boundaries, we have 
\[
16 \int_{\mathcal F ^*}K = \int_{\Sigma ^*}K=-4 \pi.
\]

By Lemma~\ref{lema3.1}, $[{\bf k},{\bf v}_+]$ is contained in $\partial \mathcal{F}^*$. It is also clear that ${\bf k}$ and $ {\bf v}_+$  are vertices of $\partial \mathcal F ^*$. Since $\G_{{\bf k},{\bf v}_+}$ makes an angle of $\pi /4$ with $\mathcal S _i$, $i=1,2$, and of $\pi /2$ with $\mathcal S_4$, we deduce that the exterior angles of $\mathcal{F}^*$ at  ${\bf x}^*$ and $\bk$  are $\pi/2$ and $3\pi/4$
, respectively. The latter follows from the fact that $\left( \Sigma ^* \cap \B (\bk , \epsilon) \cap \mathcal S _2 \right)\setminus \set{ \bk} \subset \B_3 ^+$.

By item~\ref{lem3.2-2}, $\mathcal S_3\cap \partial \mathcal F^*=[\bk,\bx^*]$. Therefore, by~(\ref{C3}), every vertex of
$\partial \mathcal F^*$ different from $\bk,\bx^*$ lies in exactly two of the spheres
$\mathcal S_1,\mathcal S_2,\mathcal S_4$, and the exterior angle of $\mathcal F^*$ at each of these vertices is $\pi/2$.
Let $\nu$ be the number of such vertices.

Plugging this information in~\eqref{36'}, we get
\begin{equation}
2\pi \chi(\mathcal F ^*)= -\frac{\pi}{4}+ \sum_{p\in \mathcal V^*}\theta(p) =\pi +\nu\,\frac{\pi}{2},
\end{equation}
hence $\chi(\mathcal F ^*) =1$, $\nu=2$ and item~\ref{lem3.2-4} is proved.

Finally, we prove item~\ref{lem3.2-5}. We have seen that
$\mathcal S_3\cap\partial\mathcal F^*=[\bk,\bx^*]$, which is the assertion in item~(d), and that
$\partial\mathcal F^*$ has four vertices, hence four edges, one of which is $\gamma^*$. Observe that
each of the other three edges is contained in exactly one of the spheres
$\mathcal S_1,\mathcal S_2,\mathcal S_4$, and that two consecutive edges lie in different spheres.
Among these three edges, the one having $\bk$ as an end point lies in $\mathcal S_2$
by~\eqref{eq:14}, and the one having $\bx^*$ as an end point lies in $\mathcal S_4$ because
$\bx^*\notin\mathcal S_1\cup\mathcal S_2$. Therefore, the remaining edge lies in $\mathcal S_1$. These are
the arcs $\delta^*,\alpha^*,\beta^*$, respectively, and their common end points are
${\bf z}^*\in\mathcal S_1\cap\mathcal S_2=\G_{\bj,\bk}$ and
${\bf y}^*\in\mathcal S_1\cap\mathcal S_4=\G_{\bi,\bj}$. Together with the exterior angles obtained above, this proves item~(e). Moreover, ${\bf z}^*\neq\bk$, $\pm\bj\notin\Sigma^*$ by~(\ref{C2}) and $\bi\notin\Sigma^*$ by item~\ref{lem3.2-2}; hence ${\bf z}^*\in\B_3^+\cap\B_4^+$ and ${\bf y}^*\in (\bi,\bj)$. By the already proven
item~\ref{lem3.2-1} and the fact that each regular arc in $\partial \mathcal F ^* \setminus \gamma ^*$ is a
line of curvature (by~(\ref{C1})), we deduce items~(a), (b), and~(c).

It remains to prove the last assertion in item~(d). Since $N^*$ is orthogonal to ${\bf k},{\bf v}_+$ along $\gamma^*$ and $N^*({\bf k})=-{\bf j}$, there is a unique continuous function $\rho_{\gamma^*}$ on $[0,\pi/2]$ with $\rho_{\gamma^*}(0)=0$ that satisfies~\eqref{Ngammastar}.
Since $\gamma^*$ is an asymptotic line of the minimal surface $\Sigma^*$ and $\gamma^*([0,\pi/2))$ contains no umbilic point by item~\ref{lem3.2-1}, $\rho_{\gamma^*}'$ has no zeros in $[0,\pi/2)$. Moreover, since ${\bf v}_\pm$ are asymptotic directions of $\Sigma^*$ at ${\bf k}$, \eqref{Ngammastar} gives $dN^*_{\bf k}(\bee)=\rho_{\gamma^*}'(0)\,\bee$; so the geodesic $c$ of $\Sigma^*$ contained in $\mathcal S_2$ with $c(0)={\bf k}$, $c'(0)=\bee$ satisfies $c''(0)=-{\bf k}+\rho_{\gamma^*}'(0)\,{\bf j}$, and $\rho_{\gamma^*}'(0)>0$ because $c$ enters $\B_3^+$ by~\eqref{eq:14}. Hence $\rho_{\gamma^*}'>0$ on $[0,\pi/2)$. Finally, $\sin\rho_{\gamma^*}\neq0$ on $(0,\pi/2]$ by item~\ref{lem3.2-2}, so $0<\rho_{\gamma^*}<\pi$ there.

\end{proof}

The next lemma compiles the geometric information we will need in the proof of Theorem \ref{mainthm}.

\begin{lemma}\label{EstimatesN}
With the notation of Proposition~\ref{lem3.2}, we have:
\begin{itemize}
\item
$\delta^*\cup[\bk,\bz^*]$ bounds a convex disk $D_{\delta^*}$ in the octant $T(\bee,\bj,\bk)\subset\mathcal S_2$, whose two interior angles are $\pi/2$. The geodesic curvature of $\delta^*$ with respect to the normal pointing into $D_{\delta^*}$ is positive, and
\begin{align}
{\rm Length}(N^*\circ\delta^*)
&=\pi-{\rm Area}(D_{\delta^*})\in(\pi/2,\pi),\label{w*}\\
{\rm Length}(\delta^*)&<\pi.\label{Ldelta}
\end{align}

\item
$\beta^*\cup[\by^*,\bj]\cup[\bj,\bz^*]$ bounds a convex disk $D_{\beta^*}$ in the octant $T(\bi,\bj,\bk)\subset\mathcal S_1$, whose three interior angles are $\pi/2$. The geodesic curvature of $\beta^*$ with respect to the normal pointing into $D_{\beta^*}$ is positive, and
\begin{align}
{\rm Length}(N^*\circ\beta^*)
&=\frac\pi2-{\rm Area}(D_{\beta^*})\in(0,\pi/2),\label{Abeta*}\\
{\rm Length}(\beta^*)&<\pi/2.\label{Lbeta}
\end{align}

\item
$\alpha^*\cup[\by^*,\bi]\cup[\bi,\bx^*]$ bounds a convex disk $D_{\alpha^*}$ in the octant $T(\bee,\bi,\bj)\subset\mathcal S_4$, and
\begin{align}
{\rm Length}(\alpha^*)&<3\pi/4,\label{Lalpha}\\
{\rm Length}(N^*\circ\alpha^*)
&>\arctan\!\bigl(\cos({\rm Length}(\beta^*))\bigr).\label{normalalphafund}
\end{align}
\end{itemize}
\end{lemma}
\begin{proof}

By~(\ref{C1}) and item~\ref{lem3.2-1} of Proposition~\ref{lem3.2}, $N^*$ is the unit normal of each of the arcs $\delta^*,\beta^*,\alpha^*$ in the totally geodesic two-sphere that contains each arc, and the geodesic curvature of the arc there vanishes only at $\bx^*$, hence it has constant sign.
By items~\ref{lem3.2-2} and~\ref{lem3.2-5} of Proposition~\ref{lem3.2}, the interiors of the three arcs lie respectively in
the interiors of the octants $T(\bee,\bj,\bk)\subset\mathcal S_2$,
$T(\bi,\bj,\bk)\subset\mathcal S_1$ and $T(\bee,\bi,\bj)\subset\mathcal S_4$, and
$\by^*\neq\bi,\bj$. By~(\ref{C3}), the arcs meet
$\G_{\bj,\bk}$ at $\bz^*$ and $\G_{\bi,\bj}$ at $\by^*$ orthogonally. At $\bk$, the tangent line
$T_{\bk}\delta^*$ equals $T_{\bk}\Sigma^*\cap T_{\bk}\mathcal S_2=\R\bee$.

We first consider the arc $\delta^*$. Since both angles of $D_{\delta^*}$ are $\pi/2$, Gauss--Bonnet gives
$\int_{\delta^*}\kappa_g=\pi-{\rm Area}(D_{\delta^*})$, where $\kappa_g$ is the geodesic curvature of
$\delta^*$ with respect to the inner normal. As
$0<{\rm Area}(D_{\delta^*})<{\rm Area}(T(\bee,\bj,\bk))=\pi/2$, we deduce that $\kappa_g>0$ and
${\rm Length}(N^*\circ\delta^*)=\int_{\delta^*}\kappa_g$, which is~\eqref{w*}. The disk
$D_{\delta^*}\cup\mathcal R_1(D_{\delta^*})$ has $\mathcal C^1$ boundary $\delta^*\cup\mathcal R_1(\delta^*)$ and lies in $\{x_3\ge0,\ x_4\ge0\}\setminus\{\pm\bee\}$, hence in the open hemisphere $\{x_3+x_4>0\}$ of
$\mathcal S_2$. Then, $D_{\delta^*}\cup\mathcal R_1(D_{\delta^*})$ is a convex domain~\cite[Lemma~2.2]{gho1}, and
monotonicity of the perimeter of convex domains~\cite[Proposition~1.3]{Kla1} gives ${\rm Length}(\delta^*)<\pi$.

We now estimate the length of $\beta^*$. Let $D_{\beta ^*}\subset T(\bi,\bj,\bk)$ be the disk bounded
by $\beta^*\cup[\by^*,\bj]\cup[\bj,\bz^*]$. Its three corner angles are $\pi/2$, and Gauss--Bonnet
gives $\int_{\beta^*}\kappa_g=\pi/2-{\rm Area}(D_{\beta ^*})>0$, so $\kappa_g>0$. Hence $D_{\beta ^*}$ is locally convex and lies in an open hemisphere, so it is convex~\cite[Lemma~2.2]{gho1}. The four images of
$D_{\beta ^*}$ under the group generated by $\mathcal R_2,\mathcal R_4$ form a disk with $\mathcal C^1$
boundary, which is contained in $\B_3^+$ by item~\ref{lem3.2-2} and whose perimeter is
$4\,{\rm Length}(\beta^*)$. This disk is locally convex, hence convex~\cite[Lemma~2.2]{gho1}, and monotonicity of the perimeter gives~\eqref{Lbeta}. Also, ${\rm Length}(N^*\circ\beta^*)=\int_{\beta^*}\kappa_g$ by~(\ref{C1}), so~\eqref{Abeta*} follows.

Finally, we estimate the length of $\alpha^*$. This arc divides $T(\bee,\bi,\bj)$ into two disks, namely
$D_{\alpha ^*}$, with vertices $\bx^*,\bi,\by^*$, and $D_{\alpha ^*}'$, with vertices
$\bx^*,\bee,\bj,\by^*$. By~\eqref{Ngammastar}, $\alpha^*$ leaves $\bx^*$ in the direction
$\sin\rho_0\,\bj+\cos\rho_0\,{\bf v}_-$, while $[\bx^*,\bee]$ and $[\bx^*,\bi]$ leave it in the
directions ${\bf v}_-$ and $-{\bf v}_-$, respectively. Hence the angle at $\bx^*$ is
$\pi-\rho_0$ in $D_{\alpha ^*}$ and $\rho_0$ in $D_{\alpha ^*}'$. Both angles lie in $(0,\pi)$, and all
other angles of the two disks are $\pi/2$. Since the curvature vector of $\alpha^*$ points into
one of the two disks, this disk is locally convex and lies in an open hemisphere, hence is convex~\cite[Lemma~2.2]{gho1}. It lies on
one side of the great circle tangent to $\alpha^*$ at $\by^*$, which is $\G_{\by^*,\bee}$. It
is not $D_{\alpha ^*}'$, as the points $\bj,\bx^*$ of $D_{\alpha ^*}'$ lie strictly on opposite sides of
$\G_{\by^*,\bee}$. Hence $D_{\alpha ^*}$ is convex. Its union with its reflection across $\G_{\bi,\bj}$ is locally convex: the right angles at $\bi$ and $\by^*$ become straight angles. It lies in the open hemisphere $\{x_2+x_3>0\}$ of $\mathcal S_4$, since $\bee\notin D_{\alpha ^*}$, so it is convex. Its perimeter is $2\,{\rm Length}(\alpha^*)+\pi/2$, and monotonicity of the perimeter gives~\eqref{Lalpha}.

For~\eqref{normalalphafund}, let $n$ be the outward unit normal of $\alpha^*$ in $\mathcal S_4$, and write $\by^*=y_i\bi+y_j\bj$, with $y_i,y_j>0$. Orthogonality at $\by^*$ gives $n_y:=n(\by^*)=-y_j\bi+y_i\bj$, the sign being fixed by $\bi\in D_{\alpha^*}$. Put $n_x=n(\bx^*)$. By convexity, the tangent great circle at $\bx^*$ supports $D_{\alpha^*}$, so $\meta{n_x}{\by^*}\leq0$. Since $\bi=y_i\by^*-y_jn_y$, $\sqrt2\,\bx^*=\bee+\bi$ and $n_x\perp\bx^*$, we obtain
\[
\meta{n_x}{\bee}
=y_j\meta{n_x}{n_y}-y_i\meta{n_x}{\by^*}
\geq y_j\meta{n_x}{n_y}.
\]
As $n_y\perp\bee$, the Cauchy--Schwarz inequality now gives
\[
(1+y_j^2)\meta{n_x}{n_y}
\leq\meta{n_x}{n_y+y_j\bee}
\leq\sqrt{1+y_j^2}.
\]
Consequently, ${\rm Length}(N^*\circ\alpha^*)={\rm Length}(n)\geq\arctan y_j$. On the other hand, $\beta^*$ is not a geodesic and ${\rm Length}(\beta^*)<\pi/2$, so
\[
\cos\bigl({\rm Length}(\beta^*)\bigr)
<\meta{\bz^*}{\by^*}
=\meta{\bz^*}{\bj}\,y_j<y_j.
\]
This proves~\eqref{normalalphafund}.
\end{proof}

\subsection{The conjugate of $\mathcal F^*$}

\begin{lemma}\label{lemFconj}
Let $\mathcal D^*=\mathcal F^*\cup\mathcal R^*_+(\mathcal F^*)$, which is a disk, and let $X\colon\mathcal D^*\to\esf^3$ be a conjugate minimal immersion of the inclusion of $\mathcal D^*$ in $\esf^3$. Let $l,r,s$ be the lengths of $\delta^*,\beta^*,\alpha^*$ respectively, and parameterize $\delta^*$ by arc length $t\in[0,l]$ with $\delta^*(0)=\bk$. Then:
\begin{enumerate}
\item $X(\partial\mathcal D^*)$ is the union of five great circle arcs that meet consecutively at right angles, namely $X(\delta^*)$, $X(\beta^*)$, $X(\alpha^*\cup\mathcal R^*_+(\alpha^*))$, $X(\mathcal R^*_+(\beta^*))$ and $X(\mathcal R^*_+(\delta^*))$. Their respective lengths are $l,r,2s,r,l$, where $l\in(0,\pi)$, $r\in(0,\pi/2)$ and $s\in(0,3\pi/4)$.

\item Let $\rho(t)$ be the oriented angle at $X(\delta^*(t))$ between the tangent plane to $X$ and that of the totally geodesic two-sphere tangent to $X$ at $X(\bk)$, chosen continuous with $\rho(0)=0$; it is defined up to a sign, depending on the choice of orientation. Then $\rho'$ has no zeros in $[0,l]$, and
\[
|\rho(l)|=\pi-{\rm Area}(D_{\delta^*})\in(\pi/2,\pi),
\]
where $D_{\delta^*}$ is the disk defined in Lemma~\ref{EstimatesN}.

\item $X(\gamma^*)$ is a geodesic of $X$ of length $\pi/2$, which joins $X(\bk)$ to $X(\bx^*)$, the midpoint of the arc of length $2s$. It is contained in a totally geodesic two-sphere $S_\gamma\subset\esf^3$, and the reflection $\mathcal R_{S_\gamma}$ of $\esf^3$ in $S_\gamma$ satisfies $X\circ\mathcal R^*_+=\mathcal R_{S_\gamma}\circ X$. The geodesic curvature of $X(\gamma^*)$ in $S_\gamma$ vanishes only at $X(\bx^*)$, and its total curvature is $\rho_0\in(0,\pi)$.
\end{enumerate}
\end{lemma}
\begin{proof}
By items~\ref{lem3.2-2} and~\ref{lem3.2-4} of Proposition~\ref{lem3.2}, $\mathcal F^*$ is a disk and $\mathcal F^*\cap\mathcal R^*_+(\mathcal F^*)\subset\mathcal F^*\cap\mathcal S_3=\gamma^*$, so $\mathcal D^*$ is a disk. By item~\ref{lem3.2-5} of Proposition~\ref{lem3.2}, the boundary of $\mathcal D^*$ consists of $\delta^*,\beta^*,\alpha^*$ and their images by $\mathcal R^*_+$, which are geodesic arcs of reflective symmetry of $\Sigma^*$. The interior angle of $\mathcal D^*$ is $\pi/2$ at ${\bf z}^*$, ${\bf y}^*$ and their images by $\mathcal R^*_+$, it is $2(\pi-3\pi/4)=\pi/2$ at $\bk$, and it is $2(\pi-\pi/2)=\pi$ at $\bx^*$. By item~1 of Proposition~\ref{PropLawson}, $X$ maps each of these six arcs onto a great circle arc of the same length, and the images meet with the same angles. In particular, $X(\alpha^*)$ and $X(\mathcal R^*_+(\alpha^*))$ form a single great circle arc. The bounds for $l,r,s$ are~\eqref{Ldelta}, \eqref{Lbeta} and~\eqref{Lalpha}, and item~1 is proved.

By item~2 of Proposition~\ref{PropLawson} applied to the great circle arc $X(\delta^*)$, whose conjugate arc $\delta^*$ lies in $\mathcal S_2$, $\rho'$ is, up to a constant sign, the geodesic curvature of $\delta^*$ in $\mathcal S_2$, which has no zeros in $[0,l]$ by item~\ref{lem3.2-5}(a) of Proposition~\ref{lem3.2}. Hence $|\rho(l)|={\rm Length}(N^*\circ\delta^*)$ by~(\ref{C1}), and item~2 follows from~\eqref{w*}.

Finally, $\gamma^*$ is a great circle arc of length $\pi/2$ that joins $\bk$ to $\bx^*$, by item~\ref{lem3.2-5}(d) of Proposition~\ref{lem3.2}; it is a geodesic of $\mathcal D^*$, hence $X(\gamma^*)$ is a geodesic of $X$ of the same length. By item~1 of Proposition~\ref{PropLawson} applied to the disk $\mathcal F^*$, which has $\gamma^*$ in its boundary, $X(\gamma^*)$ lies in a totally geodesic two-sphere $S_\gamma$, and the map that equals $X$ on $\mathcal F^*$ and $\mathcal R_{S_\gamma}\circ X\circ\mathcal R^*_+$ on $\mathcal R^*_+(\mathcal F^*)$ is a minimal immersion of $\mathcal D^*$; by analyticity it coincides with $X$, that is, $X\circ\mathcal R^*_+=\mathcal R_{S_\gamma}\circ X$. By item~2 of the same proposition, the geodesic curvature of $X(\gamma^*)$ in $S_\gamma$ is, up to a constant sign, the derivative of the function $\rho_{\gamma^*}$ of item~\ref{lem3.2-5}(d) of Proposition~\ref{lem3.2}, which is positive on $[0,\pi/2)$ and whose integral is $\rho_0\in(0,\pi)$.
\end{proof}

\subsection{The Lawson surface $\xi_{2,1}$ viewed as a $D_{4h}$-invariant
surface}\label{SectLawsonD}

We now see $\xi_{2,1}$ as a $D_{4h}$-symmetric surface, using the construction and notation of Section~\ref{SectLawsonP}.

Up to an isometry, we can assume that $\Gamma := \Gamma _{\bk ,\bj}$, $\Gamma ^\perp := \Gamma _{\bee ,\bi}$ and, moreover, ${\bf p }_1 : = \Gamma _{\bk , \bj } (\pi/3) = \cos (\pi/3) \bk + \sin (\pi/3) \bj$, ${\bf p}_2 := \bk$, ${\bf q}_1 := {\bf v}_+$, and
${\bf q}_2 := {\bf v} _-$. 

Lawson states that the solution of the Plateau problem for the quadrilateral $[{\bf p}_1,{\bf q}_1,{\bf p_2},{\bf q_2}]=\partial \mathcal D_{\mathcal L}$ is unique and, therefore, has the symmetries of this quadrilateral, which extend to $\xi_{2,1}$~\cite[pp.~349--350]{la3}. In particular, $\mathcal D_{\mathcal L}$, and hence $\xi_{2,1}$, is symmetric under reflection
in the following totally geodesic two-spheres:

\begin{itemize}
\item The sphere ${\mathcal S} (\Gamma^\perp) : = {\rm Span}\set{\bee , \bi , \frac{1}{2}({\bf p}_1+{\bf p}_2)} \cap \esf ^3$ which contains $\Gamma _{\bee , \bi}$ and bisects the segment $[\bk ,{\bf p}_1]$.

\item The sphere ${\mathcal S} (\Gamma) = {\mathcal S} _2$ which contains $\Gamma _{\bk , \bj}$ and bisects the segment $[{\bf v}_+,{\bf v}_-]$.
\end{itemize}

Let $\mathcal{R}^*$ denote the $\pi$-rotation about the great circle containing $[{\bf p}_1,{\bf q}_1]$, which is a symmetry of $\xi_{2,1}$. By the second item, $\xi_{2,1}$ is invariant under $\mathcal{R}_2$. By the first item, $\xi_{2,1}$ is invariant under the reflection in $\mathcal{S}(\G^\perp)$; conjugating by $\mathcal{R}^*$ and using $\mathcal{R}^*\left( \mathcal{S}(\G^\perp)\right) = \mathcal{S}_4$, it is also invariant under $\mathcal{R}_4$. As $\xi_{2,1}$ is also invariant under the rotation $\mathcal{R}^*_+$ about the great circle containing $[{\bf p}_2,{\bf q}_1]$, and $\mathcal{R}_1=\mathcal{R}^*_+\circ \mathcal{R}_2\circ \mathcal{R}^*_+$, we conclude that $\xi_{2,1}$ is $D_{4h}$-symmetric.

\begin{figure}[!h]
\begin{center}
\includegraphics[height=6cm]{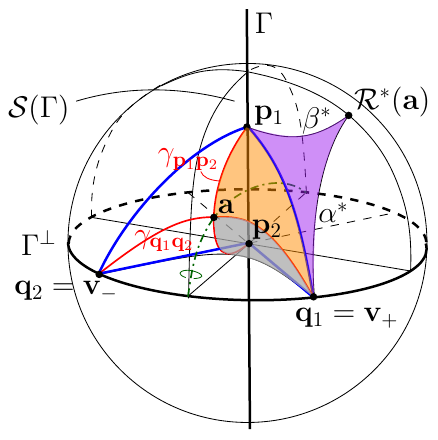}
\caption{The subdisk $\mathcal{T}$, shown in orange, represents one quarter of
$\mathcal{D}_{\mathcal{L}}$. The mirror image of $\mathcal T$ across $\mathcal{S}(\G^{\perp})$ is shown in gray, while its image under $\mathcal R^*$ appears in purple.}
\label{Lawson2}
\end{center}
\end{figure}

Let $\gamma_{{\bf p}_1{\bf p}_2}$ and
$\gamma_{{\bf q}_1{\bf q}_2}$ be the arcs of reflective symmetry
of $\mathcal D_{\mathcal L}$ contained in $\mathcal S(\Gamma)$
and $\mathcal S(\Gamma^\perp)$, respectively, and denote their
intersection point by ${\bf a}$. These arcs divide
$\mathcal D_{\mathcal L}$ into four congruent subdisks.
Let $\mathcal T$ be the one containing the edge
$[{\bf p}_1,{\bf q}_1]$. In the notation of Proposition~\ref{lem3.2}, we have ${\bf z}^*={\bf p}_1$, ${\bf y}^*=\mathcal R^*({\bf a})$ and $\delta^*=\gamma_{{\bf p}_1{\bf p}_2}$.
See Figure~\ref{Lawson2}.
\par\vspace{-.2cm}
\section{The geodesic pentagons}\label{SectPlw}

This section describes the contours of the Plateau problems that we shall solve. By a {\it right-angled geodesic pentagon} we mean a closed embedded curve in $\esf^3$ formed by five great circle arcs that meet consecutively at right angles. Section~\ref{SectAnti} says which ones are relevant: by items~1 and~3 of Lemma~\ref{lemFconj}, the conjugate of the doubled disk $\mathcal F^*\cup \mathcal R^*_+(\mathcal F^*)$ is bounded by five great circle arcs that meet consecutively at right angles, and an ambient reflection interchanges two pairs of them, $(\delta_+,\delta_-)$ and $(\beta_+,\beta_-)$, and preserves the fifth.

We next construct these pentagons, normalizing the common vertex of the two interchanged edges $\delta_+,\delta_-$ to be $\bk$ and the reflection to be $\mathcal R_2$. They depend on two parameters: the common length $l\in (0,\pi)$ of $\delta_\pm$, and an angle $\omega\in (-\pi/2,\pi/2)$ that fixes the initial direction of the next two edges $\beta_\pm$ (see~\eqref{upm}).

We first consider the parameter space $\mathfrak C:=(0,\pi)\times(-\pi/2,\pi/2)$. Proposition~\ref{conjugateContourC1} below shows that, after a suitable normalization, the contours arising as boundaries of the conjugates of doubled fundamental disks of closed embedded $D_{4h}$-symmetric minimal surfaces of genus two correspond to parameters in 
\[
 (l,\omega )\in \mathfrak C_1:=(0,\pi/2)^2 .
\]
We omit the parameters when no confusion occurs.

\subsection{The first two sides $\de_\pm$}
Fix $l\in(0,\pi )$, and consider the (closed) geodesic segments
\begin{equation}\label{delta}
\delta _\pm  := \delta _{\pm ,l}= \set{ \G_{{\bf k},{\bf v}_{\pm}}(t)=\cos t \, {\bf k} + \sin t  \, {\bf v}_\pm \ | \ t \in [0,l] }\subset \mathcal{S}_3.
\end{equation}
Let
\begin{eqnarray}
\bz _\pm&:=&\bz _{\pm ,l} = \de_{\pm}(l)=(\cos(\pi/4)\sin l,\pm \sin(\pi/4)\sin l,0,\cos l)\in \mathcal{S}_3,
\label{zpm}
\\
{\bf w}_\pm &:=& \delta _\pm '(l) =- \sin l \, {\bf k} + \cos l \, {\bf v}_\pm  =(\cos(\pi/4)\cos l,\pm \sin(\pi/4)\cos l,0, -\sin l)\in T_{{\bf z}_{\pm}}\mathcal{S}_3.
\nonumber
\end{eqnarray}

\subsection{The adjacent edges $\be_{\pm}$ to $\de_{\pm}$}

By~\eqref{TpS2tg}, the tangent plane to the totally geodesic two-sphere $\esf^2_{{\bf z}_+,{\bf w}_+}$ at the point ${\bf z}_+$ is 
\begin{equation}\label{tg+}
T_{{\bf z}_+}(\esf^2_{{\bf z}_+,{\bf w}_+})
=
\mbox{Span}\{ {\bf z}_+, {\bf w}_+\}^{\perp}
= 
\mbox{Span}\set{ {\bf j}, {\bf v}_-}.
\end{equation}
Analogously, $T_{{\bf z}_-}(\esf^2_{{\bf z}_-,{\bf w}_-})=\mbox{Span}\set{ {\bf j} , {\bf v}_+}$. Hence, for each $\omega\in(-\pi/2,\pi/2)$, the unit
tangent vector 
\begin{equation}\label{upm}
{\bf u}_{\pm}
=
{\bf u}_{\pm,\omega}
=
\sin \omega \, {\bf j} - \cos \omega \, {\bf v}_\mp
=
(-\cos(\pi/4)\cos \omega,\pm \sin(\pi/4)\cos \omega,\sin \omega,0)
\end{equation}
lies in $T_{{\bf z}_{\pm}}(\esf^2_{{\bf z}_{\pm},{\bf w}_{\pm}})$, hence the great circle $\G_{{\bf z}_{\pm},{\bf u}_{\pm}}$ of~\eqref{circmax} lies on $\esf^2_{{\bf z}_{\pm},{\bf w}_{\pm}}$.

Consider the (closed) geodesic segment
\begin{equation}\label{beta}
 \beta _{\pm } := \beta _{\pm ,l,\omega, R} =
\{\G_{{\bf z}_{\pm},{\bf u}_{\pm}}(r)=\cos r \, \bz _\pm + \sin r \, {\bf u}_{\pm}\ | \ r \in[0,R]   \}, \quad \mbox{for $0<R \leq \pi/2$.}
\end{equation}
 We write $\beta _{\pm }(r)= \G_{{\bf z}_{\pm},{\bf u}_{\pm}}(r)$ for its arc-length parametrization. Observe that we only consider values $r\in [0,\pi/2]$; this is enough by item~1 of Lemma~\ref{lemFconj}. From \eqref{zpm} and \eqref{upm}, we have
\begin{equation}\label{10a}
\beta_{\pm}(r)=\left( 
\begin{array}{c}
\cos(\pi/4)(\sin l\cos r-\cos \omega \sin r)
\\
\pm \sin(\pi/4)(\sin l\cos r+\cos \omega \sin r)
\\
\sin \omega \sin r
\\
\cos l \cos r
\end{array} \right)^{\top},
\end{equation}
where $A^\top$ denotes the transpose of a matrix $A$. Clearly, $\be_-=\mathcal{R}_2(\be_+)$.

\subsection{The fifth edge $\a$}\label{sec3.1.3}
Given $(l,\omega)\in \mathfrak{C}$, put $\by_\pm(r)=\beta_\pm(r)$ and
$h(r)=\langle\by_+(r),\by_-(r)\rangle$ for $0\le r\le\pi/2$.
From \eqref{10a},
\[
h(r)=1-2B(r)^2,\qquad
B(r)=\frac{\sin l\cos r+\cos\omega\sin r}{\sqrt2}>0.
\]

The function $B$ has its unique maximum in the interval $r\in [0,\pi/2]$ at
\begin{equation}\label{rbar1}
\overline r=\overline r(l,\omega)
=\arctan\left(\frac{\cos\omega}{\sin l}\right)\in(0,\pi/2).
\end{equation}
Indeed, $B'(r)=0$ is equivalent to
$\tan r=\cos\omega/\sin l$, and $B''=-B<0$.
Moreover,
\begin{equation}\label{hrbar}
h(r)\ge h(\overline r)=\cos^2l-\cos^2\omega \geq -1,
\qquad h(r)<1.
\end{equation}

Equality $h(r)=-1$ holds precisely when $(l,\omega,r)=(\pi/2,0,\pi/4)$. Thus the points $\by_+(r)$ and $\by_-(r)$ are distinct, 
$\by_ - (r)=\mathcal{R}_2(\by_+ (r))$ and they are non-antipodal unless $(l,\omega,r)=(\pi/2,0,\pi/4)$, in which case $\by_+(r)={\bf i}$ and $\by_-(r)=-{\bf i}$.
	
Assuming that $(l,\omega)\in \mathfrak{C}\setminus\{ (\pi/2,0)\}$, so that $\by_+(r)$ and $\by_-(r)$ are non-antipodal, the great circle $C_r$ through them has the arc-length parametrization
\begin{equation}\label{16c}
\a_r(s)=\cos s\,\by_+(r)+\sin s\,
\frac{\by_-(r)-h(r)\by_+(r)}{\sqrt{1-h(r)^2}}, \qquad s\in [0,2\pi].
\end{equation}

Using~\eqref{10a}, it is straightforward to check that the rank of the set of vectors $\{ {\bf y}_+(r),{\bf y}_-(r),{\bf i}\}$ is 2, hence $\pm {\bf i}\in C_r$ for all $r \in [0, \overline{r} (l, \omega)]$ (when $(l, \omega ) = (\pi /2, 0)$ and $r=\pi/4$, then ${\bf i}={\bf y}_+(r)=-{\bf y}_-(r)$). The following lemma follows immediately.
\begin{lemma}\label{lem3.4}
Let $(l,\omega)\in \mathfrak{C}\setminus\{ (\pi/2,0)\}$. For every $r\in [0,\overline{r}(l,\omega)]$, we have
\begin{enumerate}
\item If $l\in (0,\pi/2)$, then $[{\bf y}_+(r),{\bf y}_-(r)]\subset \B_4^+$.
		
\item If $l=\pi/2$, then $[{\bf y}_+(r),{\bf y}_-(r)]\subset \mathcal{S}_4$.
		
\item If $l\in (\pi/2,\pi)$, then $[{\bf y}_+(r),{\bf y}_-(r)]\subset \B_4^-$ and thus, $\pm {\bf i}\in C_r\setminus [{\bf y}_+(r),{\bf y}_-(r)]$.
\end{enumerate}
\end{lemma}

Reflection in $\mathcal S_2$ gives $h'(r)=2\langle\beta_+'(r),\by_-(r)\rangle$.
Consequently, $C_r$ is orthogonal to both
$\beta_\pm$ at the endpoints exactly when $r=\overline r$.
We truncate $\beta_\pm$ at this value, that is, we set $R=\overline r$ in \eqref{beta}.
We write $\by_\pm:=\by_\pm(\overline r)=\beta_\pm(\overline r)$ for the endpoints of $\beta_{\pm}$. 

At this point, we have for $(l,\omega ) \in \mathfrak{C}\setminus\{ (\pi/2,0)\}$ two possible definitions for the fifth edge  $\a=\a_{l,\omega}$ of the geodesic pentagon, namely either $[\by _+, \by _- ]$ or $C_{\overline{r}} \setminus (\by _+, \by _-)$. We choose the fifth edge so that its midpoint is contained in $\overline{\B_4^+}$ (see (\ref{list:pentagon-vertices-2})--(\ref{list:pentagon-vertices-5}) below), that is, we define
\begin{equation}
\alpha :=\alpha _{l,\omega}=\alpha _{l,\omega,\overline{r}(l,\omega)}=
\left\{ 
\begin{array}{ccc}
[{\bf y}_+,{\bf y}_-] & \text{if} & l\in (0,\pi/2], \\[3mm]
C_{\overline{r}}\setminus ({\bf y}_+,{\bf y}_-) & \text{if} & l\in (\pi/2,\pi).
\end{array}\right.
\label{alphalw}
\end{equation}

When $(l,\omega)\in \mathfrak{C}\setminus \set{(\pi/2 ,0)}$ tends to $(\pi/2,0)$, the function $\overline{r}(l,\omega)$ extends continuously to the value $\overline{r}(\pi/2,0)=\pi/4$, and the edges $\beta _{\pm,l,\omega,\overline{r}(l,\omega)}$ given by~\eqref{beta} converge to the following minimizing segments contained in $\mathcal{S}_4$:
\[
\be^\infty_{+}([0,\pi/4]) = [{\bf z}_{+,\pi/2},{\bf i}]=[{\bf v}_{+},{\bf i}],
\quad 
\be^\infty_{-}([0,\pi/4])= [{\bf z}_{-,\pi/2},-{\bf i}]=[{\bf v}_{-}, -{\bf i}].
\]
Since the end points $\pm {\bf i}$ of $\be^\infty _\pm$ are antipodal, there are infinitely many great circles joining them and orthogonal to $\beta ^\infty _\pm$ at $\pm \bi$. In fact, this is a one-parameter family, $C_\sigma$ for $\sigma \in [-\pi /2, \pi /2 ]$ such that $C_{\pi /2} = C_{-\pi /2}$, that can be parameterized by the (signed) distance $\sigma$ from $\bk $ to the point $\G_{\bk, \bj} (\sigma) = \cos \sigma \, \bk + \sin (\sigma) \, \bj$. In this sense, the limit of the fifth edge  $\a=\a_{l,\omega}$ as $(l,\omega)\to (\pi/2,0)$ is indeterminate.

We follow the same motivation as in~\eqref{alphalw} 
for the case $(l,\omega) = (\pi/2 , 0)$ and $\sigma \in [-\pi/2 , \pi/2]$: 
for $(l, \omega) = (\pi/2 ,0)$, define
\begin{equation}
	\alpha :=\alpha _{\sigma}=
	\left\{ 
	\begin{array}{ccc}
		C_\sigma  \cap \overline{\B_3 ^-}\cap \overline{\B_4 ^+} & \text{if} & \sigma = -\pi /2 ,
		\\[3mm]
		C_\sigma \cap \overline{\B_4 ^+} & \text{if} & \sigma \in (-\pi/2 ,\pi/2),
		\\[3mm]
		C_\sigma \cap \overline{\B_3 ^+}\cap \overline{\B_4 ^+}& \text{if} & \sigma = \pi /2.
	\end{array}\right.
	\label{alphasigma}
\end{equation}

\subsection{The midpoint ${\bf x}$ of $\a$}\label{secx}
The midpoint $\bx=\bx_{l,\omega}$ is the unique intersection of
$\alpha$ with $\mathcal S_2$: the great circle $C_{\overline{r}}$ that contains  $\a$ is $\mathcal R_2$-invariant and not contained in $\mathcal S_2$, so it meets $\mathcal S_2$ in two antipodal points; each of the two great circle arcs appearing in the right-hand side of~\eqref{alphalw} contains exactly one of them.

We write $\a_+:=[\by_+,\bx]$, $\a_-:=\mathcal R_2(\a_+)=[\by_-,\bx]$ for the two halves of $\alpha$, so that $\a=\a_+\cup\a_-$. The following properties hold by construction:
\begin{letteredlist}{E}
\item \label{list:pentagon-vertices-1} $\mathcal \bx _{l, \omega} =\mathcal R _3 (\mathcal \bx _{l, -\omega})$ for all $(l, \omega) \in \mathfrak{C} \setminus \set{(\pi /2 ,0)}$. Analogously, $\mathcal \bx _\sigma = \mathcal R_ 3 (\mathcal \bx _{-\sigma})$ for all $\sigma \in [-\pi /2 , \pi /2]$.
	
\item \label{list:pentagon-vertices-2} If $l\in (0,\pi/2)$ and $\omega \in (0, \pi/2)$, then $\bx_{l,\omega} \in \B _3 ^+ \cap \B_4^+$.

\item \label{list:pentagon-vertices-3} If $l=\pi/2$ and $\omega \in (0,\pi/2)$,  $\bx_{l,\omega} \in \mathcal{S}_4 \cap \B_3 ^+$. In particular,
\begin{equation}\label{36}
d_{\esf^3}(\bx_{\pi/2,\omega}, {\bf k}) = d_{\esf^3}(\a_{\pi/2,\omega}, {\bf k})=\pi/2.
\end{equation}
	
\item \label{list:pentagon-vertices-4} If $\omega =0 $ and $l \in (0 , \pi ) \setminus \set{\pi/2}$, then $\bx _{l, 0} \in \mathcal S _3$ and $d_{\esf^3}(\bk , \bx _{l, 0}) = d_{\esf^3}(\bk , \alpha _{l, 0})< \pi /2$.
	
\item \label{list:pentagon-vertices-5} If $l\in (\pi/2,\pi)$ and $\omega \in (-\pi/2 ,0)$, then $\bx _{l,\omega} \in \B_3^+\cap \B_4^+$.
	
\item \label{list:pentagon-vertices-6} If $(l, \omega ) = (\pi/2 , 0)$ and $\sigma \in (0, \pi/2)$, then $\bx _{\sigma} \in \mathcal S _1 \cap \B_3 ^+ \cap \B_4 ^+$ and 
$d_{\esf ^3} (\bk , \bx _\sigma) = d_{\esf ^3} (\bk , \a _\sigma)= \sigma$.
\end{letteredlist}

\subsection{Geometric reduction of the space of parameters}
\label{sec4.6}

Given $(l,\omega)\in \mathfrak{C}\setminus \set{(\pi/2 ,0)}$, we define
\begin{equation}\label{Polyglw}
\mathcal P_{l,\omega}
=\delta_+\cup\delta_-\cup\beta_+\cup\beta_-\cup\alpha.
\end{equation}
Its vertices are $\bk$, $\bz_\pm$ and $\by_\pm$, and $\mathcal P_{l,\omega}$ is invariant
under $\mathcal R_2$, which interchanges $\de_+$ with $\de_-$ and $\be_+$ with $\be_-$ while preserving $\a$.

For $\omega\neq0$ these five arcs form a Jordan curve, i.e., two of them meet only at a vertex they share. The edges $\de_\pm$ lie in $\mathcal S_3$ and meet only at $\bk$, since $0<l<\pi$. Each $\be_\pm$ leaves $\mathcal S_3$ at once, because its $\bj$-coordinate $\sin \omega \sin r$ does not vanish for $r>0$, by \eqref{10a}; so it meets $\de_+\cup \de_-$ only at $\bz_\pm$. The two edges $\be_+$ and $\be_-$ are disjoint, because their $\bi$-coordinates have opposite signs, again by \eqref{10a}. The great circle $C_{\overline r}$ meets $\mathcal S_3$ only at $\pm\bi$, because $\by_\pm\notin\mathcal S_3$ and $\by_+-\by_-$ is a multiple of $\bi$; as the $\bi$-coordinate of $\de_\pm$ is at most $1/\sqrt2$ in absolute value, 
we deduce that $C_{\overline{r}}\cap(\delta_+\cup\delta_-)=\varnothing$, and consequently $\alpha\cap(\delta_+\cup\delta_-)=\varnothing$.
Finally, $\a$ meets $\be_+$ only at $\by_+$: the great circles that contain them are orthogonal at $\by_+$, hence they meet only at $\pm\by_+$, and $-\by_+\notin\be_+$ because ${\rm Length}(\be_+)=\overline r<\pi$; the same holds for $\be_-$.

For $(l, \omega) =(\pi/2 ,0)$ and $\sigma \in [-\pi/2 , \pi/2]$, consider the geodesic segments $\delta _\pm:= [\bk , {\bf v}_\pm]$, $\beta _\pm:=[{\bf v}_\pm , \pm \bi]$, and 
$\alpha:=\alpha _{\sigma}$ given by \eqref{alphasigma}. Define the geodesic pentagon
\begin{equation}
{\mathcal P}_{\sigma} := \delta _+ \cup \delta _ - \cup \beta _+ \cup \beta _- \cup \alpha _\sigma, 
\label{Polygsigma}
\end{equation}
whose vertices are ${\bf k}, {\bf v}_\pm$ and $\pm \bi$. Again, $\mathcal P_{\sigma}$ is $\mathcal{R}_2$-symmetric, with the same action of $\mathcal{R}_2$ on its edges as in the case of $\mathcal P_{l,\omega}$, and for $\sigma\neq0$ it is a Jordan curve: $\delta_\pm\cup\beta_\pm\subset\mathcal S_3$, and $C_\sigma$ meets $\mathcal S_3$ only at $\pm\bi$.

Note that for both $\mathcal{P}_{l,\omega}$ and $\mathcal{P}_{\sigma}$, all its interior angles are right: at $\bk$ because ${\bf v}_+\perp {\bf v}_-$, at
$\bz_\pm$ by the choice \eqref{upm} of the initial direction of
$\be_\pm$, and at $\by_\pm$ by the choice \eqref{rbar1} of
$\overline r$ in the case of $\mathcal{P}_{l,\omega}$; orthogonality at $\by_\pm=\pm {\bf i}$ does not impose any restriction to $\mathcal{P}_{\sigma}$.

\begin{figure}[!h]
	\begin{center}
	\includegraphics[height=5cm]{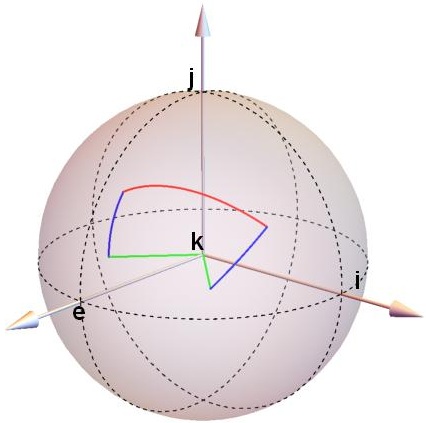}
	\includegraphics[height=5cm]{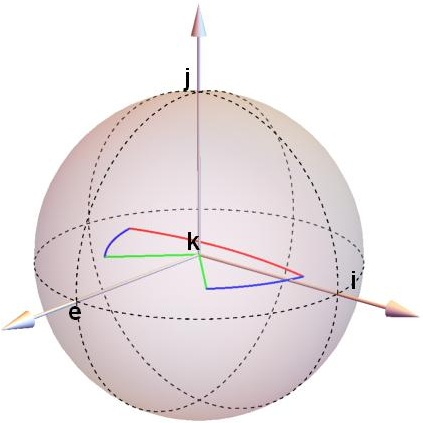}
	\includegraphics[height=5cm]{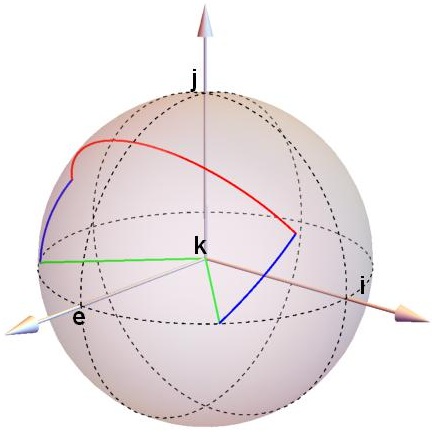}
	\includegraphics[height=5cm]{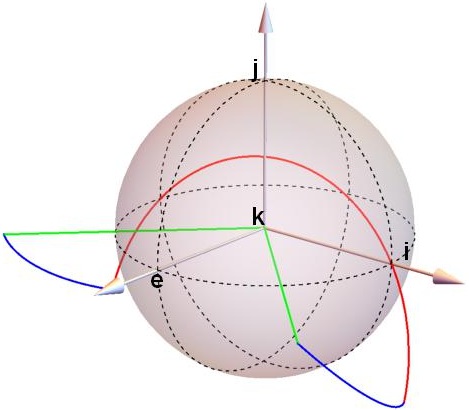}
	\includegraphics[height=5cm]{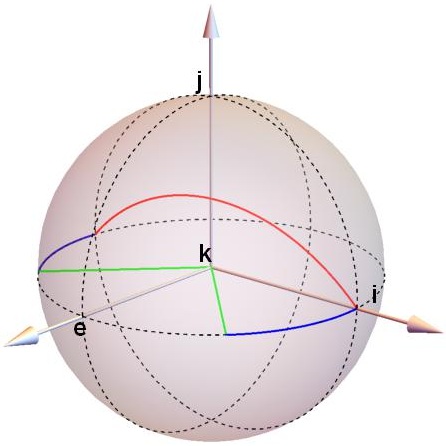}
	\caption{{\bf Top left:} The pentagon $\mathcal P _{l,\omega}$ for the choice of parameters $(l,\omega)=(\pi/3,\pi/4)$. {\bf Top center:} $\mathcal P _{l,\omega}$ for $(l,\omega)=(\pi/3,0)$, contained in $\mathcal{S}_3$. {\bf Top right:} $\mathcal P _{l,\omega}$ for $(l,\omega)=(\pi/2,\pi/4)$, with $\beta_\pm\cup\alpha\subset\mathcal{S}_4$.
	{\bf Bottom left:} $\mathcal P _{l,\omega}$ for $(l,\omega)=(2\pi/3,-\pi/4)$. 
	{\bf Bottom right:} The pentagon $\mathcal{P}_{\sigma}$ for the value $\sigma=\pi/4$. The edges $\delta_\pm$ are green,
	$\beta_\pm$ are blue, and $\alpha$ is red.}
	\label{Poligonos1}
	\end{center}
\end{figure}

Other elementary properties of these curves are the following ones:
\begin{letteredlist}{F}
\item \label{P3}
$\mathcal P _{l, \omega} =\mathcal R _3 (\mathcal P _{l, -\omega})$ (resp. $\mathcal P _\sigma = \mathcal R_ 3 (\mathcal P _{-\sigma})$).

  \item \label{list:pentagon-edges-2} If $l\in (0,\pi/2)$ and $\omega \in (0, \pi/2)$, then $\a \subset \B _3 ^+ \cap \B_4^+$. 
See Figure~\ref{Poligonos1} top left. 

\item \label{list:pentagon-edges-3} If $\omega =0 $ and $l \in (0 , \pi ) \setminus \set{\pi/2}$, then $\mathcal P _{l, 0} \subset \mathcal S _3$ and $d_{\esf^3}(\bk , \alpha _{l, 0})< \pi /2$. Figure~\ref{Poligonos1} top center.

  \item \label{P6}
If $l=\pi/2$ and $\omega \in (0,\pi/2)$, then $(\beta_+\cup \be_-\cup \a)\setminus \{ {\bf z}_+,{\bf z}_-\}\subset \mathcal{S}_4\cap 
\B_3^+$. Figure~\ref{Poligonos1} top right.

\item \label{list:pentagon-edges-5} If $l\in (\pi/2,\pi)$ and $\omega \in (-\pi/2,0)$, then $\a\cap \B_4^+\subset \B_3^+$ is connected with end points $\pm {\bf i}$, and $\a\cap \B_4^-\subset \B_3^-$ consists of two components (one is the reflected image by $\mathcal{R}_2$ of the other), with end points $\{ {\bf i},{\bf y}_+(\overline{r})\}$, $\{ -{\bf i},{\bf y}_-(\overline{r})\}$. Figure~\ref{Poligonos1} bottom left.

\item \label{list:pentagon-edges-6} If $(l, \omega ) = (\pi/2 , 0)$ and $\sigma \in (0, \pi/2)$, then $\a _{\sigma} \subset \mathcal S _1 \cap \overline{\B_3 ^+} \cap \overline{\B_4 ^+}$ and $d_{\esf ^3} (\bk , \alpha _\sigma) = \sigma$, 
Figure~\ref{Poligonos1} bottom right.
\end{letteredlist}

By (\ref{P3}), we may assume $\omega\geq 0$ if $l\leq\pi/2$ and $\omega\leq 0$ if $l>\pi/2$. The next proposition reduces the parameter space
$\mathfrak C$ to $\mathfrak C_1$ under this normalization,
ruling out also the exceptional family $\mathcal P_\sigma$.

\begin{proposition}\label{conjugateContourC1}
Let $\Sigma^*\subset\esf^3$ be a closed embedded $D_{4h}$-symmetric minimal
surface of genus two, normalized as in Section~\ref{SectAnti}, let $\mathcal F^*$ be its fundamental disk (Proposition~\ref{lem3.2}), and let
$\mathcal{D}^*=\mathcal F^*\cup\mathcal R^*_+(\mathcal F^*)$ be its doubled
fundamental disk (Lemma~\ref{lemFconj}), with conjugate minimal immersion $X\colon\mathcal D^*\to\esf^3$. Then, the length $l$ of the boundary arc $\delta^*$ of $\mathcal{F}^*$ lies in $(0,\pi/2)$. Moreover, after composing $X$ with an ambient isometry of $\esf^3$, we have $X\circ\mathcal{R}_+^*=\mathcal R_2\circ X$ (that is, $\mathcal{R}_+^*$ corresponds after conjugation to the reflection symmetry $\mathcal R_2$ of $X$) and $X(\partial \mathcal{D}^*)=\mathcal P_{l,\omega}$ for some $\omega \in (0,\pi/2)$ (thus, $(l,\omega)\in \mathfrak{C}_1$), with $X(\bk)=\bk$, $X(\delta^*)=\delta_+$, $X(\beta^*)=\beta_+$ and $X(\alpha^*)=\alpha_+$.
\end{proposition}
\begin{proof}
Let $r,s$ be the lengths of $\beta^*,\alpha^*$ respectively. By item~1 of Lemma~\ref{lemFconj}, $l\in (0,\pi)$, $r\in (0,\pi/2)$, $s\in(0,3\pi/4)$, and $X(\partial\mathcal{D}^*)$ consists of five great circle arcs, of lengths $l,r,2s,r,l$, that meet consecutively at right angles. By item~3 of the same lemma, the curve $\gamma:=X\circ\gamma^*$, parameterized by arc length $t\in[0,\pi/2]$ as in item~\ref{lem3.2-5}(d) of Proposition~\ref{lem3.2}, is a geodesic of $X(\mathcal{D}^*)$ that joins the common vertex of the two edges of length $l$ to the midpoint of the edge of length $2s$, it lies in a totally geodesic two-sphere $S_\gamma$, and the reflection $\mathcal R_{S_\gamma}$ in this sphere satisfies $X\circ\mathcal R^*_+=\mathcal R_{S_\gamma}\circ X$; in particular, it interchanges the two halves $X(\mathcal F^*)$ and $X(\mathcal R^*_+(\mathcal F^*))$ of $X(\mathcal{D}^*)$. Normalize this sphere as $\mathcal S_2$, let $\gamma(0)=\bk$, and choose $\bee=\gamma'(0)$. The boundary edges of $X(\mathcal{D}^*)$ issuing from $\bk$ have initial velocities ${\bf v}_\pm$, since they are interchanged by reflection and their inward angle bisector is $\gamma'(0)$. Hence
\[
 \delta_\pm(t)=\cos t\,\bk+\sin t\,{\bf v}_\pm,
 \qquad 0\le t\le l<\pi ,
\]
as in \eqref{delta}. Composing $X$ with $\mathcal{R}_2$ if necessary, we can assume that $\delta_+=X(\delta^*)$; the boundary edge of $X(\mathcal{D}^*)$ that follows $\delta_+$, called $\beta_+$ below, is then $X(\beta^*)$. Put $\bz_\pm=\delta_\pm(l)$ as in \eqref{zpm}.
Orthogonality at $\bz_+$ and \eqref{tg+}, which holds for every $l\in(0,\pi)$, force the initial velocity of the
next edge to lie in $\mbox{Span}\{ \bj ,{\bf v}_-\}$, so that
\[
 \beta_\pm(t)=\cos t\,\bz_\pm+\sin t\,
 (\sin\omega\,\bj-\cos\omega\,{\bf v}_\mp),\qquad 0\le t\le r,
\]
for a unique $\omega\in(-\pi,\pi]$, $\beta_-$ being the reflection of
$\beta_+$ in $\mathcal S_2$.

Put $\by_\pm=\beta_\pm(r)$ and $\bx=\gamma(\pi/2)$. The half $\a_+:=X(\a^*)=[\by_+,\bx]$ of the edge $\a:=X(\a^*\cup\mathcal R^*_+(\a^*))$ meets $\mathcal S_2$ orthogonally at $\bx$, since $\a$ is a geodesic, $\mathcal R_2$-invariant, and $\mathcal R_2$ reverses it. Consequently,
\[
 \by_\pm=\cos s\,\bx\pm \varepsilon \sin s\,\bi
\]
for some $\varepsilon\in\{1,-1\}$; only the $\bj$- and $\bk$-coordinates of $\by_+$ will be used.
Comparing the $\bk$- and $\bj$-coordinates of $\by_+=\beta_+(r)$ with those of $\cos s\,\bx+\varepsilon\sin s\,\bi$, we get
\begin{equation}\label{eq56}
 \cos l\cos r=\cos s\,\langle\bx,\bk\rangle,
\end{equation}
\begin{equation}\label{eq56j}
 \sin\omega\,\sin r=\cos s\,\langle\bx,\bj\rangle.
\end{equation}
As $r\in(0,\pi/2)$ and $l\in(0,\pi)$, the bound $l<\pi/2$ follows from~\eqref{eq56} once we know that $\cos s>0$ and $\langle\bx,\bk\rangle>0$. In turn, $\cos s>0$ follows from~\eqref{eq56j} once we know that $0<|\omega|<\pi$ and that $\langle\bx,\bj\rangle$ has the sign of $\omega$. We study the sign of $\omega$, that of $\langle\bx,\bj\rangle$ and that of $\langle\bx,\bk\rangle$, in this order.

We next prove that $\omega \neq 0$ and that its sign is determined by the direction in which the unit normal $N$ of $X$ rotates along $\delta_+$; here we choose $N$ so that $N(\bk)=-\bj$. As $\delta_+$ is a great circle arc contained in $X(\mathcal{D}^*)$, both $N$ and the inward pointing unit conormal $\nu_{\delta_+}$ of $X$ along $\delta_+$ take values in $\mbox{Span}\{ \bj ,{\bf v}_-\}$. Since $\nu_{\delta_+}(0) =\delta_-'(0)={\bf v}_-$ at $\bk$, we can write
\[
N(\delta_+(t))=-\cos \rho_{\delta_+} (t)\, \bj +\sin \rho_{\delta_+} (t)\, {\bf v}_-,\qquad
\nu_{\delta_+}(t)=\sin \rho_{\delta_+} (t)\, \bj +\cos \rho_{\delta_+} (t)\, {\bf v}_-,
\]
for a smooth function $\rho_{\delta_+}$ on $[0,l]$ with $\rho_{\delta_+} (0)=0$. At $\bz_+$ the inward conormal is $\beta_+'(0)=\sin \omega \, \bj -\cos \omega \, {\bf v}_-$, hence $\rho_{\delta_+} (l)=\pi -\omega$ modulo $2\pi$. Since $\mathcal{S}_3$ is the totally geodesic two-sphere tangent to $X$ at $\bk$ and $T_{\delta_+(t)}\mathcal{S}_3=\mbox{Span}\{ \delta_+'(t),{\bf v}_-\}$, the function $\rho_{\delta_+}$ is, up to sign, the angle in item~2 of Lemma~\ref{lemFconj}. Hence $\rho_{\delta_+}'$ has no zeros in $[0,l]$ and $|\rho_{\delta_+} (l)|=\pi -A$, where $A\in (0,\pi/2)$ is the area of the disk $D_{\delta^*}$ in Lemma~\ref{EstimatesN}. Therefore,
\begin{equation}\label{eq56a}
\omega =A\ \mbox{ if $\rho_{\delta_+}$ is increasing,}\qquad \omega =-A\ \mbox{ if $\rho_{\delta_+}$ is decreasing.}
\end{equation}
In particular, $0<|\omega |<\pi/2$.

We next show that $\langle \bx ,\bj \rangle$ has the sign of $\omega$. Since $\delta_{\pm}$ are great circle arcs, ${\bf v}_{\pm}$ are asymptotic directions of $X$ at $\bk$. Hence the normal curvature of $X$ at $\bk$ in the direction of $\bee=({\bf v}_++{\bf v}_-)/\sqrt2$ is $-\langle dN_{\bk}({\bf v}_+),{\bf v}_-\rangle =-\rho_{\delta_+}'(0)$. As $\gamma$ is a geodesic of $X(\mathcal{D}^*)$, we get
\[
\gamma''(0)=-\bk -\rho_{\delta_+}'(0)\, N(\bk)=-\bk +\rho_{\delta_+}'(0)\, \bj .
\]
Since $\langle \gamma (0),\bj \rangle =\langle \gamma'(0),\bj \rangle =0$, we deduce from~\eqref{eq56a} that $\langle \gamma (t),\bj \rangle$ has the sign of $\omega$ for $t>0$ small. On the other hand, by item~3 of Lemma~\ref{lemFconj}, $\gamma \subset \mathcal{S}_2$ has length $\pi/2$, its geodesic curvature in $\mathcal{S}_2$ has no zeros in $[0,\pi/2)$, and the total variation of its unit normal in $\mathcal{S}_2$ is $\rho_0<\pi$. By item~1 of Lemma~\ref{Embeddedness2}, the great circle tangent to $\gamma$ at $\bk$, which is $\mathcal{S}_2\cap \mathcal{S}_3$, meets $\gamma$ only at $\bk$. Therefore, $\langle \gamma (t),\bj \rangle$ has the sign of $\omega$ for every $t\in (0,\pi/2]$. In particular, so does $\langle \bx ,\bj \rangle$, as claimed.

As $r\in (0,\pi/2)$, the left-hand side of~\eqref{eq56j} has the sign of $\omega$. Since we have already proved that $\langle \bx ,\bj \rangle$ also has the sign of $\omega$, we deduce that $\cos s>0$, that is, $s\in (0,\pi/2)$, because $s<3\pi/4$. Moreover, $\langle \bx ,\bk \rangle >0$: otherwise $\pi/2\le d_{\esf^3}(\bk ,\bx )\le{\rm Length}(\gamma)=\pi/2$ and $\gamma$ would be a great circle arc, which contradicts the fact that its geodesic curvature in $\mathcal{S}_2$ has no zeros in the interior of $\gamma$. Thus, the right-hand side of~\eqref{eq56} is positive and, as $r\in (0,\pi/2)$, we conclude that $l\in (0,\pi/2)$.

The reflection in $\mathcal S_3$ fixes $\bk$, $\bee$ and $\bi$, commutes with $\mathcal R_2$, and changes $\bj$ into $-\bj$, hence $\omega$ into $-\omega$. Thus, after applying this reflection if necessary, we can assume $\omega >0$, and therefore $(l,\omega )\in \mathfrak C_1$.

It remains to prove that $X(\partial \mathcal{D}^*)=\mathcal P_{l,\omega}$. The two displayed formulas for $\delta_{\pm}$ and $\beta_{\pm}$ are~\eqref{delta} and~\eqref{beta}. The great circle that contains $\alpha_+$ is $\esf^3\cap \mbox{Span}\{ \bx ,\bi \}$, and $\beta_+$ meets it orthogonally at $\by_+$; hence $\langle \beta_+'(r),\bi \rangle =0$, that is,
\[
-\sin l\, \sin r+\cos \omega \, \cos r=0.
\]
This says that $r=\overline r(l,\omega )$ by~\eqref{rbar1}. Finally, $\alpha$ has length $2s<\pi$, so it is the minimizing geodesic arc joining its end points, which is~\eqref{alphalw}. Hence $X(\partial \mathcal{D}^*)=\mathcal P_{l,\omega}$. The remaining assertions are the normalizations made along the proof; the reflection in $\mathcal S_3$ used above preserves them.
\end{proof}

We decompose $\mathfrak{C}_1$ as the disjoint union $ \mathfrak{C}_1={\mathfrak T}^+\dot{\cup} {\mathfrak T}^-\dot{\cup} {\mathfrak D}$, where
\begin{eqnarray*}
{\mathfrak T}^+&=&\{ (l,\omega )\in \mathfrak{C}_1\ | \  l+\omega >\pi/2\},
\\
{\mathfrak T}^-&=&\{ (l,\omega )\in \mathfrak{C}_1\ | \  l+\omega <\pi/2\},
\\
{\mathfrak D}&=&\{ (l,\omega )\in \mathfrak{C}_1\ | \  l+\omega =\pi/2\}.
\end{eqnarray*}

\begin{lemma}\label{Lemxlw}
Given $(l,\omega)\in (0,\pi/2]\times(0,\pi/2)$, the midpoint  ${\bf x} = \bx _{l,\omega}$ of $\a :=\a _{l,\omega}$ is
\begin{equation}\label{22b}
{\bf x} _{l,\omega}=
\frac{1}{E(l,\omega)}\left(-\dfrac{\cos (2 l)+\cos (2 \omega )}{2},0, \frac{\sin (2\omega )}{\sqrt{2}},\frac{\sin (2 l)}{\sqrt{2}}\right),
\end{equation}
where
\begin{equation}\label{23b}
E(l,\omega)=\sqrt{(\cos ^2l+\sin ^2\omega)(\sin^2l+\cos^2\omega)}.
\end{equation}
Note that $E^2=1-h(\overline r)^2$ by~\eqref{hrbar}.
Moreover, $\bx=\a_{\overline r}(\overline s)$ in the parameterization~\eqref{16c}, where $\overline s=\overline s(l,\omega)\in(0,\pi/2)$ is given by
\begin{equation}\label{23a}
\tan \overline{s} =
\sqrt{\frac{\sin^2l+\cos^2\omega}
{\cos^2l+\sin^2\omega}};
\end{equation}
in particular, ${\rm Length}(\a)=2\overline s$.
\end{lemma}
\begin{proof}
Since ${\bf x}\in \a\cap \mathcal{S}_2$, we have that $x_2({\bf x})=0$. Using the arc-length parameterization of  $\a(s)$ given by~\eqref{16c} with $r=\overline{r}$ given by \eqref{rbar1}, we have that the condition $x_2(\a(s))=0$ is equivalent to
$s=\overline{s}$ (mod $\pi$), with $\overline s\in(0,\pi/2)$ given by~\eqref{23a}. As ${\rm Length}(\a)<\pi$, this gives $\bx=\a_{\overline r}(\overline s)$, and ${\rm Length}(\a)=2\overline s$ because $\mathcal R_2$ fixes $\bx$ and interchanges the end points of $\a$. Now, a direct computation using~\eqref{rbar1}, \eqref{16c} and \eqref{23a} gives~\eqref{22b}. This proves the lemma.
\end{proof}

\begin{remark}\label{rem4.8}
{\rm\leavevmode
\begin{enumerate}
\item The first coordinate in \eqref{22b} has the sign of
$l+\omega-\pi/2$, since $\cos(2l)+\cos(2\omega)=2\cos(l+\omega)\cos(l-\omega)$
and $\cos(l-\omega)>0$. Hence
\[
\bx(\mathfrak T^\pm)\subset
\mathcal S_2\cap\B_1^\pm\cap\B_3^+\cap\B_4^+.
\]

\item On $\mathfrak D$, formula \eqref{22b} gives $\bx=(0,0,1/\sqrt2,1/\sqrt2)$.

\item \label{rem4.5(3)} For $(l,\omega)\in\mathfrak C_1$, we have that $	(l,\omega)\in\mathfrak{T}^+$ is equivalent to $\tan l\,\tan\omega>1$.
\end{enumerate}
}
\end{remark}

\section{The Plateau problem with contour $\mathcal{P}_{l,\omega}$}
\label{SectPlateau}

For $(l,\omega)\in\mathfrak C_1$, let $U_{l,\omega}$ be the convex 
hull of $\mathcal P_{l,\omega}$. Lemma~\ref{lem3.13} below describes its totally geodesic faces and proves the properties that we use. For $(l,\omega)\in (0,\pi/2]\times(0,\pi/2)$ we will use the totally geodesic two-spheres
\begin{equation}\label{defspheres}
\begin{gathered}
\esf ^2 _{\bx} = \esf^3\cap {\rm Span}\set{ \bi ,\bk ,  \bx},\qquad
\esf^2_{\be_\pm} = \esf^3\cap {\rm Span}\set{ \bk , \bz _\pm , \by _\pm},\\
\esf^2_{\a} = \esf^3\cap {\rm Span}\{ {\bf x},{\bf z}_+,{\bf z}_-\}=\esf^3\cap {\rm Span}\{ \bi ,\bz _+ , \bx \},
\end{gathered}
\end{equation}
the unit normal vector to $\esf^2_{\bf x}$ that points towards ${\bf e}$,
\begin{equation}\label{Jx}
{\bf J} _{\bx} (l , \omega):= \frac{\bigl( \sqrt{2} \sin(2\omega),\,0,\,\cos(2 l) + \cos(2 \omega),\,0\bigr)}{\sqrt{2 \sin ^2 (2 \omega) + (\cos (2 l) + \cos (2 \omega))^2}},
\end{equation}
the unit normal vector to $\esf^2_{\alpha}$ that points towards $-{\bf k}$,
\begin{equation}\label{Ja}
{\bf J} _{\a} (l , \omega):= \frac{\bigl( \sqrt{2} \cos l  \sin \omega,\,0,\,\cos l \cos \omega,\,-\sin l \sin \omega\bigr)}{\sqrt{\cos ^2 l + \sin ^2 \omega }},
\end{equation}
and the angle
\begin{equation}\label{SxSa}
\vartheta=\vartheta(l,\omega):=\arccos \meta{{\bf J}_\bx}{{\bf J}_\a}.
\end{equation}

\begin{lemma}\label{lem3.13}
Given $(l,\omega)\in(0,\pi/2]\times(0,\pi/2)$, the two-spheres~\eqref{defspheres} and the unit normals~\eqref{Jx}, \eqref{Ja} satisfy:
\begin{enumerate}[1.]
\item$\mathcal R _2 (\esf ^2 _{\bx}) = \esf ^2 _{\bx}$, $\mathcal R _2 (\esf ^2 _{\a}) = \esf ^2 _{\a}$, and $\mathcal R _2 (\esf ^2 _{\be _+} ) = \esf ^2 _{\be _-}$.

\item $\a\subset \esf^2_{\bx} \cap \esf^2_{\a}$, $\be_{\pm}\subset  \esf^2_{\be_{\pm}} \cap \esf ^2 _{\a}$ and $\de_{\pm}\subset \mathcal{S}_3 \cap \esf ^2 _{\be _\pm}$.

\item \label{lem5.1.3} 
The convex hull $U_{l,\omega}$ of $\mathcal{P}_{l,\omega}$ is well defined and equals the convex
hull of its five vertices $\bk ,\bz_+,\bz_-,\by_+,\by_-$; namely, it is the solid pyramid with vertex $\bk$ over the geodesic quadrilateral $Q_{l,\omega}\subset \esf^2_{\a}$ with ordered vertices $\bz_+,\by_+,\by_-,\bz_-$ and sides
$\be_+,\a ,\be_-,[\bz_-,\bz_+]$. The five faces of $U_{l,\omega}$ are $Q_{l,\omega}$ and the geodesic triangles
$T(\bk ,\bz_+,\bz_-)\subset \mathcal{S}_3$, $T(\bk ,\bz_{\pm},\by_{\pm})\subset \esf^2_{\be_{\pm}}$
and $T(\bk ,\by_+,\by_-)\subset \esf^2_{\bx}$. Each of the two-spheres $\mathcal{S}_3$,
$\esf^2_{\bx}$, $\esf^2_{\be_+}$, $\esf^2_{\a}$, $\esf^2_{\be_-}$ supports $U_{l,\omega}$: it
leaves $U_{l,\omega}$ in one of its two closed sides and meets $U_{l,\omega}$ exactly in the
corresponding face. Consequently $U_{l,\omega}$ is the intersection of those five closed sides,
namely the ones containing respectively $\by_+$, $\bz_+$, $\by_-$, $\bk$ and $\by_+$. Moreover,
$U_{l,\omega}$ is compact and convex, hence simply connected, and
\[
U_{l,\omega}\subset \overline{\B_3^+}\cap \overline{\B_4^+};
\]
if $l<\pi/2$, then $U_{l,\omega}\subset \B_4^+$; if $l=\pi/2$, then $U_{l,\omega}\subset \B_{\varepsilon}^+:=\{{\bf p}\in\esf^3 : \meta{{\bf p}}{\bk+\varepsilon\bee}>0\}$ for every $\varepsilon>0$, and $\esf^2_{\a}=\mathcal S_4$. See Figure~\ref{prism}.
\begin{figure}[!h]
\begin{center}
	\includegraphics[width=0.7\textwidth]{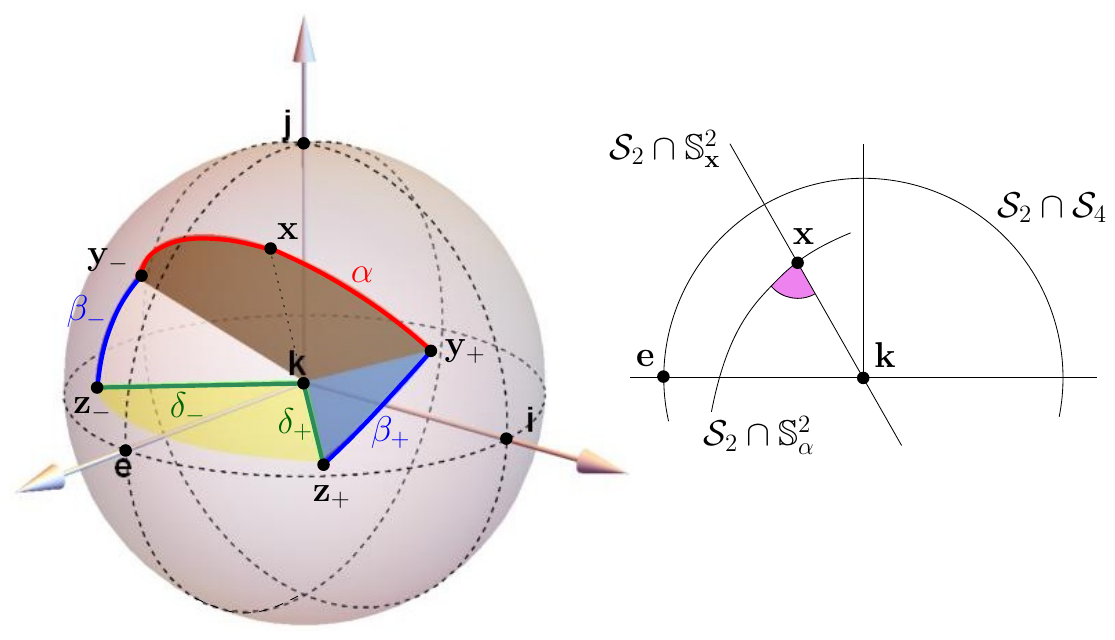}
	\caption{Left: Given $(l,\omega)\in \mathfrak{C}_1$, the polyhedron $U_{l,\omega}$ is the
	convex hull of $\mathcal{P}_{l,\omega}$, a solid pyramid with vertex ${\bf k}$ over the quadrilateral $Q_{l,\omega}\subset \esf^2_{\a}$. Right: Section in $\mathcal{S}_2$ showing the angle $\sphericalangle (\esf ^2 _{\bx} ,\esf ^2 _{\a})$ in pink.}
		\label{prism}
	\end{center}
\end{figure}

\item The internal angle (in $U_{l, \omega}$) between $\esf ^2 _{\bx}$ and $\esf ^2 _{\a}$ is the angle $\vartheta$ of~\eqref{SxSa}; it lies in $(0,\pi/2]$, and it equals $\pi/2$ if and only if $l=\pi/2$.

\item \label{lem3.13-5} The vector ${\bf J}_\bx$ points into $U_{l,\omega}$ and ${\bf J}_\a$ out of it, that is, $\meta{{\bf p}}{{\bf J}_\bx}\geq 0\geq \meta{{\bf p}}{{\bf J}_\a}$ for every ${\bf p}\in U_{l,\omega}$.
\end{enumerate}
\end{lemma}

\begin{proof}
Item 1 follows from the definitions. For item 2: by \eqref{zpm}, \eqref{upm}, \eqref{22b} and \eqref{Ja}, ${\bf J}_\a$ is orthogonal to $\bz_\pm$, ${\bf u}_\pm$ and $\bx$ (for $\bx$, use $\cos 2l+\cos 2\omega=2\cos^2\omega-2\sin^2 l$); hence $\be_\pm\subset\esf^2_\a$ by~\eqref{beta}, and $\a\subset\esf^2_\a$, because its end points $\by_\pm\in\be_\pm$ and its midpoint $\bx$ lie in $\esf^2_\a$. The remaining inclusions follow from the definitions of the arcs. For item~3, put ${\bf h}=\bk$ if $l<\pi/2$, and ${\bf h}=\bk+\varepsilon\bee$, with $\varepsilon>0$, if $l=\pi/2$. By \eqref{zpm}, \eqref{10a} and \eqref{rbar1}, the five vertices lie in $H=\{{\bf p}\in\esf^3 : \meta{{\bf p}}{{\bf h}}>0\}$ (if $l=\pi/2$, $\meta{\bz_\pm}{\bee}=1/\sqrt2$ and $\meta{\by_\pm}{\bee}=\cos\overline r\,\sin^2\omega/\sqrt2$). As the edges of $\mathcal P_{l,\omega}$ have length less than $\pi$, $\mathcal P_{l,\omega}\subset H$, and $U_{l,\omega}$ is the convex hull of the five vertices.

Let $\mathcal N=\{\bj ,{\bf J}_\bx ,{\bf n}_+,{\bf n}_-,-{\bf J}_\a\}$, where ${\bf n}_\pm :=\cos\omega\,\bj+\sin\omega\,{\bf v}_\mp$; these are unit normals to $\mathcal S_3$, $\esf^2_\bx$, $\esf^2_{\be_+}$, $\esf^2_{\be_-}$ and $\esf^2_\a$. By \eqref{zpm}, \eqref{upm}, \eqref{10a}, \eqref{22b}, \eqref{Jx} and \eqref{Ja}, for each ${\bf n}\in\mathcal N$ the height $\meta{\cdot}{{\bf n}}$ vanishes at the vertices that lie in the corresponding two-sphere and is positive at the other ones. So the central projection of $H$ onto $\mathcal A:=\{{\bf p}\in\R^4 : \meta{{\bf p}}{{\bf h}}=1\}$ sends $U_{l,\omega}$ onto the pyramid $\Delta$ with apex $\hat\bk$ over the convex quadrilateral $\hat\bz_+\hat\by_+\hat\by_-\hat\bz_-$, whose five facets lie in the planes $\mathcal A\cap{\bf n}^\perp$; this gives the faces and the supporting two-spheres in item~3. Let $\mathcal C:=\{{\bf v}\in\R^4 : \meta{{\bf v}}{{\bf n}}\geq 0 \mbox{ for all } {\bf n}\in\mathcal N\}$. Then $\mathcal C\cap \mathcal A=\Delta$, and $\mathcal C\cap{\bf h}^\perp=\{0\}$ because $\Delta$ is bounded. If some ${\bf v}\in \mathcal C$ had $\meta{{\bf v}}{{\bf h}}<0$, then for ${\bf p}$ in the interior of $\Delta$ the vector ${\bf p}-{\bf v}/\meta{{\bf v}}{{\bf h}}$ would lie in $\mathcal C\cap{\bf h}^\perp$, so ${\bf p}$ would be a negative multiple of ${\bf v}$, which is impossible because $\meta{{\bf p}}{{\bf n}}>0$. Hence $U_{l,\omega}=\mathcal C\cap\esf^3$ is the intersection of the five closed sides. Finally, the five vertices have non-negative $\bj$- and $\bk$-coordinates, so $U_{l,\omega}\subset\overline{\B_3^+}\cap\overline{\B_4^+}$; and if $l=\pi/2$, then ${\bf J}_\a=-\bk$ by \eqref{Ja}, so $\esf^2_\a=\mathcal S_4$.

By item~3, ${\bf J}_\bx$ points into $U_{l,\omega}$ and ${\bf J}_\a$ out of it, which is item~\ref{lem3.13-5}; hence the internal angle between $\esf^2_\bx$ and $\esf^2_\a$ is $\arccos\meta{{\bf J}_\bx}{{\bf J}_\a}=\vartheta$. By \eqref{Jx} and \eqref{Ja},
\[
\meta{{\bf J}_\bx}{{\bf J}_\a}=\frac{2\cos l \cos \omega  \sqrt{\cos ^2l+\sin ^2\omega } }{ \sqrt{2 \sin ^2(2 \omega )+(\cos (2 l)+\cos (2 \omega ))^2}}\geq 0,
\]
with equality if and only if $l=\pi/2$, and $\meta{{\bf J}_\bx}{{\bf J}_\a}<1$ because $\bk\in\esf^2_\bx\setminus\esf^2_\a$. This proves item~4.
\end{proof}

By item~3 of Lemma~\ref{lem3.13}, $U_{l,\omega}$ is a Meeks--Yau type domain in the sense of Definition~\ref{def3.28}. Applying Theorem~\ref{thm3.29} to $U_{l,\omega}$ and to the Jordan curve $\mathcal{P}_{l,\omega}$ (Section~\ref{sec4.6}), there exists a compact, embedded, least-area minimal disk 
$\Sigma_{l,\omega}\subset U_{l,\omega}$ with boundary $\partial \Sigma_{l,\omega}=\mathcal{P}_{l,\omega}$.
Since $\mathcal{P}_{l,\omega}$ lies in the boundary of $U_{l,\omega}$ ($\mathcal{P}_{l,\omega}$ is an extremal curve), item~2 of Theorem~\ref{thm3.29} implies that $\Sigma_{l,\omega} \cap \partial U_{l,\omega}=\mathcal{P}_{l,\omega}$ (the possibility  $\Sigma_{l,\omega}\subset\partial U_{l,\omega}$ cannot occur since 
the boundary of $\Sigma_{l,\omega}$ is not contained in a single boundary face of $U_{l,\omega}$). In the sequel, we will orient $\S_{l,\omega}$ by a unit normal vector field $N\colon \S_{l,\omega}\to U^{\perp}\S_{l,\omega}\subset U\esf^3$ so that 
\begin{equation}\label{Nkj}
N({\bf k})=-{\bf j}.
\end{equation} 

To establish the main properties of $\Sigma_{l,\omega}$,
we will repeatedly use the following spectral version of 
the maximum principle, which we state for later reference.
\begin{lemma}\label{lem:spectralMP}
Let $\Omega$ be a relatively compact, connected open subset with piecewise smooth boundary of a Riemannian manifold, let $L=\Delta+q$ with $q\in C^\infty(\Omega)\cap L^\infty(\Omega)$, and let $\lambda_1$ be the first Dirichlet eigenvalue of $-L$ on $\Omega$.
\begin{enumerate}[1.]
\item If some $h\in C^2(\Omega)\cap C^0(\overline\Omega)$ satisfies $h>0$ and $Lh\leq 0$ in $\Omega$, and $h(p)>0$ at some $p\in\partial\Omega$, then $\lambda_1>0$.
		
\item \label{lem5.2.2} 
If $\lambda_1>0$ and $u\in C^2(\Omega)\cap C^0(\overline\Omega)$ satisfies $Lu\leq 0$ in $\Omega$ and $u\geq 0$ on $\partial\Omega$, then  either $u\equiv 0$ or $u>0$ in $\Omega$.
\end{enumerate}
\end{lemma}
\begin{proof}
For $\psi\in C_c^\infty(\Omega)$, integration by parts gives
\[
\int_\Omega (|\nabla\psi|^2-q\psi^2)
=\int_\Omega h^2|\nabla(\psi/h)|^2-\int_\Omega\frac{Lh}{h}\,\psi^2
\geq\int_\Omega h^2|\nabla(\psi/h)|^2.
\]
Hence $\lambda_1\geq 0$. Suppose $\lambda_1=0$, let $\varphi\in H_0^1(\Omega)$ be a positive first eigenfunction and take a sequence $\{\psi_n\}_n\subset C_c^\infty(\Omega)$ converging to $\varphi$ in $H^1(\Omega)$. Then 
\[
0\leq \int_\Omega h^2 \left|\nabla\left(\frac{\psi_n}{h}\right)\right|^2 \leq \int_\Omega (|\nabla\psi_n|^2-q\psi_n^2)
\to \lambda_1\int_\Omega\varphi^2=0.
\]
Since $h$ is bounded away from zero on every compact subset of $\Omega$, we have $\psi_n/h\to\varphi/h$ in $H^1_{\rm loc}(\Omega)$. It follows that $\nabla(\varphi/h)=0$ in $\Omega$. By connectedness, $\varphi=c\, h$ for some $c>0$.
This contradicts the fact that $\varphi$ has zero trace, whereas $h$ is positive on a regular portion of $\partial\Omega$ near $p$. This proves item~1.

For item~2, $w_\varepsilon:=\max(-u-\varepsilon,0)$, $\varepsilon>0$, is Lipschitz with compact support in $\Omega$, and testing $Lu\leq 0$ against it gives 
$\lambda_1\int_{\Omega}w_\varepsilon^2\leq\varepsilon\|q\|_{L^\infty}\int_{\Omega}\max(-u,0)$. Letting $\varepsilon\to 0$, we obtain $u\geq 0$. Then $(\Delta-q^-)u\leq 0$, where $q^-=\max(-q,0)$, and the strong maximum principle~\cite[Theorem~3.5]{gt1} 
gives the conclusion of item~2.
\end{proof}

In the next result, we will denote by $\mathcal{J}=\Delta+|A|^2+2$
the Jacobi operator of $\Sigma_{l,\omega}$, where $|A|^2$ is the square of the norm of the second fundamental form of $\Sigma_{l,\omega}$.
\begin{theorem}[Properties of $\Sigma_{l,\omega}$, $(l,\omega)\in \mathfrak{C}_1$]
\label{thm3.30}
\mbox{}\newline
Given $(l,\omega)\in \mathfrak{C}_1$, let $\Sigma_{l,\omega}$ be a compact least-area disk in $U_{l,\omega}$ with boundary $\partial \Sigma_{l,\omega} =\mathcal{P}_{l,\omega}$. Then:
\begin{enumerate}[1.]
\item \label{3.30-1}
$\Sigma_{l,\omega}$ extends analytically and without branch points
across each open edge by rotation of angle $\pi$ about it, and across each vertex by fourfold Schwarz reflection. In particular, the
incident edges span its tangent plane.

\item \label{3.30-2}
$\Sigma_{l,\omega}\subset U _{l, \omega}$ is embedded, $\Sigma_{l,\omega}\cap \partial U_{l,\omega}=\mathcal{P}_{l,\omega}$ and $\mathcal R_2(\Sigma_{l,\omega})=\Sigma_{l,\omega}$. In particular, 
\begin{equation}
\label{gamma}
\g :=\g_{l,\omega}=\mathcal{S}_2\cap \Sigma_{l,\omega}
\end{equation}
is a geodesic arc of reflective symmetry of $\Sigma_{l,\omega}$
that joins ${\bf k}$ with the midpoint ${\bf x}={\bf x}_{l,\omega}$ of $\a=\a_{l,\omega}\subset \mathcal{P}_{l,\omega}$. $\g$ divides $\Sigma_{l,\omega}$ into two compact disks $\mathcal{F},\mathcal{R}_2(\mathcal{F})$, so that
$\partial \mathcal{F}=\g\cup \de_+\cup \be_+\cup \a_+$.
	
\item \label{3.30-4}
${\bf x}$ is the only umbilical point of $\Sigma_{l,\omega}$. 

\item \label{3.30-5}
$\g\setminus \set{\bx}$ is a strictly convex arc in $\mathcal{S}_2$.  Moreover, the restriction of $N$ to $\g$ defines a unit normal vector to the curve $\g$ in $\mathcal{S}_2$.

\item \label{3.30-6}
(Variation of $N$ along $\de_+$). Given $t\in [0,l]$, let $\rho_{\de_+}(t)$ be the oriented angle at $\de_+(t)$ between the tangent plane to $\Sigma_{l,\omega}$ and that of $\mathcal S_3$, where $t\in [0,l]\mapsto \de_{+}(t)$ is the arc-length parameterization of $\de_+$ given by~\eqref{delta}. In other words,
\begin{equation}\label{Nd+}
	N(\de_+(t))=-\cos \rho_{\de_+}(t) \, {\bf j}+\sin \rho_{\de_+}(t)\, {\bf v}_-,
	\qquad \forall t\in [0,l].
\end{equation}
Then, $\rho_{\de_+} (0)=0$, $\rho_{\de_+} (l)=\pi -\omega$ and $\rho_{\de_+} \colon [0,l]\to [0,\pi-\omega]$ is strictly increasing. In particular,
\begin{equation}\label{Nz+}
N({\bf z}_+)=\left( \frac{\sin \omega }{\sqrt{2}},-\frac{\sin \omega }{\sqrt{2}},\cos \omega ,0\right).
\end{equation}
Moreover, the inward unit conormal of $\Sigma_{l,\omega}$ along $\de_+$ is
\begin{equation}\label{nudelta}
\nu_{\delta_+}(t)=\sin \rho_{\de_+}(t)\, \bj +\cos \rho_{\de_+}(t)\, {\bf v}_-,\qquad \forall t\in [0,l].
\end{equation}

\item \label{3.30-7}
(Variation of $N$ along $\beta_+$). Recall the totally geodesic two-sphere $\esf^2_{\be_+}$ defined in~\eqref{defspheres}. Then, $\esf^2_{\be_+}$ is tangent to $\Sigma_{l,\omega}$ at ${\bf z}_+$.
Given $r\in [0,\overline{r}(l,\omega)]$, let $\rho_{\beta_+}(r)$ be the oriented angle at $\beta_+(r)$ between the tangent plane to $\Sigma_{l,\omega}$ and that of $\esf^2_{\be_+}$, where $r\in [0,\overline{r}(l,\omega)]\mapsto \be_+(r)$ is the arc-length parameterization of $\be_+$ given by~\eqref{beta}, i.e.,
\begin{equation}\label{Nb+}
N(\be_+(r))=\cos \rho_{\be_+}(r)\, N({\bf z}_+)
+\sin \rho_{\be_+}(r) \, \de_+'(l),
\qquad \forall r\in [0,\overline{r}].
\end{equation}
Then $\rho_{\beta_+}(0)=0$ and $\rho_{\beta_+}\colon [0,\overline{r}]\to [0,\theta_{\beta_+}]$ is strictly increasing, where $\theta_{\beta_+}:=\rho_{\beta_+}(\overline{r})$ is given by 
\begin{equation}\label{varNbeta}
\cos\theta _{\beta _+}(l,\omega)=\frac{\cos l}{\sqrt{\cos^2l+\sin^2\omega}},\qquad \theta_{\beta_+}\in (0,\pi/2).
\end{equation}
In particular, 
\begin{equation}\label{Ny+}
N({\bf y}_+)={\bf J}_{\alpha}(l,\omega),
\end{equation}
where ${\bf J}_{\a}(l,\omega)$ is the unit normal vector to $\esf^2_{\a}$ given by~\eqref{Ja}. Moreover, the inward unit conormal of $\Sigma_{l,\omega}$ along $\be_+$ is
\begin{equation}\label{etabeta}
\nu_{\beta_+}(r)=\sin\rho_{\be_+}(r)\, N({\bf z}_+)-\cos\rho_{\be_+}(r)\, \de_+'(l),\qquad \forall r\in [0,\overline{r}].
\end{equation}

\item \label{3.30-8} 
(Variation of $N$ along $\a_+$).
Recall the totally geodesic two-sphere $\esf^2_{\a}$ defined in~\eqref{defspheres}. Then, $\esf^2_{\a}$ is tangent to $\Sigma_{l,\omega}$ at ${\bf y}_+$. Given $s\in [0,\overline{s}(l,\omega)]$, let $\rho_{\a_+}(s)$ be the oriented angle at $\a_+(s)$ between the tangent plane to $\Sigma_{l,\omega}$ and that of $\esf^2_{\a}$, where $s\in [0,\overline{s}(l,\omega)]\mapsto \a_+(s)$ is the arc-length parameterization of $\a_+$ such that $\a_+(0)={\bf y}_+$ and $\a_+(\overline{s}(l,\omega))={\bf x}$ (here $2\overline{s}(l,\omega)$ is the length of $\a$, see~\eqref{23a}), i.e.,
\begin{equation}\label{Na+}
N(\a_+(s))=\cos \rho_{\a_+}(s)\, N({\bf y}_+)-\sin \rho_{\a_+}(s) \, \be_+'(\overline{r}), \qquad \forall s\in [0,\overline{s}(l,\omega)].
\end{equation}
Then, $\rho_{\a_+} \colon [0,\overline{s}(l,\omega)]\to [0,\theta_{\a_+}]$ is strictly increasing, $\rho_{\a_+} (0)=0$, and $\rho_{\a_+}(\overline{s}(l,\omega))=\theta_{\a_+}$ 
for some $\theta_{\alpha_+}\in (0,\pi/2)$. Moreover, $N(\by_+)$ and $\be_+'(\overline{r})$ form an orthonormal basis of the orthogonal complement of the plane of the great circle that contains $\a$, that is,
\begin{equation}\label{baseNy}
\{ \bi ,{\bf x}\}^{\perp}=\mbox{Span}\{ N(\by_+),\be_+'(\overline{r})\}.
\end{equation}
Recall that the angle $\vartheta=\vartheta(l,\omega)$ between $\esf^2_{\bf x}$ and $\esf^2_{\a}$, defined in \eqref{SxSa}, lies in $(0,\pi/2)$ since $(l,\omega)\in\mathfrak{C}_1$. Then for all $s\in [0,\overline{s}(l,\omega)]$,
\begin{gather}
0\leq \rho_{\a_+}(s)<\vartheta <\frac{\pi}{2}, \label{rhoalphabound}
\\
N(\alpha_+(s))
=\frac{\sin(\vartheta-\rho_{\alpha_+}(s))}{\sin\vartheta}\,{\bf J}_\alpha
+\frac{\sin\rho_{\alpha_+}(s)}{\sin\vartheta}\,{\bf J}_{\bf x}. \label{NalphaJs}
\end{gather} 
Thus, for $s\in (0,\overline{s}]$, $N(\alpha_+(s))$ lies in the open convex sector bounded by ${\bf J}_{\alpha}$ and ${\bf J}_{\bf x}$ in $\mbox{Span}\{ \bi ,{\bf x}\}^{\perp}$.

\item \label{3.30-3}
The function $\mathcal{V}_{{\bf i},{\bf j}}:=\langle N,\mathbf{K}_{{\bf i},{\bf j}}\rangle $ is a 
non-negative Jacobi function on $\Sigma_{l,\omega}$ which is positive in $\Sigma_{l,\omega}
\setminus \mathcal{P}_{l,\omega}$ and does not vanish identically along $\mathcal{P}_{l,\omega}$. In particular:
\begin{enumerate}[(8.A)]
\item The first Dirichlet eigenvalue of $-\mathcal{J}$ in $\Sigma_{l,\omega}$ is positive.
\item $\Sigma_{l,\omega}$ is a $\mathbf{K}_{{\bf i},{\bf j}}$-graph: the projection $\operatorname{pr}({\bf p})=(p_i,p_j)$, whose fibers in $\esf^3$ are the orbits of $\mathbf{K}_{{\bf i},{\bf j}}$, maps $\Sigma_{l,\omega}$ homeomorphically onto the closed disk $\overline{\Omega}=\operatorname{pr}(U_{l,\omega})$, and it is a local diffeomorphism on $\Sigma_{l,\omega}\setminus \mathcal{P}_{l,\omega}$.
\item $\Sigma_{l,\omega}$ is the unique compact minimal surface contained in $U_{l,\omega}$ with boundary $\mathcal{P}_{l,\omega}$ (among compact, possibly immersed minimal surfaces in $U_{l,\omega}$
with this boundary; for immersed competitors, equality means equality of images).
\end{enumerate}
\end{enumerate}
\end{theorem}
\begin{proof}
The extension across the open edges was recalled after Theorem~\ref{thm3.29}. At each vertex the incident edges are orthogonal (Section~\ref{sec4.6}) and lie
in a supporting sphere of $U_{l,\omega}$ (Lemma~\ref{lem3.13}); the interior of $\Sigma_{l,\omega}$ lies strictly on one side. Lawson's local reflection argument~\cite[Lemmas~4.2--4.3]{la3} gives the asserted extension in item~1; indeed, the height over that sphere changes sign in the four reflected sectors and vanishes
only on their axes, so the leading harmonic term of the height function has degree two. A branch point for the inclusion of $\Sigma_{l,\omega}$ would then have degree two and make the two incident image tangents
collinear, contrary to their right angle. This proves item~\ref{3.30-1}.

Since $\Sigma_{l,\omega}$ is area-minimizing among disks in $U_{l,\omega}$ with boundary $\mathcal P_{l,\omega}$, a standard cut-and-paste argument ensures that $\Sigma_{l,\omega}$ is embedded. As $\mathcal R _2(\mathcal P_{l,\omega}) = \mathcal P_{l,\omega}$, the same idea implies that $\mathcal R _2(\Sigma_{l,\omega}) = \Sigma_{l,\omega}$. The remaining assertions of item~\ref{3.30-2} are immediate.

Next we prove item~\ref{3.30-4}. The umbilic points of $\Sigma_{l,\omega}$ are the zeros of its Hopf differential $\mathcal{Q}\, (dz)^2$, where $z$ is a local conformal parameter; they form a finite set, because $\Sigma_{l,\omega}$ is not totally geodesic and extends analytically across $\mathcal{P}_{l,\omega}$ (item~\ref{3.30-1}).

We first show that $\bx$ is an umbilic point of $\Sigma_{l,\omega}$. Since $\mathcal{R}_2$ preserves $\Sigma_{l,\omega}$ (item~\ref{3.30-2}) and fixes both $\bk$ and $N(\bk)=-\bj$, it holds $\mathcal{R}_2\circ N=N\circ \mathcal{R}_2$. The great circle that contains $\a$ is invariant under $\mathcal{R}_2$ and is not contained in $\mathcal{S}_2$ (Section~\ref{secx}), so its plane contains $\bi$. As $N$ is orthogonal to this plane along $\a$, $\mathcal{R}_2$ fixes $N$ at every point of $\a$. Let $s\in [-\overline{s},\overline{s}]\mapsto \a(s)$ be the arc-length parameterization of $\a$ such that $\a(0)={\bf x}$, where $\overline{s}$ is given by~\eqref{23a}. Then $\a(-s)=\mathcal{R}_2(\a(s))$, hence $N(\a(-s))=\mathcal{R}_2(N(\a(s)))=N(\a(s))$ and $\frac{d(N\circ \a)}{ds}(0)=0$. Thus $\a'(0)$ lies in the kernel of the shape operator of $\Sigma_{l,\omega}$ at $\bx$, which is symmetric and has zero trace; so it vanishes, and ${\bf x}$ is umbilic.

Since each edge of $\mathcal P_{l,\omega}$ is contained in a geodesic of $\esf^3$,
\begin{equation}\label{7a}
\Re(\mathcal Q)=0 \quad\mbox{along $\mathcal P_{l,\omega}$,}
\end{equation}
in a conformal parameter $z=u+iv$ that maps the edge into $\{v=0\}$.

The next step consists of proving that $\S_{l,\omega}$ has no other umbilic points besides $\bx$. Recall that the index of 
the principal directions field at any interior umbilical point $p \in \S_{l,\omega}$ is negative, and given by~\eqref{index}
where $n\in \N$, $n\geq 3$, is the number of local analytic arcs crossing at $p$ in the equiangular system $\S_{l,\omega}\cap \esf^2_{p,N(p)}$. Formula~\eqref{index} can be extended to non-umbilic interior points, where $n=2$ and $i(p)=0$. A consequence of~\eqref{7a} is that we can apply the Poincaré-Hopf index theorem on the topological disk $\S_{l,\omega}$ to the principal directions field, having in mind that in order to compute the index of the umbilic points lying in the interior of each of the geodesic arcs in the regular part of $\mathcal{P}_{l,\omega}$, we extend $\mathcal{Q}$ analytically by rotation of angle $\pi$ with respect to the corresponding geodesic arc~\cite{hf1} (equivalently, we must count half of the quantity in equation~\eqref{index}, called the {\it semi-index} at $p\in \mathcal{P}_{l,\omega}\setminus \set{\bk,\by_{\pm},\bz_{\pm}}$). By the argument of Choe~\cite[Lemma~2]{Choe}, stated there for surfaces bounded by lines of curvature and applied here to $i\mathcal Q$, which is real along the edges by~\eqref{7a}, we can estimate $i(p)$ in the following cases:
\begin{itemize}
	\item If $p\in \set{{\bf k},\by_{\pm},\bz_{\pm}}
	=\{ {\bf p}_h\ | \ h=1,\ldots ,5\}$, then $i(p) \leq 1/4$; 
	here we are using that the angle of $\mathcal{P}_{l,\omega}$ at each vertex  is less than $\pi$ and~\cite[Lemma 2(c)]{Choe}.
	\item $i(\bx)  \leq - 1/4$ by~\cite[Lemma 2(b)]{Choe}.
\end{itemize}
Using the Poincaré-Hopf index theorem, we have  
\begin{equation}
	\label{PH}
	1=\chi(\Sigma_{l,\omega}) \leq 
	\sum_{h=1}^5 i({\bf p}_h ) + i(\bx) +\mathcal I \leq 
	\frac{5}{4}-\frac{1}{4}+ \mathcal I \leq 1 ,
\end{equation}
where $\mathcal I \leq 0$ is the sum of the indices of umbilical points of $\S_{l,\omega} \setminus \set{{\bf k},\by_{\pm},\bz_{\pm}, {\bf x}}$ (we understand that $\mathcal I =0$ if there are no such umbilical points). Now, we deduce that equality holds in \eqref{PH}, which implies that $i({\bf p}_h)=1/4$ (hence ${\bf p}_h$ is not umbilic), $h=1,\ldots ,5$, $i({\bf x})=-1/4$ and $\mathcal{I}=0$. Hence, ${\bf x}$ is the unique umbilic point of $\S_{l,\omega}$, and the order of contact of $\S_{l,\omega}$ with $\esf^2_{{\bf x},N({\bf x})}$ is 2. This proves item~\ref{3.30-4} of the theorem.

As $\g$ is an arc of reflective symmetry of $\Sigma_{l,\omega}$ in $\mathcal S_2$ (item~\ref{3.30-2}), $N$ is tangent to $\mathcal S_2$ and orthogonal to $\g$ along $\g$, and the strict convexity of $\g \setminus \{ {\bf x}\}$ follows directly from items~\ref{3.30-2} and~\ref{3.30-4}. This proves item~\ref{3.30-5}.

We next prove item~\ref{3.30-6}. Recall that we had oriented $\Sigma_{l,\omega}$ so that $N({\bf k})=-{\bf j}$. The ordered basis in item~(\ref{4.C}) at the point ${\bf k}$ is $\{ {\bf k},{\bf v}_+,-{\bf v}_-,-{\bf j}\}$, which is  positively oriented with respect to $\{ {\bf e},{\bf i},{\bf j}, {\bf k}\}$. Hence, by item~(\ref{4.D}), we can express $N(\de_+(t))$ as in~\eqref{Nd+} for some analytic function $\rho_{\de_+}$ defined in $[0,l]$. Clearly, $\rho_{\de_+}(0)=0$. By the last assertion of item~2 of Proposition~\ref{PropLawson} and item~\ref{3.30-4}, $\rho_{\de_+}'$ has no zeros; hence $\rho_{\de_+}$ is strictly monotonic. The sense of rotation is fixed by the inward conormal $\nu_{\delta_+}$ of $\Sigma_{l,\omega}$. Along
$\de_+$, the orthogonal complement of the plane of $\G_{\bk ,{\bf v}_+}$ is the fixed plane $\mbox{Span}\{ \bj ,{\bf v}_-\}$, which therefore contains both $N$ and $\nu_{\delta_+}$; this plane is invariant under parallel transport along $\de_+$. By~\eqref{Nd+}, $\nu_{\delta_+}$ is given by~\eqref{nudelta},
the sign being fixed at $t=0$ by $\nu_{\delta_+} (0)={\bf v}_-$: the interior angle of $\mathcal P_{l,\omega}$ at $\bk$ is the sector bounded by ${\bf v}_+$ and ${\bf v}_-$. Now
the function ${\bf p}\in \Sigma_{l,\omega}\mapsto \meta{{\bf p}}{\bj}$ vanishes on $\de_+\subset \mathcal S_3$ and is non-negative on
$\Sigma_{l,\omega}$, because $\Sigma_{l,\omega}\subset U_{l,\omega}\subset \overline{\B_3^+}$ (item~3 of Lemma~\ref{lem3.13}); hence its inward derivative $\meta{\nu_{\delta_+}(t)}{\bj}=\sin \rho_{\de_+}(t)$ is non-negative, so $\rho_{\de_+}$ takes values in $[0,\pi ]$. Being monotone and vanishing at $t=0$, it is strictly increasing in $[0,l]$. Since  $\nu_{\delta_+}(l)=\beta_+'(0)=\sin\omega\,\bj-\cos\omega\,{\bf v}_-$,
equation~\eqref{nudelta} gives $\rho_{\delta_+}(l)=\pi-\omega\in(\pi/2,\pi)$.
Now item~\ref{3.30-6} is proved.

The argument to prove item~\ref{3.30-7} follows the same lines as that of item~\ref{3.30-6}. The ordered basis in item~(\ref{4.C}) at the point ${\bf z}_+$ is $\{ {\bf z}_+,\beta_+'(0),\de_+'(l),N({\bf z}_+)\}$, which is positively oriented with respect to $\{ {\bf e},{\bf i},{\bf j}, {\bf k}\}$.
We express $N(\be_+(r))$ as in~\eqref{Nb+} for some analytic function $\rho_{\be_+}=\rho_{\be_+}(r)$ defined in $[0,\overline{r}(l,\omega)]$. As before, $\rho_{\be_+}(0)=0$ and $\rho_{\be_+}$ is monotonic by item~\ref{3.30-4}. Moreover $\be_+\subset\esf^2_{\a}$, and \eqref{Ja}, \eqref{Nz+} give
\[
{\bf J}_{\a}=\cos\theta_1\, N({\bf z}_+)+\sin\theta_1\, {\bf w}_+, \qquad \mbox{ where }
\theta_1:=\arctan(\sin\omega/\cos l)\in(0,\pi/2).
\]
By \eqref{Nb+}, the inward conormal $\nu_{\beta_+}$ along $\be_+$ is given by~\eqref{etabeta}, the sign being fixed at $r=0$ by $\nu_{\beta_+}(0)=-{\bf w}_+=-\de_+'(l)$.
Since the functions ${\bf p}\in \Sigma_{l,\omega}\mapsto \meta{\bf p}{N({\bf z}_+)}$ and ${\bf p}\in \Sigma_{l,\omega}\mapsto-\meta{\bf p}{{\bf J}_{\a}}$ vanish on $\be_+$ and are $\geq0$ on $U_{l,\omega}$
(by items~3 and~\ref{lem3.13-5} of Lemma~\ref{lem3.13}; note that $\meta{{\bf z}_-}{N({\bf z}_+)}=\sin l\sin\omega >0$), their inward derivatives give $\sin\rho_{\be_+}(r)\geq0$, $\sin(\theta_1-\rho_{\be_+}(r))\geq0$, so $0\leq\rho_{\be_+}(r)\leq\theta_1$.
At $\by_+$ the tangent plane is that of $\esf^2_{\a}$, so $N(\by_+)=\pm{\bf J}_{\a}$; hence
$\rho_{\be_+}(\overline r)=\theta_1$, which is \eqref{Ny+} and \eqref{varNbeta}. Being monotone with $\rho_{\be_+}(0)=0<\rho_{\be_+}(\overline{r})$, the function $\rho_{\be_+}$ is strictly increasing in $[0,\overline{r}]$, and $\theta_{\beta_+}=\theta_1\in (0,\pi/2)$. This proves item~\ref{3.30-7}.

The proof of item~\ref{3.30-8} is also similar to that of the previous two items. We express $N(\a_+(s))$ as in~\eqref{Na+} for some analytic monotonic function $\rho_{\a_+}=\rho_{\a_+}(s)$ with $\rho_{\a_+}(0)=0$. The great circle containing $\a$ is $\esf^3\cap\operatorname{Span}\{\bi,\bx\}$, because it meets
$\mathcal S_2$ orthogonally at $\bx$. Hence $N(\by_+)$ and
$\be_+'(\overline r)$ form an orthonormal basis of
$\{\bi,\bx\}^{\perp}$, which is~\eqref{baseNy}; this plane also contains ${\bf J}_{\bf x}$.
By \eqref{Ny+} and items~4 and~\ref{lem3.13-5} of Lemma~\ref{lem3.13}, we have
\[
\meta{{\bf J}_{\bf x}}{N(\by_+)}=\cos \vartheta, \qquad \mbox{ where }\vartheta\in (0,\pi/2) \mbox{ is the angle~\eqref{SxSa}},
\]
and $\meta{{\bf J}_{\bf x}}{\be_+'(\overline{r})}<0$, because $r\mapsto \meta{\be_+(r)}{{\bf J}_{\bf x}}$ is non-negative on $[0,\overline{r}]$ (as $\be_+\subset U_{l,\omega}$), positive at $r=0$ and zero at $r=\overline{r}$. Hence,
\begin{equation}\label{Jxcl}
{\bf J}_{\bf x}=\cos \vartheta \, N(\by_+)-\sin \vartheta \, \be_+'(\overline{r}).
\end{equation}
By \eqref{Na+}, the inward conormal along $\a_+$ is
\[
\nu_{\a_+}=-\sin\rho_{\a_+}N(\by_+)-\cos\rho_{\a_+}\be_+'(\overline r), \]
the sign being fixed at $s=0$ by $\nu_{\a_+}(0)=-\be_+'(\overline r)$.
The functions
${\bf p}\in \Sigma_{l,\omega}\mapsto -\meta{\bf p}{{\bf J}_{\a}}$, ${\bf p}\in \Sigma_{l,\omega}\mapsto \meta{\bf p}{{\bf J}_{\bf x}}$ vanish on $\a$, are positive inside $\Sigma_{l,\omega}$ (by item~\ref{3.30-2}) and satisfy $\Delta f=-2f$; by Hopf's lemma their inward derivatives
$\sin\rho_{\a_+}$, $\sin(\vartheta-\rho_{\a_+})$ are positive for $0<s\leq\overline s$. Hence $0<\rho_{\a_+}<\vartheta<\pi/2$ there, which together with $\rho_{\a_+}(0)=0$ is~\eqref{rhoalphabound}. Being monotone, $\rho_{\a_+}$ is strictly increasing in $[0,\overline{s}]$, and $\theta_{\a_+}=\rho_{\a_+}(\overline{s})\in (0,\pi/2)$. Finally, solving~\eqref{Jxcl} for $\be_+'(\overline{r})$ and substituting into~\eqref{Na+}, taking into account~\eqref{Ny+}, we obtain~\eqref{NalphaJs}. This proves item~\ref{3.30-8}.

Regarding item~\ref{3.30-3}, observe that $\mathcal{V}_{{\bf i},{\bf j}}({\bf p})= \det(N_{\bf p},{\bf p},{\bf i},{\bf j})$ for each ${\bf p}\in \S_{l,\omega}$. 
Using~\eqref{delta} and~\eqref{Nd+} we get
\[
(\mathcal{V}_{{\bf i},{\bf j}}\circ \de_+)(t)=\frac{\cos t\sin \rho_{\de_+}(t)}{\sqrt{2}}.
\]
Therefore $\mathcal{V}_{{\bf i},{\bf j}}\circ \de_+$ is positive in $(0,l]$ and vanishes at $t=0$.

Similarly, \eqref{10a}, \eqref{Nb+}, \eqref{Nz+} and $\de_+'(l)={\bf w}_+$ give
\begin{equation}\label{Vijbeta+}
(\mathcal{V}_{{\bf i},{\bf j}}\circ \be_+)(r)  = \frac{1}{\sqrt{2}}
\left[ \cos l \sin \omega \cos r \cos \rho_{\be_+}(r) 
+ \left(\cos r - \sin l \cos \omega \sin r\right)\sin \rho_{\be_+}(r)\right].
\end{equation}
Since $0\leq\rho_{\be_+}<\pi/2$ by item~\ref{3.30-7}, the first summand in the preceding expression for
$\mathcal V_{\bi,\bj}\circ\be_+$ is positive, and we claim that the second one is nonnegative. To see this, note that by \eqref{rbar1}, $\tan r\leq\cos\omega/\sin l$ on this interval.
Hence $\cos r-\sin l\cos\omega\sin r
\geq \cos r\sin^2\omega>0$ as claimed.
Thus $\mathcal{V}_{{\bf i},{\bf j}}$ is positive along $\be_+$.

As for the values of  $\mathcal{V}_{{\bf i},{\bf j}}$ along $\a_+$, 
we will use a geometric argument. Observe that, from \eqref{16c} (with $r=\overline{r}$) and \eqref{Ja}, we have
\begin{equation}
\label{vija1}
\meta{{\bf J}_{\alpha}}{\mathbf{K}_{\bi , \bj } (\alpha_+ (s))} = \frac{\sin l \sin \omega }{\sqrt{2}} \left(\sin s + \sqrt{\frac{\cos^2 l+\sin^2 \omega}{\sin^2 l+\cos^2 \omega}} \cos s\right)>0 , 
\end{equation}
for all $s\in[0,\overline{s}]$. 
By~\eqref{rhoalphabound}, the first coefficient in \eqref{NalphaJs} is positive and the second nonnegative. Moreover, \eqref{Jx} gives $({\bf J}_{\bf x})_k=0$ and
$({\bf J}_{\bf x})_e>0$, whence
$\langle{\bf J}_{\bf x},\mathbf{K}_{\bi,\bj}(\alpha_+(s))\rangle>0$.
Together with \eqref{vija1}, this proves that $\mathcal V_{\bi,\bj}$ is positive along $\alpha_+$.

Since $\Sigma_{l,\omega}$ is area-minimizing, the first Dirichlet
eigenvalue $\lambda_1$ of $-\mathcal J$ is nonnegative. Since $\mathbf{K}_{{\bf i},{\bf j}}$ is $\mathcal R_2$-invariant and $N\circ\mathcal R_2=\mathcal R_2\circ N$, $\mathcal V_{\bi,\bj}\circ\mathcal R_2=\mathcal V_{\bi,\bj}$. If $\lambda_1=0$, Green's identity with its positive first eigenfunction (which is smooth up to $\partial\Sigma_{l,\omega}$: by item~\ref{3.30-1}, $\Sigma_{l,\omega}$ extends across its edges and vertices, and the eigenfunction extends by odd reflection across each edge) and the Jacobi function $\mathcal V_{\bi,\bj}$ contradicts Hopf's lemma,
because $\mathcal V_{\bi,\bj}$ vanishes at $\bk$ and is positive on $\de_+\setminus\{\bk\}$, $\be_+$ and $\a_+$, hence also on their $\mathcal{R}_2$-reflected arcs; so $\mathcal V_{\bi,\bj}\geq0$ on $\partial \Sigma_{l,\omega}$ and is positive on an open boundary arc. Thus $\lambda_1>0$, proving item~(8.A). Hence item~\ref{lem5.2.2} of Lemma~\ref{lem:spectralMP} (with $q=|A|^2+2$) 
gives $\mathcal V_{\bi,\bj}>0$ in $\Sigma_{l,\omega}\setminus\mathcal P_{l,\omega}$.

For item~(8.B), put $t(p)=\arctan(p_e/p_k)$; $t(p)$ is single-valued on $U_{l,\omega}\Subset\B_4^+$ and satisfies $dt(\mathbf{K}_{{\bf i},{\bf j}})=1$. Let $F_\alpha$ be the boundary face of $U_{l,\omega}$
with vertices $\bz_+,\by_+,\by_-,\bz_-$ (the quadrilateral $Q_{l,\omega}$ of item~3 of Lemma~\ref{lem3.13}).
Each orbit of $\mathbf{K}_{{\bf i},{\bf j}}$, traversed in the direction of increasing $t$, exits $U_{l,\omega}$ through $F_\alpha$, and does so exactly once. Indeed, by items~\ref{lem5.1.3} and~\ref{lem3.13-5} of Lemma~\ref{lem3.13}, $U_{l,\omega}$ is the set where the five heights $\meta{\cdot}{{\bf n}}$, ${\bf n}\in \{ \bj ,{\bf J}_\bx ,N({\bf z}_+),N({\bf z}_-),-{\bf J}_\a \}$, are non-negative, and $F_\a$ is its part where the last one vanishes. Now, $\meta{\mathbf{K}_{{\bf i},{\bf j}}({\bf p})}{{\bf n}}=n_e\, p_k-n_k\, p_e$ vanishes for ${\bf n}=\bj$, is positive on $\B_4^+$ for ${\bf n}={\bf J}_\bx$ and ${\bf n}=N({\bf z}_\pm)$ (see \eqref{Jx}, \eqref{Nz+}), and for ${\bf n}={\bf J}_\a$ it is a positive multiple of $\sqrt{2}\cos l\, p_k+\sin l\, p_e$ (see \eqref{Ja}), which is positive at the five vertices of $U_{l,\omega}$ by \eqref{zpm}, \eqref{10a} and \eqref{rbar1}, hence on $U_{l,\omega}$. So, along an orbit in $\B_4^+$, the first four heights do not decrease, and the last one decreases strictly at the points of $U_{l,\omega}$, where $t$ is bounded.

Consequently, $\operatorname{pr}$ is injective on $F_\a$, $\operatorname{pr}(U_{l,\omega})=\operatorname{pr}(F_\alpha)=:\overline\Omega$ is a closed disk, and $\operatorname{pr}$ maps $\mathcal P_{l,\omega}$ injectively onto $\partial\Omega =\operatorname{pr}(\partial F_\a)$; on $\delta_+\cup \delta_-$, whose image is $\operatorname{pr}([\bz_-,\bz_+])$, this holds because
$\operatorname{pr}(\delta_\pm(s))=(\pm\sin s/\sqrt2,0)$ and $l\leq\pi/2$. Since
$\langle N,\mathbf{K}_{{\bf i},{\bf j}}\rangle>0$ in the interior of $\Sigma_{l,\omega}$, the restriction of
$\operatorname{pr}$ to this interior is a local diffeomorphism. Hence $\operatorname{pr}$ maps the interior of $\Sigma_{l,\omega}$ homeomorphically onto $\Omega$~\cite[Lemma~27]{CasasRamirezRos2011}, and so $\Sigma_{l,\omega}$ homeomorphically onto $\overline{\Omega}$, which proves item (8.B).

Finally, let $M\subset U_{l,\omega}$ be a compact connected minimal
surface with boundary $\mathcal P_{l,\omega}$. By the maximum principle, no interior point of $M$ lies on $\partial U_{l,\omega}$: otherwise $M$ would be contained in one of the five two-spheres that support $U_{l,\omega}$, and none of them contains $\mathcal P_{l,\omega}$. As $\operatorname{pr}$ is an open map on $\B_4^+$ and $\operatorname{pr}(U_{l,\omega})=\overline{\Omega}$, we get $\operatorname{pr}(M\setminus \mathcal P_{l,\omega})\subset \Omega$. If
$t_\Sigma\colon \overline{\Omega}\to\mathbb R$ is the height of the graph obtained in (8.B), then the function $f=t-t_\Sigma\circ\operatorname{pr}\colon M\to \mathbb{R}$ vanishes on $\mathcal P_{l,\omega}$, since $M$ and $\Sigma_{l,\omega}$ have the same boundary. A positive maximum or a negative minimum of $f$ would be attained at a point of $M\setminus \mathcal P_{l,\omega}$, and it would give a one-sided contact between $M$ and a rotation of
$\Sigma_{l,\omega}$ at a point which is interior to both surfaces. By the interior maximum principle, $f$ would be constant around that point, hence on the connected surface $M$, which is impossible because $f=0$ on $\mathcal P_{l,\omega}$. Thus
$f=0$ and $M=\Sigma_{l,\omega}$. The same argument on the source of an
immersed competitor gives equality of images. This proves item~(8.C).
Now the proof of the theorem is complete.
\end{proof}

\begin{remark}
{\rm 
By item~\ref{3.30-5} of Theorem~\ref{thm3.30}, $\g \setminus \{ {\bf x}\}$ is strictly convex and $N|_{\g}$ is a unit normal of $\g$ in $\mathcal{S}_2$. Moreover, $N|_{\g}$ is the one pointing
towards the non-convex side. Equivalently, writing
$\nabla_{\g '}\g '=-\kappa\, N|_{\g}$ for an arc-length parameterization of $\g$ with
$\g (0)=\bk$,
\begin{equation}\label{kappapos}
	\kappa >0\qquad \mbox{on }\g \setminus \{ {\bf x}\} .
\end{equation}
Indeed, $N(\bk )=-\bj$ by \eqref{Nkj}, and $\meta{\g}{\bj}\geq 0$ along $\g$, because $\Sigma_{l,\omega}\subset U_{l,\omega}\subset\overline{\B_3^+}$ (item~3 of Lemma~\ref{lem3.13}); so
$\meta{\g ''(0)}{\bj}\geq 0$, which together with
$\g ''(0)=-\bk +\nabla_{\g '}\g '(0)$ and $\bk \perp \bj$ reads $\kappa (0)\geq 0$.
As $\kappa$ does not vanish on $\g \setminus \{ {\bf x}\}$, it is positive there.
}
\end{remark}

\section{The conjugate surfaces $\Sigma^*_{l,\omega}$}
\label{secConjugacy}

Fix $(l,\omega)\in\mathfrak C_1$ and let $\Sigma_{l,\omega}$ be the minimal disk with boundary $\mathcal P_{l,\omega}$ given by Theorem~\ref{thm3.30}.	
Its conjugate $\Sigma^*_{l,\omega}$ (Section~\ref{secConjugation}) is well-defined up to ambient isometries. It is a compact minimal disk in $\mathbb{S}^3$, intrinsically isometric to $\Sigma_{l,\omega}$, whose boundary consists of five geodesic arcs of reflective
symmetry (item~1 of Proposition~\ref{PropLawson}):
\begin{equation}\label{polygon}
	\Past _ {l,\omega}:= \delta ^*_+\cup\beta ^* _+\cup\alpha^*\cup \beta ^*_-\cup\delta ^*_-,
\end{equation}
where $\de^*_+$ (resp. $\beta ^*_+,\alpha^*,\beta ^*_-,\delta ^*_-$) denotes the boundary arc that corresponds to $\de_+\subset  \partial \Sigma_ {l,\omega}$ (resp. to $\beta _+,\alpha,\beta _-,\delta _-$) by conjugation. We will use a similar notation convention for other geometric objects associated to $\Sigma_{l,\omega}$ and $\Sigma ^*_{l,\omega}$, like the unit normals $N$, $N^*$ and the umbilic points ${\bf x}, {\bf x}^*$. We omit the parameters when no confusion arises.

Note that ${\bf x}$ is the unique umbilic point of $\Sigma_{l,\omega}$ (item~\ref{3.30-4} of Theorem~\ref{thm3.30}), so, by item~2 of Proposition~\ref{PropLawson}, $\beta^*_{\pm},\delta^*_{\pm}$ and both connected components of $\alpha^*\backslash\{{\bf x}^*\}$ are strictly convex {\it planar} curves; here, {\it planar} means contained in a totally geodesic two-sphere.

In order to determine uniquely the conjugate surface $\Sigma_{l,\omega}^*$ of $\Sigma_{l,\omega}$, we fix the sign of $J$ in Section~\ref{secConjugation} and eliminate the action of ambient isometries by normalizing so that the following conditions hold:

\begin{letteredlist}{G}
\item \label{list:conjugate-normalization-1} ${\bf k}\in \Sigma_{l,\omega}^*$ is the point that corresponds to ${\bf k}\in \Sigma_{l,\omega}$ after conjugation, and $N^*({\bf k})=N({\bf k})=-{\bf j}$.
	
\item \label{M2}
The totally geodesic two-sphere of $\esf ^3$ that contains $\de^*_+$ is $\mathcal S _2$. Hence, we have an arc-length parameterization of $\de^*_+$,
\begin{equation}\label{16a}
\de^*_+=\delta ^* _+ (t)\colon [0, l] \to \mathcal{S}_2.
\end{equation} 
We choose the sign of $J$ so that, locally around $\de ^* _+ (0) = \bk$, $\de ^*_+$ lies in $\overline{\B _3 ^+}$: changing the sign of $J$ changes the sign of the shape operator $J\circ A$ of $\Sigma^*_{l,\omega}$, hence that of the geodesic curvature at $\bk$ of the strictly convex arc $\de^*_+$ in $\mathcal S_2$ with respect to $N^*(\bk)=-\bj$.
	
\item \label{M3}
$(\de_+^*)'(0)={\bf e}$. Indeed, (\ref{list:conjugate-normalization-1}) and (\ref{M2}) give
$T_{\bk}\Sigma^*_{l,\omega}\cap T_{\bk}\mathcal S_2
=\operatorname{Span}\{\bee,\bi\}\cap
\operatorname{Span}\{\bee,\bj\}=\mathbb R\bee$,
so $(\de_+^*)'(0)=\pm\bee$; the isometry $(x_1,x_2,x_3,x_4)\mapsto (-x_1,-x_2,x_3,x_4)$ of $\esf^3$ fixes ${\bf j},{\bf k}$, preserves $\mathcal S_2$ and $\overline{\B_3^+}$, and reverses ${\bf e}$, so it preserves (\ref{list:conjugate-normalization-1}) and (\ref{M2}) and allows us to fix the sign.
\end{letteredlist}
Some observations are:
\begin{letteredlist}{H}
\item \label{list:conjugate-boundary-1} Since the arc $\g$ defined in item~\ref{3.30-2} of Theorem~\ref{thm3.30}  is a geodesic of reflective symmetry of $\Sigma_{l,\omega}$, its corresponding arc $\g^*$ in $\Sigma_{l,\omega}^*$ is a great circle arc in $\esf^3$ (item~1 of Proposition~\ref{PropLawson} applied to $\mathcal F$). As $\g^*$ contains ${\bf k}$ and $N^*({\bf k})= -{\bf j} $, then $\g^*\subset  \mathcal S _3$.  In addition, using that the conjugation preserves angles, we have that the angle between $\g^*$ and the tangent vector to $\de^*_+$ at ${\bf k}$ equals the angle between the tangent vector to $\g$ and that of $\de_+$ at ${\bf k}$, which is $\pi/4$. Hence, replacing $\Sigma^*_{l,\omega}$ by its image under $\mathcal{R}_2$ if necessary (which preserves (\ref{list:conjugate-normalization-1})--(\ref{M3})), the great circle that contains $\g^*$ passes through the point ${\bf v}_+=(\cos(\pi/4),\sin(\pi/4),0,0)$. With this choice $\Sigma^*_{l,\omega}$ is uniquely determined: an ambient isometry that preserves (\ref{list:conjugate-normalization-1})--(\ref{M3}) fixes $\bk$, $\bj$ and $\bee$ and preserves $\mathcal S_2$, so it is the identity or $\mathcal R_2$. Moreover, since $\Sigma_{l,\omega}$ and $\Sigma_{l,\omega}^*$ are isometric, we have that
\begin{equation}
\label{14a}
{\rm Length}(\g ^*)={\rm Length}(\g).
\end{equation}
	
\item \label{list:conjugate-boundary-2} The reflective symmetry $\mathcal{R}_2$ of $\Sigma_{l,\omega}$ (item~2 of Theorem~\ref{thm3.30}) produces after conjugation the rotation $\mathcal{R}^*_+$ of angle $\pi$ about the great circle $\G_{\bk,{\bf v}_+}\supset\g^*$, and $\mathcal R^*_+(\Sigma_{l,\omega}^*)
=\Sigma_{l,\omega}^*$. Since  $\mathcal R_2 ({\bf x})={\bf x}$ and $\mathcal R_2 (\alpha )=\alpha $, then $\mathcal R^*_+({\bf x}^*)={\bf x}^*$ and $\mathcal R^*_+(\alpha^*)=\alpha^*$. The same argument applied to $\de_-=\mathcal{R}_2(\de_+)$ and $\be_-=\mathcal{R}_2(\be_+)$ gives that $\de_-^*=\mathcal{R}^*_+(\de_+^*)$ and $\be_-^*=\mathcal{R}^*_+(\be_+^*)$. 
	
\item \label{list:conjugate-boundary-3} As $\de_+^*$ (resp. $\be_+^*, \a^*$) is a curve of reflective symmetry of $\Sigma_{l,\omega}^*$ in $\mathcal{S}_2$ (resp. in the totally geodesic two-spheres $\esf ^2 _{\be_+^*},\esf ^2 _{\a^*}$ containing $\be_+^*, \a^*$), the restriction to $\de_+^*$ (resp. $\be_+^*, \a^*$) of the unit normal vector $N ^*$ to $\Sigma_{l,\omega}^*$ is everywhere tangent to $\mathcal{S}_2$ (resp. to $\esf ^2 _{\be_+^*},\esf ^2 _{\a^*}$).  Since $\alpha^*$ is not a great circle arc, it uniquely determines the totally geodesic two-sphere $\esf^2_{\a^*}$	containing it. Hence, by {\rm (\ref{list:conjugate-boundary-2})}, $\mathcal R^*_+(\esf^2_{\a^*})=\esf^2_{\a^*}$. Furthermore, $N^*({\bf x}^*)$ together with the tangent vector of $\a^*$ at  ${\bf x}^*$ produce an orthonormal basis of $T_{{\bf x}^*}\esf ^2 _{\a^*}$. Therefore,  $\g^*$ is orthogonal to $\esf ^2 _{\a^*}$ at ${\bf x}^*$. In particular, if Length$(\gamma)\leq\pi/2$, we have from \eqref{14a}  that
\begin{equation}\label{15a}
d_{\esf ^3} ({\bf k} , \bx ^*) = d_{\esf ^3} ({\bf k} , \esf ^2 _{\a^*}).
\end{equation}
	
\item \label{list:conjugate-boundary-4} By item~2 of Proposition~\ref{PropLawson}, we have the following expression for the geodesic curvature $\kappa _{\de^*_+}$ of $\de^*_+$ in $\mathcal S _2$:
\begin{equation}\label{17'}
\kappa _{\de^*_+}(t)=\frac{d\rho_{\de_+}}{dt}(t),\quad \mbox{for all }t\in [0,l],
\end{equation}
where $\rho_{\de_+}\colon [0,l]\to [0,\pi-\omega]$ is the strictly increasing function introduced in item~\ref{3.30-6} of Theorem~\ref{thm3.30}; here $\kappa_{\de_+^*}>0$ denotes the curvature with respect to
$-N^*$: $N^*(\bk)=-\bj$, whereas the curvature vector points towards $\B_3^+$.
	
By the Frenet equations, with arc-length parametrization,
\begin{equation}\label{Frenet1*}
(N^*\circ \de^*_+)'=\kappa _{\de^*_+} \, (\de^*_+)',
\end{equation}
hence, by~\eqref{17'},
\begin{equation}\label{19}
{\rm Length}(N^*\circ\de_+^*)
=\int_0^l\rho_{\de_+}'(t)\,dt=\pi-\omega.
\end{equation}
\end{letteredlist}

Let $\a_+^*\subset\a^*$ be the arc corresponding to $\a_+$ by conjugation, which joins $\by_+^*$ to $\bx^*$. Since conjugation preserves lengths and, by 
{\rm (\ref{list:conjugate-boundary-3})}, $N^*$ is a unit normal
to $\be_+^*$ and $\a_+^*$ in their respective two-spheres,
the Frenet equations and item~2 of Proposition~\ref{PropLawson}
give
\begin{equation}\label{lengthsconj}
\begin{array}{ll}
{\rm Length}(\be_+^*)=\overline r(l,\omega), & {\rm Length}(N^*\circ\be_+^*)=\theta_{\be_+},\\[2pt]
{\rm Length}(\a_+^*)=\overline s(l,\omega), & {\rm Length}(N^*\circ\a_+^*)=\theta_{\a_+}.
\end{array}
\end{equation}
These four numbers are smaller than $\pi/2$ by~\eqref{rbar1}, \eqref{23a} and items~\ref{3.30-7}--\ref{3.30-8} of Theorem~\ref{thm3.30}.

Our goal is to solve the closing problem in the following sense.

\begin{definition}\label{defclosing}
A pair $(l,\omega)\in\mathfrak C_1$ is a solution of the closing problem if there is a closed embedded minimal surface $\Sigma^*\subset \esf^3$ of genus two, invariant under the group $D_{4h}$ of Section~\ref{sec2.1} and normalized as in Section~\ref{SectAnti} (that is, $N^*(\bk)=-\bj$ and~\eqref{eq:14} holds), whose doubled fundamental disk $\mathcal F^*\cup \mathcal R^*_+(\mathcal F^*)$ is the surface $\Sigma^*_{l,\omega}$ normalized by {\rm (\ref{list:conjugate-normalization-1})--(\ref{M3})} and {\rm (\ref{list:conjugate-boundary-1})}; here $\mathcal F^*$ is the disk of item~\ref{lem3.2-4} of Proposition~\ref{lem3.2}.
\end{definition}

\subsection{Reduction of the closing problem to $\mathfrak T^+$}
\label{sec7.1}

\begin{lemma}\label{reduceT-}
Let $(l,\omega)\in \mathfrak{C}_1$ be a solution of the closing problem. Then
\begin{equation}\label{isobeta}
\overline{r}(l,\omega)^2+\theta_{\be_+}(l,\omega)^2\geq \frac{\pi^2}{4}.
\end{equation}
Moreover, $(l,\omega)\in\mathfrak T^+$.

\end{lemma}
\begin{proof}
Let $\Sigma^*\subset \esf^3$ be the closed surface of Definition~\ref{defclosing} and let $\mathcal{F}^*\subset \Sigma^*$ be the disk of item~\ref{lem3.2-4} of Proposition~\ref{lem3.2}, so that $\Sigma^*_{l,\omega}=\mathcal F^*\cup \mathcal R^*_+(\mathcal F^*)$. As $\de_+^*\subset \mathcal S_2$ by~{\rm (\ref{M2})}, the arcs $\delta^*$, $\beta^*$, $\alpha^*$ of $\partial \mathcal F^*$ in item~\ref{lem3.2-5} of that proposition are $\de_+^*$, $\be_+^*$, $\a_+^*$, with ${\bf z}^*={\bf z}_+^*$ and $\by^*=\by_+^*$.

Let $D_{\beta^*}\subset \mathcal{S}_1$ be the disk of Lemma~\ref{EstimatesN}, bounded by $\be_+^*\cup [\by^*,\bj]\cup [\bj,\bz^*]$. By~\eqref{Abeta*} and~\eqref{lengthsconj}, ${\rm Area}(D_{\beta^*})=\pi/2-\theta_{\be_+}$. The four images of $D_{\beta^*}$ under the group generated by $\mathcal R_2,\mathcal R_4$ form a disk in $\mathcal{S}_1$ of area $2\pi-4\theta_{\be_+}$, whose boundary has length $4\overline{r}$ because ${\rm Length}(\be_+^*)=\overline{r}$ by~\eqref{lengthsconj}. The isoperimetric inequality in $\mathcal{S}_1$~\cite[p.~1206, (4.23)]{os5}, ${\rm Length}(\partial E)^2\geq {\rm Area}(E)\,(4\pi-{\rm Area}(E))$, applied to this disk gives
\[
16\, \overline{r}^{\,2}\geq (2\pi-4\theta_{\be_+})(2\pi+4\theta_{\be_+}),
\]
which is~\eqref{isobeta}.

Arguing by contradiction, suppose that $(l,\omega)\in \mathfrak{T}^-\cup \mathfrak{D}$, that is, $l+\omega\leq \pi/2$. By convexity and orthogonality at both endpoints (Lemma~\ref{EstimatesN}), the outward unit normals to $\de_+^*$ there have spherical distance $\pi-d_{\esf^3}(\bk,\bz^*)$. Since $\de_+^*$ is not a geodesic, \eqref{19} gives
\[
\pi-\omega={\rm Length}(N^*\circ\de_+^*)
\geq\pi-d_{\esf^3}(\bk,\bz^*)>\pi-l,
\]
so $\omega<l$. As $0<l-\omega<\pi/2$ and $l+\omega\leq \pi/2$, we have
\[
\sin (2l)-\sin (2\omega)=2\cos (l+\omega)\, \sin (l-\omega)\geq 0.
\]
Equations~\eqref{rbar1} and~\eqref{varNbeta} give $\tan \overline{r}=\cos \omega/\sin l$ and $\tan \theta_{\be_+}=\sin \omega/\cos l$. Hence,
\[
\tan \overline{r}\, \tan \theta_{\be_+}=\frac{\sin (2\omega)}{\sin (2l)}\leq 1,
\]
which means that $\overline{r}+\theta_{\be_+}\leq \pi/2$, because $\overline{r},\theta_{\be_+}\in (0,\pi/2)$. Therefore,
$\overline{r}^{\,2}+\theta_{\be_+}^2<(\overline{r}+\theta_{\be_+})^2\leq \pi^2/4$, which contradicts~\eqref{isobeta}. This contradiction proves the second assertion of the lemma.
\end{proof}

\begin{proposition}
\label{candidatePlateauIdentification}
The conjugate of the doubled fundamental disk of every closed, embedded $D_{4h}$-symmetric minimal surface of genus two is, after the normalization of Proposition~\ref{conjugateContourC1}, $\Sigma_{l,\omega}$ for some $(l,\omega)\in\mathfrak T^+$. Moreover, $L(l,\omega)=\pi/2$, where $L(l,\omega)=\operatorname{Length}(\gamma_{l,\omega})$. Furthermore, if the given surface $\Sigma^*$ is normalized as in Section~\ref{SectAnti}, then its doubled fundamental disk $\mathcal F^*\cup \mathcal R^*_+(\mathcal F^*)$ is the surface $\Sigma^*_{l,\omega}$ normalized by {\rm (\ref{list:conjugate-normalization-1})--(\ref{M3})} and {\rm (\ref{list:conjugate-boundary-1})}, and the arcs $\delta^*,\beta^*,\alpha^*$ of $\partial \mathcal F^*$ in item~\ref{lem3.2-5} of Proposition~\ref{lem3.2} are its arcs $\de_+^*,\be_+^*,\a_+^*$.
\end{proposition}
\begin{proof}
Let $\Sigma^*$ be the given surface, normalized as in Section~\ref{SectAnti}, let $\mathcal D^*=\mathcal F^*\cup \mathcal R^*_+(\mathcal F^*)$, and let $X\colon \mathcal D^*\to\esf^3$ be the conjugate immersion, normalized as in Proposition~\ref{conjugateContourC1}; thus $X(\partial\mathcal D^*)=\mathcal P_{l,\omega}$ for some $(l,\omega)\in\mathfrak C_1$.

The first Dirichlet eigenvalue of $-(\Delta+2)$ on 
$\mathcal D^*$ is positive, by item~1 of 
Lemma~\ref{lem:spectralMP} applied to $h=\langle\cdot,\bk\rangle$, 
which satisfies $(\Delta+2)h=0$ and is positive in the interior 
of $\mathcal D^*$ and at $\bk$ (it is non-negative on 
$\mathcal D^*$ by item~\ref{lem3.2-4} of 
Proposition~\ref{lem3.2}, since $\mathcal R^*_+$ preserves $x_4$, 
and $\Delta h=-2h\leq 0$ with $h(\bk)=1$, so the strong 
maximum principle applies). 
As $X$ is a minimal immersion inducing the same metric on 
$\mathcal D^*$, the heights of $X$ over the five two-spheres 
that support $U_{l,\omega}$ (item~\ref{lem5.1.3} of 
Lemma~\ref{lem3.13}) satisfy the same equation; they are 
non-negative and not identically zero on $\partial\mathcal D^*$, 
hence positive in the interior of $\mathcal D^*$ by 
item~\ref{lem5.2.2} of Lemma~\ref{lem:spectralMP}. 
Thus $X(\mathcal D^*)\subset U_{l,\omega}$, and 
$X(\mathcal D^*)=\Sigma_{l,\omega}$ by item~(8.C) of 
Theorem~\ref{thm3.30}. As $X$ maps $\partial\mathcal D^*$ 
homeomorphically onto $\mathcal P_{l,\omega}$ and the interior 
of $\mathcal D^*$ into 
$\Sigma_{l,\omega}\setminus\partial U_{l,\omega}
=\Sigma_{l,\omega}\setminus\mathcal P_{l,\omega}$, 
item~(8.B) of that theorem and 
\cite[Lemma~27]{CasasRamirezRos2011}, applied to 
$\operatorname{pr}\circ X$, show that $X$ is a diffeomorphism 
from $\mathcal D^*$ onto $\Sigma_{l,\omega}$. 
Hence $\mathcal D^*$ is a conjugate surface of $\Sigma_{l,\omega}$ in which $\bk$, $\delta^*$, $\beta^*$, $\alpha^*$, $\gamma^*$ correspond to $\bk$, $\de_+$, $\be_+$, $\a_+$, $\g$ (Proposition~\ref{conjugateContourC1}), and it satisfies {\rm (\ref{list:conjugate-normalization-1})--(\ref{M3})} and {\rm (\ref{list:conjugate-boundary-1})} by the normalization of Section~\ref{SectAnti} and items~\ref{lem3.2-4} and~\ref{lem3.2-5} of Proposition~\ref{lem3.2}. As these conditions determine $\Sigma^*_{l,\omega}$ (see {\rm (\ref{list:conjugate-boundary-1})}), $\Sigma^*_{l,\omega}=\mathcal D^*$, with $\de_+^*=\delta^*$, $\be_+^*=\beta^*$, $\a_+^*=\alpha^*$. Thus $(l,\omega)$ is a solution of the closing problem, and $(l,\omega)\in\mathfrak T^+$ by Lemma~\ref{reduceT-}. Finally, item~\ref{lem3.2-5}(d) of Proposition~\ref{lem3.2} and~\eqref{14a} give $\pi/2={\rm Length}(\gamma^*)={\rm Length}(\gamma)$.
\end{proof}

\subsection{Analytic dependence of $\Sigma_{l,\omega}$ with respect to $(l,\omega)$}
\label{sec6.1}

We shall use the smooth-dependence theorem of White~\cite[Theorem~3.1]{wh1}.
In the present setting its nondegeneracy hypothesis is automatically satisfied: by the strict Dirichlet stability established in item~(8.A) of Theorem~\ref{thm3.30}, the Jacobi operator of $\Sigma_{l,\omega}$ has trivial Dirichlet kernel.

White's theorem is stated for smooth boundaries, whereas $\mathcal P_{l,\omega}$ has right-angle vertices. The right-angle vertices require a minor adaptation of White's smooth-boundary argument; we do not apply the Jacobi theory to the reflected surface as a whole, which need not be nondegenerate. Rather, strict Dirichlet stability gives invertibility of the Jacobi operator on the original disk. Near a vertex, odd reflection across the two adjacent geodesic edges turns the Dirichlet problem into an interior elliptic problem on the fourfold reflected surface. Thus, the standard interior estimates provide the required regularity at the vertices, while the global invertibility remains that of the original Dirichlet problem.
\begin{proposition}\label{analyticdependence}
Let $\Sigma_0$ be a fixed closed disk. For $(l,\omega)$ near any point of $\mathfrak C_1$ there are immersions
$F_{l,\omega}\colon \Sigma_0\to\esf^3$ with $F_{l,\omega}(\Sigma_0)=\Sigma_{l,\omega}$ and $F_{l,\omega}(\partial\Sigma_0)=\mathcal P_{l,\omega}$, depending real-analytically on $(l,\omega)$ in $W^{2,p}$ for every
$p>2$, and hence in $C^1$ up to the vertices. After Schwarz reflection across the edges and fourfold reflection at the vertices, the dependence is real-analytic in every $C^k$ norm up to the boundary.
The same construction applies at $(\pi/2,\omega_0)$, $0<\omega_0<\pi/2$, for parameters with $l\leq\pi/2$, starting from a minimal disk with boundary $\mathcal P_{\pi/2,\omega_0}$ which satisfies item~\ref{3.30-1} of Theorem~\ref{thm3.30} and has positive first Dirichlet eigenvalue of $-\mathcal J$; it gives minimal immersions with boundary $\mathcal P_{l,\omega}$, depending on $(l,\omega)$ as above, and if this disk is $\mathcal R_2$-invariant, so are they, by local uniqueness.
\end{proposition}
\begin{proof}
The analytic dependence of the vertices and their edge frames on $(l,\omega)$ allows us to choose comparison immersions with boundary $\mathcal P_{l,\omega}$ depending analytically on $(l,\omega)$ in $W^{2,p}$. By the preceding discussion, the Dirichlet Jacobi operator is an isomorphism $\mathcal J\colon W^{2,p}\cap W^{1,p}_0\to L^p$, $p>2$. Since the mean curvature operator on normal graphs over the comparison immersions is analytic, the analytic implicit function theorem gives a locally unique analytic family of minimal disks with boundary $\mathcal P_{l,\omega}$.
For parameters sufficiently close to the reference one, strict stability persists, which in turn implies that the first eigenvalue of $-(\Delta+2)$ is positive.
Hence item~\ref{lem5.2.2} of Lemma~\ref{lem:spectralMP} (with $q=2$), applied to the heights over the five supporting two-spheres of $U_{l,\omega}$, places these disks in $U_{l,\omega}$; item~(8.C) of Theorem~\ref{thm3.30} therefore identifies them with $\Sigma_{l,\omega}$. 
The asserted boundary and interior regularity follow
from Schwarz reflection and elliptic regularity. At $(\pi/2,\omega_0)$ the argument is the same, because the vertices of $\mathcal P_{l,\omega}$ and the unit tangents of its edges at them are analytic in $(l,\omega)$ up to $l=\pi/2$. 
If the reference disk is $\mathcal R_2$-invariant, the nearby disks are also $\mathcal R_2$-invariant by local uniqueness.
\end{proof}

For $*\in \{ l,\omega \}$ let $V_*=\partial F_{l,\omega}/\partial *$ be the variational field with respect to $*$ of the family $\Sigma_{l,\omega}=F_{l,\omega}(\Sigma_0)$ of Proposition~\ref{analyticdependence}, and put
\begin{equation}\label{defu}
u_*:=\meta{V_*}{N} .
\end{equation}
As every $\Sigma_{l,\omega}$ is minimal, $u_*$ is a Jacobi function on $\Sigma_{l,\omega}$, i.e., $\mathcal{J}u_*=0$. Furthermore, $u_*$ satisfies the following properties: it is continuous up to the boundary and smooth up to it away from the vertices, $u_*$ does not depend on the parameterizations used to differentiate (which only change $V_*$ by vector fields tangent to $\Sigma_{l,\omega}$), and $u_*$ is $\mathcal{R}_2$-invariant, because $\mathcal{R}_2(\Sigma_{l,\omega})=\Sigma_{l,\omega}$ and $N\circ \mathcal{R}_2=\mathcal{R}_2\circ N$. 
In particular, along $\mathcal{P}_{l,\omega}$ the function $u_*$ only depends on the variation of the contour modulo vectors tangent to it, which we compute next.

\begin{lemma}
\label{lemcontorno}
Let $(l,\omega)\in \mathfrak{C}_1$ and $*\in \{ l,\omega \}$. Up to vector fields tangent to $\mathcal{P}_{l,\omega}$:
\begin{enumerate}[1.]
\item \label{lemcontorno-1} 
$V_*=0$ along $\de_+\cup \de_-$.

\item \label{lemcontorno-2} 
Along $\be_+$,
\begin{equation}\label{Vbeta}
V_{\omega}(\be_+(r))=\sin r\, N({\bf z}_+),\qquad V_l(\be_+(r))=\cos r\, {\bf w}_+,\qquad r\in [0,\overline{r}];
\end{equation}
in particular, at the vertex $\by_+=\be_+(\overline{r})$,
\begin{equation}\label{uy}
u_{\omega}(\by_+)=\sin \overline{r}\, \cos \theta_{\be_+}>0,\qquad u_l(\by_+)=\cos \overline{r}\, \sin \theta_{\be_+}>0 .
\end{equation}

\item \label{lemcontorno-3} 
Along $\a_+$,
\begin{equation}\label{Valpha}
V_*(\a_+(s))=\cos (\overline{s}-s)\, \partial_*{\bf x},\qquad s\in [0,\overline{s}],
\end{equation}
where $\partial_*{\bf x}$ lies in the plane $\{ \bi ,{\bf x}\}^{\perp}$, spanned by the orthonormal vectors $N(\by_+)$ and $\be_+'(\overline{r})$, and
\begin{equation}\label{dxbase}
\cos \overline{s}\; \partial_*{\bf x}
=
\frac{\partial \overline{r}}{\partial *}\, \be_+'(\overline{r})+
u_*(\by_+)\, N(\by_+),
\end{equation}
with
\begin{equation}\label{drbar}
\frac{\partial \overline{r}}{\partial \omega}=-\tan \omega \, \sin \overline{r}\, \cos \overline{r}<0,
\qquad
\frac{\partial \overline{r}}{\partial l}=-\frac{\sin \overline{r}\, \cos \overline{r}}{\tan l}<0 .
\end{equation}
\end{enumerate}
\end{lemma}

\begin{proof}
By \eqref{delta}, the arcs $\de_\pm$ remain in fixed great circles. Differentiating \eqref{beta} at fixed $r$, with $\partial_l\bz_+={\bf w}_+$ and $\partial_\omega{\bf u}_{+,\omega}=N(\bz_+)$ by \eqref{upm} and \eqref{Nz+}, gives \eqref{Vbeta}. Pairing with \eqref{Nb+} at $r=\overline r$ gives \eqref{uy}.

Since
\[
\a_+(s)=\cos(\overline s-s)\,\bx+\sin(\overline s-s)\,\bi,
\]
differentiation with respect to $*$ gives \eqref{Valpha} modulo the tangent field $-\partial_*\overline s\,\a_+'(s)$. Also, $\partial_*\bx\in\{\bi,\bx\}^{\perp}$. Projecting the derivatives of
\[
\by_+=\cos\overline s\,\bx+\sin\overline s\,\bi=\be_+(\overline r)
\]
onto this plane gives \eqref{dxbase}: by \eqref{baseNy} it has orthonormal basis $N(\by_+),\be_+'(\overline r)$, and the fixed-$r$ velocity in \eqref{Vbeta} is orthogonal to $\be_+'(\overline r)$ with normal component $u_*(\by_+)$.
Finally, differentiating $\tan\overline r=\cos\omega/\sin l$ gives \eqref{drbar}.
\end{proof}

Next, we give the Dirichlet boundary values and positivity of $u_l$ and $u_{\omega}$.

\begin{proposition}
\label{datoDirichlet}
Let $(l,\omega)\in\mathfrak C_1$ and $*\in \{ l,\omega \}$. Then, the Jacobi function $u_*$ defined in~\eqref{defu} has the following boundary
values:
\begin{enumerate}[(i)]
\item Along $\de_+\cup\de_-$, $u_*=0$.

\item Along $\be_+$,
\begin{equation}
\label{datoBeta}
u_\omega(\be_+(r))=\sin r\, \cos\rho_{\be_+}(r),
\qquad
u_l(\be_+(r))=\cos r\, \sin\rho_{\be_+}(r),	\quad 0\le r\le\overline{r}.
\end{equation}

\item Along $\alpha_+$,
\begin{equation}
\label{datoalpha}
u_*(\a_+(s))=\frac{\cos (\overline{s}-s)}{\cos \overline{s}}
\Bigl( u_*(\by_+)\, \cos \rho_{\a_+}(s)-\frac{\partial \overline{r}}{\partial *}\, \sin \rho_{\a_+}(s)\Bigr) ,\qquad s\in [0,\overline{s}],
\end{equation}
\end{enumerate}
and the corresponding formulas on $\be_-$ and $\a_-$ follow by $\mathcal R_2$-symmetry. Consequently, $u_*\geq 0$  on $\partial\Sigma_{l,\omega}$, $u_*>0$ on $\a$, and  $u_*>0$ in $\operatorname{Int}(\Sigma_{l,\omega})$.
\end{proposition}

\begin{proof}
On $\de_{\pm}$ it is item~\ref{lemcontorno-1} of Lemma~\ref{lemcontorno}. On $\be_+$, pair \eqref{Vbeta} with \eqref{Nb+}; on $\a_+$, pair \eqref{Valpha} and \eqref{dxbase} with \eqref{Na+}. As $\rho_{\be_+}$, $\rho_{\a_+}$, $r$ and $\overline{s}-s$ take values in $[0,\pi/2)$ (items~\ref{3.30-7} and~\ref{3.30-8} of Theorem~\ref{thm3.30}, \eqref{rbar1} and \eqref{23a}), $u_*(\by_+)>0$ by~\eqref{uy} and $\frac{\partial \overline{r}}{\partial *}<0$ by~\eqref{drbar}, we have $u_*\geq 0$ on $\be_+$ and $u_*>0$ on $\a_+$. Then item~(8.A) of Theorem~\ref{thm3.30} and
item~\ref{lem5.2.2} of Lemma~\ref{lem:spectralMP}
(with $q=|A|^2+2$) 
give $u_*>0$ in the interior of $\Sigma_{l,\omega}$.
\end{proof}

\subsubsection{The level curves of the function $\tau$}

\begin{definition}\label{deftau}
{\rm
Consider the function $\tau \colon \mathfrak C _1\to (-\pi /2 , \pi /2)$ that associates to every $(l ,\omega) \in \mathfrak C _1$
the (oriented) angle $\tau (l , \omega)\in (-\pi /2 , \pi /2)$ between $\esf ^2 _\bx$ and $\mathcal S _1$, which is defined by ${\bf J}_{\bx}(l,\omega)=(\cos \tau (l,\omega),0,-\sin \tau (l,\omega),0)$ where ${\bf J}_{\bx}$ is the unit normal vector to $\esf^2_{\bx}$ given by~\eqref{Jx}.
Observe that
\[
\tau (\mathfrak T ^+) = (0 ,\pi /2) , \quad  \tau (\mathfrak D) = 0 \quad \text{ and } \quad \tau (\mathfrak T ^-) = (-\pi /2 , 0).
\]
}
\end{definition}

\begin{figure}[!h]
\centering
\includegraphics[height=7cm]{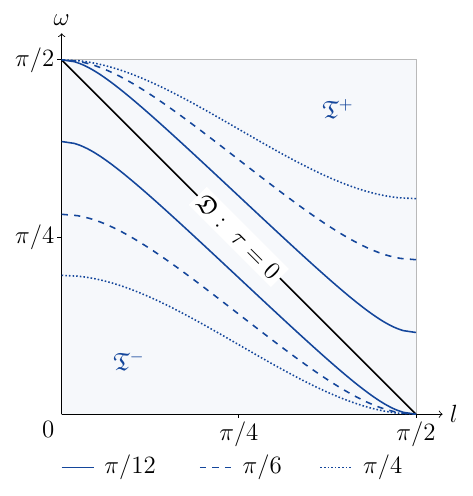}
\caption{Level curves of $\tau$ in $\mathfrak C_1$. Solid, dashed and dotted curves have $|\tau|=\pi/12$, $\pi/6$ and $\pi/4$, respectively. The sign is positive in $\mathfrak T^+$ and negative in $\mathfrak T^-$. The diagonal $\mathfrak D$ is the zero level.}
\label{Curvas_nivel}
\end{figure}

For $\overline{\tau} \in (-\pi /2,\pi /2)$, Definition~\ref{deftau} and~\eqref{Jx} give $l$ as a function of $\omega$ along the level set $\tau^{-1}(\overline{\tau})$, namely:
\begin{equation}\label{lomega}
l _{\overline{\tau}}(\omega ) := \arccos \left(\sqrt{\sin ^2\omega -\sqrt{2} \tan \overline{\tau}  \sin \omega  \cos \omega}\right)
\end{equation}
\[
\omega\in
\begin{cases}
	\displaystyle
	\big( 0,\arctan\big( -\frac{1}{\sqrt{2}\tan\overline{\tau}}\big) \big),
	& -\pi/2<\overline{\tau}<0,\\[8pt]
	(0,\pi/2),
	& \overline{\tau}=0,\\[4pt]
	\displaystyle
	\big( \arctan\big( \sqrt{2}\tan\overline{\tau}\big) ,\pi/2\big),
	& 0<\overline{\tau}<\pi/2,
\end{cases}
\]
see Figure~\ref{Curvas_nivel} for a representation of different level sets of $\tau$.

\section{Solving the closing problem}
\label{secLgamma}

By Proposition~\ref{candidatePlateauIdentification},
we only need parameters in $\mathfrak T^+$. We first impose the length condition on the symmetry arc $\gamma=\gamma _{l ,\omega}$ given in that proposition; on the resulting curve of parameters the closing problem reduces to the zeros of an analytic function $\Theta$ of one variable, which measures the angle between $\esf ^2 _{\be_{+}^*}$ (see (\ref{list:conjugate-boundary-3})) and $\mathcal{S}_1$.

For later use, we collect the following formulas from~\eqref{rbar1}, \eqref{23a} and \eqref{varNbeta}:
\begin{equation}\label{valores}
\cos \overline{r}=\dfrac{\sin l}{\sqrt{\sin^2l+\cos^2\omega}},
\quad
\tan \overline{s}=\sqrt{\dfrac{\sin^2l+\cos^2\omega}{\cos^2l+\sin^2\omega}},
\quad 
\cos \theta_{\be_+}=\dfrac{\cos l}{\sqrt{\cos^2l+\sin^2\omega}},
\end{equation}
so that $\sin \overline{r}=\cos \omega /\sqrt{\sin^2l+\cos^2\omega}$ and $\sin \theta_{\be_+}=\sin \omega /\sqrt{\cos^2l+\sin^2\omega}$.

\subsection{The length level}\label{secL}
Define $L\colon\mathfrak C_1\to(0,\infty)$ by $L(l,\omega)=\operatorname{Length}(\gamma_{l,\omega})$.
The function $L$ is real-analytic by Proposition~\ref{analyticdependence}.

\subsubsection{First variations of the length $L$}
\label{secdL}

For a function $f$ on $\mathfrak C_1$, write
$f_{\overline\tau}(\omega)=f(l_{\overline\tau}(\omega),\omega)$, where $l_{\overline\tau}$ is given by~\eqref{lomega}.

Let $(l,\omega)\in \mathfrak{C}_1$ and let $\nu$ be the outward unit conormal of $\Sigma_{l,\omega}$ along $\mathcal{P}_{l,\omega}$. 
Along $\be_+$ it is the opposite of~\eqref{etabeta}, that is,
\begin{equation}
\nu (\be_+(r))=-\sin \rho_{\be_+}(r)\, N({\bf z}_+)+\cos \rho_{\be_+}(r)\, {\bf w}_+ ,\qquad r\in [0,\overline{r}].
\label{nubeta}
\end{equation}
Along $\a_+$, $\nu$ is orthogonal to $N$ in the plane~\eqref{baseNy} and equals $\be_+'(\overline{r})$ at $\by_+$, where the interior angle is $\pi/2$; so, by~\eqref{Na+},
\begin{equation}
\nu (\a_+(s))=\sin \rho_{\a_+}(s)\, N(\by_+)+\cos \rho_{\a_+}(s)\, \be_+'(\overline{r}),\qquad s\in [0,\overline{s}].
\label{nualpha}
\end{equation}
Since $\g$ ends at ${\bf x}$ orthogonally to $\a$ and  $\rho_{\a_+}(\overline{s})=\theta_{\a_+}$, the velocity of $\g$ at its end point ${\bf x}$ is
\begin{equation}\label{gammaprima}
\g '(L)=\nu ({\bf x})\stackrel{\eqref{nualpha}}{=}
\sin \theta_{\a_+}\, N(\by_+)+\cos \theta_{\a_+}\, \be_+'(\overline{r}).
\end{equation}

We compute the first variations of $L$.

\begin{lemma}
\label{varL}
Let $(l,\omega)\in \mathfrak{C}_1$ and $*\in \{ l,\omega \}$, and parameterize $\g$ by arc length $s\in [0,L]$, with $\g (0)=\bk$. Then
\begin{equation}
\label{primeravar}
\frac{\partial L}{\partial *}=\meta{\partial_*{\bf x}}{\g '(L)}+I_*, 
\qquad I_*=\int_0^{L}\kappa \, u_*\, ds>0,
\end{equation}
where $\kappa\geq0$ is the geodesic curvature of $\g$ in \eqref{kappapos}, strictly positive on $\g\setminus\{\bx\}$. The boundary term of~\eqref{primeravar} satisfies
\begin{equation}\label{bordeterm}
\cos \overline{s}\; \meta{\partial_*{\bf x}}{\g '(L)}=u_*(\by_+)\, \sin \theta_{\a_+}+\frac{\partial \overline{r}}{\partial *}\, \cos \theta_{\a_+}.
\end{equation}
\end{lemma}

\begin{proof}
The arc $\g_{l,\omega}\subset \mathcal{S}_2$ goes from the fixed point $\bk$ to ${\bf x}$ and depends analytically on $(l,\omega)$, by Proposition~\ref{analyticdependence}. By item~\ref{3.30-5} of Theorem~\ref{thm3.30}, $N|_{\g}$ is a unit normal of $\g$ in $\mathcal{S}_2$, so the normal velocity of $\g$ in $\mathcal{S}_2$ is $u_*|_{\g}$. The first variation of the length of a curve in $\mathcal{S}_2$ whose end points are $\bk$ (fixed) and ${\bf x}$ (moving with velocity $\partial_*{\bf x}$), together with $\nabla_{\g '}\g '=-\kappa N$, gives \eqref{primeravar}. As $\g \setminus \{ \bk ,{\bf x}\}$ lies in the interior of $\Sigma_{l,\omega}$, $u_*>0$ there by Proposition~\ref{datoDirichlet}, and the integral term in \eqref{primeravar} is strictly positive. By \eqref{gammaprima} and \eqref{dxbase} we obtain \eqref{bordeterm}.
\end{proof}

And we continue with the derivatives along the level curves of $\tau$.

\begin{lemma}\label{lemtau}
Let $(l,\omega)\in \mathfrak{C}_1$ and $\overline{\tau}=\tau (l,\omega)$. Then:
\begin{enumerate}[1.]
\item \label{lemtau-1} $\tan \tau =-\dfrac{\cos 2l+\cos 2\omega}{\sqrt2\, \sin 2\omega}$ on $\mathfrak{C}_1$, so that $\frac{\partial \tau }{\partial l}>0$, and the slope of $\tau^{-1}(\overline{\tau})$ is
\begin{equation}\label{dltau}
l_{\overline{\tau}}'(\omega)=-\frac{1+\cos 2l\, \cos 2\omega}{\sin 2l\, \sin 2\omega}<0 .
\end{equation}
\item \label{lemtau-2} 
The unit normal of $\Sigma_{l,\omega}$ at the vertex $\by_+$ satisfies
\begin{equation}\label{eq126}
\langle \bk ,N(\mathbf y_+)\rangle=-\sin \theta_{\beta_+} \sin l<0 .
\end{equation}
\item \label{lemtau-3} 
For $\overline{\tau}$ fixed, consider the family of minimal surfaces 
$\omega \mapsto \Sigma_{l_{\overline{\tau}}(\omega),\omega}$. Its variational field and  associated Jacobi function (normal component) are given by 
\[
V_{\overline{\tau}}:=V_{\omega}+l_{\overline{\tau}}'(\omega)\, V_l,\qquad
u_{\overline{\tau}}:=u_{\omega}+l_{\overline{\tau}}'(\omega)\, u_l.
\]
If $(l,\omega)\in \mathfrak{T}^+$, then the velocity ${\bf x}_{\overline{\tau}}':=\partial_{\omega}{\bf x}+l_{\overline{\tau}}'(\omega)\, \partial_l{\bf x}$ of ${\bf x}$ along $\tau^{-1}(\overline{\tau})$ (see \eqref{Valpha}) satisfies ${\bf x}_{\overline{\tau}}'=c\,(\bk -\meta{\bk}{{\bf x}}\, {\bf x})$ for some $c>0$.
\end{enumerate}
\end{lemma}

\begin{proof}
{\it Item~\ref{lemtau-1}.} Comparing Definition~\ref{deftau} with \eqref{Jx} gives the formula for $\tan\tau$. Its $l$-derivative is $\sqrt2\,\sin 2l/\sin 2\omega>0$, and differentiation at fixed $\tau$ gives \eqref{dltau}.

{\it Item~\ref{lemtau-2}.} By \eqref{Nb+}, \eqref{Nz+} and \eqref{zpm},
\[
\langle\bk,N(\by_+)\rangle
=\sin\theta_{\be_+}\langle\bk,\de_+'(l)\rangle
=-\sin\theta_{\be_+}\sin l<0.
\]

{\it Item~\ref{lemtau-3}.} 
The formulas for $V_{\overline\tau}$ and $u_{\overline\tau}$ follow from the chain rule. By Definition~\ref{deftau}, the great circle $\mathcal S_2\cap\esf^2_{\bf x}$ is fixed along $\tau^{-1}(\overline\tau)$ and contains $\bk$ and $\bx$. Hence ${\bf x}_{\overline{\tau}}'=c\,(\bk-\meta{\bk}{\bx}\,\bx)$ for some $c\in\R$. Combining~\eqref{dxbase} in the two parameter directions and
taking the inner product with $N(\by_+)$, which is orthogonal
to $\bx$ by~\eqref{baseNy}, we obtain
\[
u_{\overline\tau}(\by_+)
=\cos\overline s\,\langle {\bf x}_{\overline{\tau}}',N(\by_+)\rangle
=c\cos\overline s\,\langle\bk,N(\by_+)\rangle.
\]
On the other hand, by~\eqref{uy}, \eqref{valores} 
and~\eqref{dltau},
\[
u_{\overline\tau}(\by_+)
=\frac{\cos l\cos\omega+
l'_{\overline\tau}(\omega)\sin l\sin\omega}{E}
=\frac{\cos 2l+\cos 2\omega}{4E\cos l\cos\omega}<0
\qquad\text{on }\mathfrak T^+.
\]
Since $\cos\overline s>0$ and $\langle\bk,N(\by_+)\rangle<0$
by~\eqref{eq126}, we conclude that $c>0$.
%
\end{proof}

\subsubsection{Behavior of $L(l,\omega)$ at $\{ \pi/2\} \times (0,\pi/2)$}
\label{sec3.6}
We now show that $L$ extends continuously to the regular boundary $l=\pi/2$, $0<\omega<\pi/2$, where it is larger than $\pi/2$.

\begin{lemma}\label{lemLpi2}
Let $\omega\in(0,\pi/2)$. The function $L$ extends continuously to $(\pi/2,\omega)$, and
\begin{equation}\label{lema4.5}
L(\pi/2,\omega)>\pi/2 .
\end{equation}
\end{lemma}

\begin{proof}
Lemma~\ref{lem3.13}, which also covers $l=\pi/2$, shows that the convex hull $U_{\pi/2,\omega}$ of $\mathcal{P}_{\pi/2,\omega}$ is
a solid spherical pyramid with vertex $\bk$ and quadrilateral
base in $\esf^2_\a=\mathcal S_4$, compactly contained in the open hemisphere $\B_{\varepsilon}^+:=\{p\in\mathbb{S}^3\ : \ \langle p,\mathbf{k}+\varepsilon\mathbf{e}\rangle>0\}$ for every $\varepsilon>0$, with internal angle $\pi/2$ between $\esf^2_\bx$ and $\mathcal S_4$. 
As at the beginning of Section~\ref{SectPlateau}, Theorem~\ref{thm3.29} gives a compact embedded least-area disk $\Sigma_{\pi/2,\omega}\subset U_{\pi/2,\omega}$ with boundary $\mathcal P_{\pi/2,\omega}$, and the proofs of items~\ref{3.30-1}--\ref{3.30-8} of Theorem~\ref{thm3.30} apply to it, now with $\theta_{\be_+}=\vartheta=\pi/2$. Its Jacobi function $\mathcal{V}_{{\bf i},{\bf j}}$ of item~\ref{3.30-3} of that theorem is nonnegative on $\mathcal{P}_{\pi/2,\omega}$ and positive on the open edges. Therefore, with minor changes, the same arguments as in the proof of Theorem~\ref{thm3.30} are valid here, giving the same conclusions as in (8.A)--(8.C); and the argument that follows \eqref{kappapos} applies as well, because $U_{\pi/2,\omega}\subset \overline{\B_3^+}$ (item~3 of Lemma~\ref{lem3.13}). So $\Sigma_{\pi/2,\omega}$, oriented by~\eqref{Nkj}, satisfies the eight items of Theorem~\ref{thm3.30} and~\eqref{kappapos}, with $\theta_{\be_+}=\vartheta=\pi/2$. Put $\g_{\pi/2,\omega}:=\mathcal{S}_2\cap \Sigma_{\pi/2,\omega}$ and $L(\pi/2,\omega):={\rm Length}(\g_{\pi/2,\omega})$.

Hence the last assertion of Proposition~\ref{analyticdependence} applies at $(\pi/2,\omega)$ and gives an analytic, $\mathcal R_2$-equivariant family of embedded minimal disks $\widetilde\Sigma_{l',\omega'}$ with boundary $\mathcal P_{l',\omega'}$ for nearby parameters with $l'\leq\pi/2$. As at the end of the proof of that proposition, the first Dirichlet eigenvalue of $-(\Delta+2)$ is positive on $\Sigma_{\pi/2,\omega}$ and on the nearby disks, so item~\ref{lem5.2.2} of Lemma~\ref{lem:spectralMP} (with $q=2$), 
applied to the heights over the five supporting two-spheres of $U_{l',\omega'}$ (item~\ref{lem5.1.3} of Lemma~\ref{lem3.13}), gives $\widetilde\Sigma_{l',\omega'}\subset U_{l',\omega'}$, and item~(8.C) of Theorem~\ref{thm3.30}, which holds also for $l'=\pi/2$, gives $\widetilde\Sigma_{l',\omega'}=\Sigma_{l',\omega'}$. Hence $\Sigma_{l,\omega}$, the arc $\gamma_{l,\omega}$ and its length $L$ extend analytically to $\{\pi/2\}\times(0,\pi/2)$; in particular, $L$ is continuous on $(0,\pi/2]\times(0,\pi/2)$.

Finally, the end points of $\g=\g_{\pi/2,\omega}$ are $\bx_{\pi/2,\omega}$ and ${\bf k}$, and $\g$ is not a geodesic of $\esf^3$, because $\kappa>0$ on $\g\setminus\{\bx\}$ by~\eqref{kappapos}. Hence $L(\pi/2,\omega)>d_{\esf^3}(\bx_{\pi/2,\omega},{\bf k})=\pi/2$ by~\eqref{36}.
\end{proof}

\subsubsection{Behavior of $L$ at the vertex $(l, \omega) = (0, \pi/2)$}
\begin{lemma}\label{lemLvertex}
For every $\overline{\tau} \in (0, \pi /2)$,
\begin{equation}\label{LengthVertex}
\lim_{\omega\to \pi/2^-} L(l_{\overline{\tau}}(\omega),\omega)=0.
\end{equation}
\end{lemma}
\begin{proof}
Fix $\overline{\tau}\in(0,\pi/2)$. By \eqref{lomega}, $\sin^2 l_{\overline\tau}(\omega)=\cos\omega\,\bigl(\cos\omega+\sqrt2\,\tan\overline\tau\,\sin\omega\bigr)$, so that,
\[
l_{\overline\tau}(\omega)\to 0 \quad \text{ and } \quad 
\frac{\cos^2\omega}{\sin^2 l_{\overline\tau}(\omega)}
=\frac{\cos\omega}{\cos\omega+\sqrt2\,\tan\overline\tau\,\sin\omega}\to 0 \quad \text{ as }\ \omega\to\pi/2^- ,
\]
and hence $\overline{r}\to 0$ by \eqref{rbar1}.
Put $\varepsilon =\varepsilon (\omega ):=l_{\overline{\tau}}(\omega )+\overline{r}$, so that $\varepsilon (\omega )\to 0$ as $\omega\to\pi/2^-$, and assume $\varepsilon <\pi/2$.

We first show that the polyhedron collapses. As $\desf (\bk ,{\bf z}_{\pm})=l$ and
$\desf (\bk ,\by_{\pm})< l+\overline{r}$, the five vertices of $\mathcal{P}_{l,\omega}$
lie in the geodesic ball $\B (\bk ,\varepsilon )$, which is convex because $\varepsilon <\pi/2$. Hence so does their convex hull $U_{l,\omega}$ (item~3 of Lemma~\ref{lem3.13}), and $\g \subset \Sigma_{l,\omega}\subset U_{l,\omega}\subset \B (\bk ,\varepsilon )$ by item~\ref{3.30-2} of
Theorem~\ref{thm3.30}.

Next, we prove that the length $L$ of $\gamma$ tends to zero. The segment $[\bk,\bx]$ lies in the face of $U_{l,\omega}$ contained in $\esf^2_{\bx}$ (Lemma~\ref{lem3.13}), whereas $\gamma\setminus\{\bk,\bx\}$ lies in the interior of $U_{l,\omega}$, because $\Sigma_{l,\omega}\cap\partial U_{l,\omega}=\mathcal{P}_{l,\omega}$ by item~\ref{3.30-2} of Theorem~\ref{thm3.30} and $\mathcal{P}_{l,\omega}\cap \mathcal{S}_2=\{ \bk ,{\bf x}\}$. Thus $\gamma\cup[\bk,\bx]$ is a Jordan curve in the convex domain $U_{l,\omega}\cap\mathcal S_2\subset \B (\bk ,\varepsilon )\cap \mathcal{S}_2$, and one of the two disks that it bounds in $\mathcal S_2$, which we call $\Omega_-$, is contained in $U_{l,\omega}\cap\mathcal S_2$.

At $\bk$, the arc $\gamma$ is tangent to $\mathcal S_2\cap\mathcal S_3$ and $N(\bk)=-\bj$ by~\eqref{Nkj}, whereas the segment $[\bk,\bx]$ leaves $\bk$ with positive $\bj$-coordinate by~\eqref{22b}. Since $\Omega_-\subset\overline{\B_3^+}$, its corner at $\bk$ is the sector between $\gamma$ and $[\bk,\bx]$ that does not contain the direction $-\bj$. Hence the interior angle of $\Omega_-$ at $\bk$ lies in $(0,\pi)$, and $\Omega_-$ lies on the side of $\gamma$ towards which $-N$ points, near $\bk$ and therefore along the whole arc $\gamma$. By~\eqref{kappapos}, the curvature vector $-\kappa N$ of $\gamma$ points into $\Omega_-$ or vanishes. At $\bx$, the interior angle of $\Omega_-$ is at most $\pi$, because $\Omega_-\subset U_{l,\omega}$ lies on one side of $\esf^2_{\bx}\supset [\bk,\bx]$ (item~3 of Lemma~\ref{lem3.13}), and it is positive, because $\Sigma_{l,\omega}$ is not tangent to $\esf^2_{\bx}$ at $\bx$, by~\eqref{NalphaJs} and~\eqref{rhoalphabound}. Thus $\Omega_-$, which lies in the open hemisphere of $\mathcal S_2$ centered at $\bk$, is locally convex, hence convex~\cite[Lemma~2.2]{gho1}; as it lies in the closed geodesic disk of $\mathcal S_2$ of radius $\varepsilon$ centered at $\bk$, monotonicity of the perimeter of convex domains~\cite[Proposition~1.3]{Kla1} yields
\[
L(l_{\overline{\tau}}(\omega ),\omega )\leq P(\Omega_-)\leq 2\pi \sin \varepsilon (\omega ),
\]
which tends to zero as $\omega\to\pi/2^-$. This proves~\eqref{LengthVertex}.
\end{proof}

\subsubsection{Two helicoidal barriers along $\be_+$}
\label{secBarriers}
\begin{figure}[H]
\centering
\includegraphics[width=\textwidth]{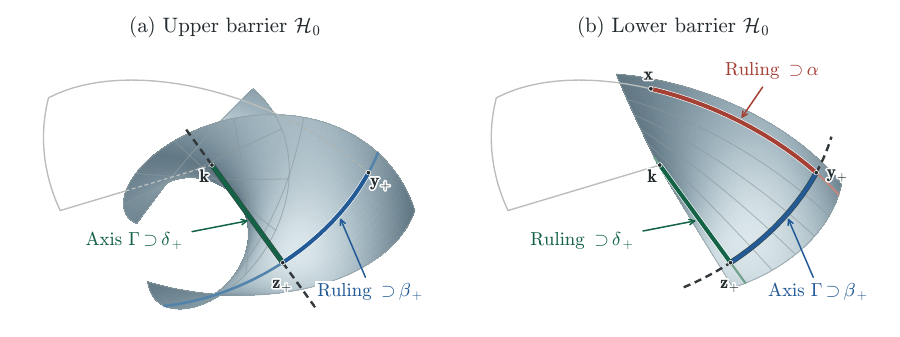}
\caption{Both panels show the same direct contour $\mathcal P_{l,\omega}$ and portions of the respective comparison helicoid $\mathcal H_0$, projected from $-\bk$, with $l=7\pi/16$ and $\omega=\pi/8$. In (a), the axis $\G$ contains $\de_+$; the thin blue curves extend the ruling containing $\be_+$. In (b), $\G$ contains $\be_+$, and the rulings through $\bz_+$ and $\by_+$ contain $\de_+$ and $\a$. The red arc in (b) is $\a_+$; its complete ruling contains $\a$. Dark dashed curves extend the axes; faint dashed contour arcs in (a) lie behind the helicoid. The arc $\a_+$ touches the upper helicoid only at $\by_+$, tangentially. Neither period condition is imposed.}
\label{fig:barriers}
\end{figure}

\begin{figure}[H]
\centering
\includegraphics[width=.76\textwidth]{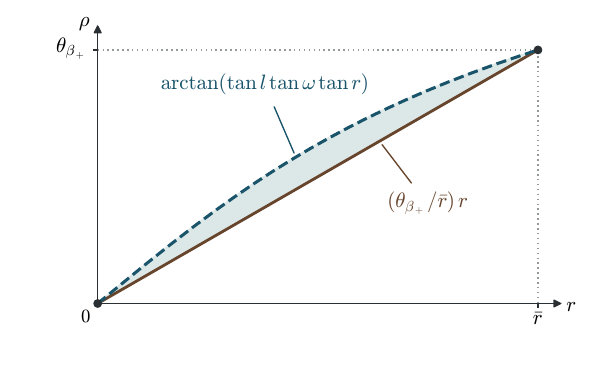}
\caption{The two bounds of Lemmas~\ref{lemBarrierUp} and~\ref{lemBarrierDown} for the rotation of the normal along $\be_+$, for the parameters in Figure~\ref{fig:barriers}. The rotation $\rho_{\be_+}(r)$ lies on or above the straight line and strictly below the dashed curve for $0<r<\overline r$. The bounds agree at both endpoints. No profile of $\rho_{\be_+}$ is drawn.}
\label{fig:barrier-angles}
\end{figure}

We next use two minimal helicoids as barriers to obtain complementary estimates for the rotation of the unit normal to $\Sigma_{l,\omega}$ along $\be_+$. These estimates will be used in Lemma~\ref{lemLtau} and Section~\ref{secuniq} to control the boundary values of a suitable Jacobi function and the corresponding first variation of the area.
Both comparison helicoids can be oriented so that their unit normals agree with that of $\Sigma_{l,\omega}$ at the endpoints of $\be_+$. Along this edge, the tangent of the normal rotation is proportional to $\tan r$ for the upper helicoid, whereas the rotation angle itself is proportional to $r$ for the lower one.
Figure~\ref{fig:barriers} shows the two comparison helicoids for the same pentagon, and Figure~\ref{fig:barrier-angles} compares the corresponding rotation angles of their unit normals along $\be_+$.

Let $\G$ be a great circle and $\G^{\perp}$ its polar great circle. Choosing orthonormal bases $\{ {\bf a}_1,{\bf a}_2\}$ and $\{ {\bf b}_1,{\bf b}_2\}$ of their planes, every $p\in \esf^3\setminus (\G \cup \G^{\perp})$ is written as
\begin{equation}\label{helcoord}
p=\cos s\, \bigl( \cos t\, {\bf a}_1+\sin t\, {\bf a}_2\bigr) +\sin s\, \bigl( \cos \theta \, {\bf b}_1+\sin \theta \, {\bf b}_2\bigr) ,\qquad 0<s<\pi/2 .
\end{equation}
Let $\Omega \subset \esf^3\setminus (\G \cup \G^{\perp})$ be a domain on which the angles $t$ and $\theta$ of \eqref{helcoord} have continuous real-valued determinations. In $\Omega$, the helicoids of Section~\ref{SectHelicoid} with axis $\G=\G_{{\bf a}_1,{\bf a}_2}$ and pitch $\l\in \R \setminus \{ 0\}$ are locally given by $\theta-\l \, t=c$, $c\in \R$. Indeed, it suffices to take
\[
{\bf p}={\bf a}_1,\qquad
{\bf v}={\bf a}_2,\qquad
{\bf q}=\cos c\,{\bf b}_1+\sin c\,{\bf b}_2,
\qquad
{\bf w}=-\sin c\,{\bf b}_1+\cos c\,{\bf b}_2
\]
in the parameterization of Section~\ref{SectHelicoid}. Thus, $c$ determines the rule through ${\bf a}_1$, while $\l=d\theta/dt$ is the pitch of the helicoid.

Since $d(\theta-\l\, t)\neq 0$ in $\Omega$, for each fixed $\l\neq 0$ the level sets of $\theta-\l \, t$ define a minimal foliation of $\Omega$. All comparisons below take place in such angular domains $\Omega$. Near $\G$, the helicoid $\{\theta-\l \, t=c\}$ is locally described by the zero set of the smooth function
\begin{equation}\label{Psic}
\Psi_c(p)=
\meta{p}{{\bf b}_2}\cos(c+\l \, t)
-\meta{p}{{\bf b}_1}\sin(c+\l \, t)
=\sin s\,\sin(\theta-\l \, t-c),
\end{equation}
where the last equality holds off the axis $\G$. The differential of $\Psi_c$ does not vanish on $\G$.

Throughout this section $(l,\omega)\in \mathfrak{T}^+$ and $\Sigma =\Sigma_{l,\omega}$. We use that $\Sigma \subset U_{l,\omega}$ (Theorem~\ref{thm3.30}), the faces of $U_{l,\omega}$ (Lemma~\ref{lem3.13}), the corner regularity of Theorem~\ref{thm3.30},
and the boundary maximum principle applied to $\Sigma$
and a helicoid, after cutting the latter along its axis or one of its rules
so that both minimal surfaces share a common boundary arc.

\begin{lemma}[upper barrier]\label{lemBarrierUp}
If $l\, \tan l\, \tan \omega \geq \pi -\omega$, then $\tan \rho_{\be_+}(r)<\tan l\, \tan \omega \, \tan r$ for $0<r<\overline{r}$. By item~\ref{normalcierre-3} of Lemma~\ref{normalcierre} below, see~\eqref{cotaH}, the hypothesis of this lemma is satisfied at every zero of $\Theta$.
\end{lemma}
\begin{proof}
Put $\l :=\tan l\, \tan \omega$ ($>1$ on $\mathfrak{T}^+$ by item~\ref{rem4.5(3)} of Remark~\ref{rem4.8}). Our goal is to control the rotation of the normal to $\Sigma$ along $\beta_+$ by comparison with that of a helicoid $\mathcal{H}_0$ that also contains $\beta_+$ as a rule and whose normal along $\beta_+$ rotates by a function $\rho_{\mathcal{H}_0}(r)$ such that $\tan\rho_{\mathcal{H}_0}(r)=\lambda\tan r$; more precisely, we want to show that $\rho_{\beta_+}(r)<\rho_{\mathcal{H}_0}(r)$, which is equivalent to the inequality in the conclusion of the lemma.

We first construct a one-parameter family of helicoids $\{ \mathcal{H}_c\}_c$ with common axis the great circle $\G =\G_{\bk ,{\bf v}_+}$ that contains $\delta_+$ and pitch $-\lambda$. To do so, we use \eqref{helcoord} with
\[
\G =\G_{\bk ,{\bf v}_+},\quad {\bf a}_1=\bk, \quad {\bf a}_2={\bf v}_+,
\quad {\bf b}_1={\bf u}_+, \quad {\bf b}_2=N({\bf z}_+).
\]
The polar circle $\G^{\perp}=\G_{\bj ,{\bf v}_-}$ lies in $\mathcal S_4$, whereas
$U_{l,\omega}$ is a compact subset of $\B_4^+$ by item~\ref{lem5.1.3} of
Lemma~\ref{lem3.13}. Hence $\Sigma$ misses $\G^{\perp}$ and \eqref{helcoord} is defined on $\Sigma \setminus \G$.
As $U_{l,\omega}\subset \overline{\B_3^+}\cap\B_4^+$, we have
$\meta{p}{\bk}>0$ on $\Sigma$ and, by the strong maximum principle, $\meta{p}{\bj}>0$ in the interior of $\Sigma$. Using~\eqref{helcoord} with the above choice for $\Gamma,{\bf a}_1,{\bf a}_2,{\bf b}_1,{\bf b}_2$, we have
$\meta{p}{\bk}=\cos s\,\cos t$ and
\[
\meta{p}{\bj}=
\sin s\bigl( \cos\theta\, \langle{\bf u}_+,{\bf j}\rangle +\sin\theta\,
\langle N({\bf z}_+),{\bf j}\rangle\bigr)
\stackrel{\eqref{upm},\eqref{Nz+}}{=}
\sin s\, \sin (\theta +\omega ).
\]
As $\cos s,\sin s>0$, we can choose continuous determinations of the angles $t$ and $\theta$ in~\eqref{helcoord} in the interior of $\Sigma$ satisfying
$t\in (-\pi/2,\pi/2)$ and $\theta \in (-\omega ,\pi -\omega )$. These determinations extend continuously to $\Sigma\setminus\G$, where $t\in(-\pi/2,\pi/2)$ and
$\theta\in[-\omega,\pi-\omega]$. Moreover, $\Sigma \cap \G =\de_+$, because $\G\subset\mathcal S_3$, $U_{l,\omega}\cap\mathcal S_3$ is the face $T(\bk,{\bf z}_+,{\bf z}_-)$ of $U_{l,\omega}$ (item~3 of Lemma~\ref{lem3.13}), $\Sigma\cap\partial U_{l,\omega}=\mathcal P_{l,\omega}$ (item~\ref{3.30-2} of Theorem~\ref{thm3.30}), and $\mathcal P_{l,\omega}\cap\G=\de_+$: $\de_-$ meets $\G$ only at $\bk$, $\be_\pm$ meets $\mathcal S_3$ only at ${\bf z}_\pm$, and $\a\subset\B_3^+$.
Let $F:=\theta +\l \, (t-l)\colon \Sigma \setminus \G \to \R$. Its level sets are the intersections of 	$\Sigma\setminus\G$ with the leaves of a helicoidal foliation
$\{ \mathcal H_c \ | \ c\in \R\} $ where
\[
\mathcal{H}_c=\{ \theta=\lambda(l-t)+c\}
\]
is a helicoid with axis $\G$ and pitch $-\l$. The additive constant $-\l l$ is chosen so that $F=0$ along $\be_+\setminus\{{\bf z}_+\}$ (this is the rule $t=l$, $\theta =0$). This means that $\beta_+$ is contained in the helicoid $\mathcal{H}_0$, which will be our comparison helicoid for $\Sigma$.

To compute the rotation angle $\rho_{\mathcal{H}_0}(r)$ of the unit normal to
$\mathcal H_0$ along $\be_+$, observe that its parameterization, obtained by substituting
$\theta=\l(l-t)$ in \eqref{helcoord}, is
\[
X(s,t)=\cos s\,\bigl(\cos t\,{\bf k}+\sin t\,{\bf v}_+\bigr)
+\sin s\,\bigl( \cos(\lambda(l-t))\,{\bf u}_+
+\sin(\lambda(l-t))\,N({\bf z}_+)\bigr).
\]
Therefore, $X(r,l)=\be_+(r)$, $X_s(r,l)=\be_+'(r)$, $X_t(r,l)=\cos r\,{\bf w}_+
-\l\sin r\,N({\bf z}_+)$. Hence, the unit normal to $\mathcal H_0$ along
$\be_+$ that agrees with $N({\bf z}_+)$ at
${\bf z}_+$ is
\[
N_{\mathcal H_0}(\be_+(r))
=
\frac{\cos r\,N({\bf z}_+)
	+\l\sin r\,{\bf w}_+}
{\sqrt{\cos^2r+\l^2\sin^2r}}.
\]
Comparing this expression with \eqref{Nb+}, we obtain
$\tan\rho_{\mathcal H_0}(r)=\l\tan r$,
as claimed at the beginning of this proof.

We extend $F$ continuously to $\de_+$ by using the limiting value of $\theta$ determined by the inward unit conormal of $\Sigma$ along $\de_+$; more explicitly, by~\eqref{nudelta} in item~\ref{3.30-6} of Theorem~\ref{thm3.30}, we have
\begin{equation}\label{Fdelta+}
F(\de_+(t))=\pi-\omega-\rho_{\de_+}(t)+\l\,(t-l), \quad 0\leq t\leq l.
\end{equation}
Since $F(p)$ determines the leaf of the helicoidal foliation that contains $p\in \Sigma\setminus \G$, proving that $F\leq 0$ on $\Sigma$ is equivalent to proving that
$\Sigma$ lies at the non-positive side of the leaf $\mathcal H_0$ in the above angular domain.

In order to conclude that $F\leq 0$ on $\Sigma$, we will apply the maximum principle
by comparing $\Sigma$ with some leaves of the helicoidal foliation. We first need to control the relative position of the boundary of $\Sigma$ with respect to $\mathcal H_0$. Recall that $F=0$ along $\beta_+$.

\medskip
\noindent
{\em Step 1: $F\leq 0$ along $\delta_-$.} \newline
By~\eqref{Fdelta+}, $F(\bk)=\pi-\omega-\l l\leq 0$ (which is non-positive by hypothesis). Since $\delta_-$ is a rule ($t=0$, $\theta =\pi -\omega$) of a helicoidal leaf of the foliation, we conclude that $F$ takes the constant value $\pi -\omega -\l \, l$ on $\de_-$, and Step 1 follows.

\medskip
\noindent
{\em Step 2: $F\leq 0$ along $\beta_-$.} \newline
Along $\be_-\setminus\{{\bf z}_-\}$, we have $\meta{\be_-(r)}{{\bf v}_+}=-\sin r\,\cos\omega<0$ by \eqref{zpm}, \eqref{upm} and \eqref{beta}. Since $\meta{p}{{\bf v}_+}=\cos s\,\sin t$ by \eqref{helcoord}, we deduce that $t<0$ there.
Moreover, $\theta\leq\pi-\omega$, and hence $F=\theta+\l(t-l)
<\pi-\omega-\l l\leq 0$. At ${\bf z}_-$ we have $t=0$ and $\theta=\pi-\omega$,
so $F({\bf z}_-)=\pi-\omega-\l l\leq 0$. This proves Step 2.

\medskip
\noindent
{\em Step 3: $F<0$ along $\a\setminus\{\by_+\}$.} \newline
Recall from \eqref{zpm} that
${\bf w}_+=-\sin l\,\bk+\cos l\,{\bf v}_+$. By \eqref{helcoord}, we have
$\meta{p}{{\bf w}_+}=\cos s\,\sin(t-l)$. Since $t\in(-\pi/2,\pi/2)$ and $l\in(0,\pi/2)$,
the inequality $\meta{p}{{\bf w}_+}<0$ is equivalent to $t<l$.

At the endpoints of $\a$ we have $\meta{\by_+}{{\bf w}_+}=0$ because ${\bf w}_+$ is orthogonal to both ${\bf z}_+$ and ${\bf u}_+$, whereas
\[
\meta{\by_-}{{\bf w}_+}
=
-\cos l\, \bigl(\cos\overline{r}\,\sin l +\sin\overline{r}\,\cos\omega\bigr)
=
-\cos l\,\sqrt{\sin^2 l+\cos^2\omega}<0,
\]
by \eqref{zpm}, \eqref{upm} and \eqref{valores}.
As $\a$ is the minimizing geodesic arc joining $\by_+$ and $\by_-$ and has length less than $\pi$, it follows that $\meta{p}{{\bf w}_+}<0$ on $\a\setminus\{\by_+\}$.
Consequently, $t<l$ along $\a\setminus\{\by_+\}$.
Also, since both $\by_+$ and $\by_-$ lie in $\B_3^+$, the whole arc $\a$ is contained in
$\B_3^+$. In particular, $\theta\in(-\omega,\pi-\omega)$ along $\a$.
At $\by_+$ we have $t=l$ and $\theta=0$, so $F(\by_+)=0$. To determine the sign of $F$
at the remaining points of $\a$, we distinguish two cases.

If $t\leq 0$, then $F=\theta+\l(t-l)<\pi-\omega-\l l\leq 0$ and we are done.

Suppose now that $0<t<l$; since $\a$ is orthogonal to $\be_+$ at $\by_+$,
and $N(\by_+)$ is orthogonal to the great circle
containing $\a$, we have
\[
\meta{p}{\be_+'(\overline{r})}
=\meta{p}{N(\by_+)}=0,
\qquad p\in\a.
\]
Using
\[
\be_+'(\overline{r})=-\sin\overline{r}\,{\bf z}_+
+\cos\overline{r}\,{\bf u}_+,\qquad
N(\by_+)=\cos\theta_{\be_+}\,N({\bf z}_+)
+\sin\theta_{\be_+}\,{\bf w}_+,
\]
where the second identity follows from \eqref{Nb+},
these two orthogonality conditions become
\[
\begin{aligned}
	\sin s\,\cos\theta
	&=\tan\overline{r}\,\cos s\,\cos(l-t),\\
	\sin s\,\sin\theta
	&=\tan\theta_{\be_+}\,\cos s\,\sin(l-t).
\end{aligned}
\]
Both right-hand sides are positive, so
$\theta\in(0,\pi/2)$. Dividing the second
identity by the first one, we obtain
\[
\tan\theta
=\frac{\tan\theta_{\be_+}}{\tan\overline{r}}\,
\tan(l-t)
=\l\,\tan(l-t),
\]
where the last equality follows from
\eqref{valores} and the definition of $\l$.

As $\l>1$, the function
\[
g(x):=\arctan(\l\tan x)-\l x,
\qquad x\in[0,\pi/2),
\]
satisfies $g(0)=0$ and
\[
g'(x)=
-\frac{\l(\l^2-1)\tan^2 x}
{1+\l^2\tan^2 x}<0
\qquad\mbox{for }x\in(0,\pi/2).
\]
Therefore, $F=\arctan\bigl(\l\tan(l-t)\bigr)-\l(l-t)=g(l-t)<0$.
This completes the proof of Step 3.

Steps 1, 2, 3 show that $F\leq 0$ along all the boundary arcs of $\Sigma$, except possibly along the interior of $\de_+$. Recall also that $F$ extends continuously to
$\de_+$ and that $F(\bk)\leq 0$, $F({\bf z}_+)=0$.

\medskip
\noindent
{\em Step 4: $F\leq 0$ on $\Sigma$.} \newline
Suppose, by contradiction, that the maximum of
$F$ on the compact disk $\Sigma$ is $M>0$,
and let $p_0\in\Sigma$ be a point where this
maximum is attained. Then either
$p_0\in\operatorname{Int}(\Sigma)$ or
$p_0\in\de_+\setminus\{\bk,{\bf z}_+\}$.

Let $\mathcal H_M=\{ \theta=\l(l-t)+M \}$ be the helicoid of axis $\G$
and pitch $-\l$ corresponding to the level $F=M$. If $p_0\in\operatorname{Int}(\Sigma)$, then $\Sigma$ is tangent to $\mathcal H_M$ at $p_0$ and lies locally on one side of $\mathcal H_M$, because $F\leq M$ on $\Sigma$. The interior maximum principle implies that
$\Sigma$ and $\mathcal H_M$ coincide locally around $p_0$.

Suppose now that $p_0\in\de_+\setminus\{\bk,{\bf z}_+\}$. In this case, $\Sigma$ and $\mathcal H_M$ share the boundary arc $\de_+$ (after cutting $\mathcal H_M$ along its axis $\G$ and choosing the appropriate local half of $\mathcal H_M$). By the definition of the continuous extension of $F$ to $\de_+$, the equality $F(p_0)=M$ means that the inward unit conormals to $\Sigma$ and $\mathcal H_M$ coincide at $p_0$. Thus, both surfaces have the same tangent half-plane at $p_0$.

To check the one-sidedness condition for  $\Sigma$ and $\mathcal H_M$ near $p_0$, consider the smooth function obtained from \eqref{Psic} by replacing
$\l$ by $-\l$ and taking $c=M+\l l$:
\[
\Psi(p)=\meta{p}{{\bf b}_2}	\cos\bigl(M+\l(l-t)\bigr)
-\meta{p}{{\bf b}_1}\sin\bigl(M+\l(l-t)\bigr).
\]
Using the expression for $p$ in~\eqref{helcoord}, we have $\Psi(p)=\sin s\,\sin(F(p)-M)$ off the axis $\G$.
The set $\{ \Psi=0\} $ describes $\mathcal H_M$ locally near $p_0$, and the differential of $\Psi$ does not vanish there. Since $F\leq M$ on $\Sigma$ and $F(p)$ tends to $M$ as $p$ approaches $p_0$ in $\Sigma$, we have $\Psi\leq 0$ on $\Sigma$ near $p_0$. Hence $\Sigma$ lies locally on one side of $\mathcal H_M$. The boundary maximum principle again implies that both $\Sigma,\mathcal H_M$ coincide locally.

In either case, the interior maximum principle and the connectedness of $\operatorname{Int}(\Sigma)$ give $F\equiv M$ on $\Sigma$, contradicting the fact that $F=0$ along $\be_+$. Now Step 4 is proved.

\medskip
\noindent
{\it Step 5. $\tan\rho_{\be_+}(r)\leq\l\,\tan r$ along $\be_+$.}
\newline
Along $\be_+$, the inward unit conormal of $\Sigma$ is, by~\eqref{etabeta}, $\eta=
\sin\rho_{\be_+}\,N({\bf z}_+)
-\cos\rho_{\be_+}\,{\bf w}_+$.

Recall that along $\be_+(r)$ the coordinates
in \eqref{helcoord} are $s=r$, $t=l$ and
$\theta=0$. Hence the corresponding coordinate
vector fields satisfy $\partial_t p=\cos r\,{\bf w}_+$, $\partial_\theta p=\sin r\,N({\bf z}_+)$. It follows that
\[
dt(\eta)=-\frac{\cos\rho_{\be_+}}{\cos r},
\qquad
d\theta(\eta)=\frac{\sin\rho_{\be_+}}{\sin r}.
\]

Since $F\leq 0$ on $\Sigma$ by Step~4 and $F=0$ along $\be_+$, we have
\[
0\geq dF(\eta)
=\frac{\sin\rho_{\be_+}}{\sin r}
-\l\,\frac{\cos\rho_{\be_+}}{\cos r},
\qquad 0<r<\overline{r}.
\]
As $r,\rho_{\be_+}\in(0,\pi/2)$, this is equivalent to the inequality in Step 5.

\medskip
\noindent
{\it Step 6. $\tan\rho_{\be_+}(r)<\l\,\tan r$ for every $r\in(0,\overline{r})$} (this finishes the proof of the lemma).
\newline
Arguing by contradiction, suppose that equality holds at some interior point $p_0$ of $\be_+$. By the proof of Step~5, $dF(\eta)=0$ at $p_0$. Since $F$ is constant along $\be_+$, its differential vanishes on the whole tangent plane to $\Sigma$ at $p_0$.
Thus $\Sigma$ is tangent at $p_0$ to the helicoid $\mathcal H_0$ corresponding to
the level $F=0$. Moreover, $\Sigma$ and $\mathcal H_0$ share the arc $\be_+$, and $\Sigma$ lies locally on one side of $\mathcal H_0$ because $F\leq 0$. Applying the boundary maximum principle to the appropriate local half of $\mathcal H_0$, we conclude that both surfaces coincide locally, and hence that $F\equiv 0$ on $\Sigma$. This contradicts the strict negativity of $F$ along $\a\setminus\{\by_+\}$ proved in Step~3.
\end{proof}

\begin{lemma}[lower barrier]\label{lemBarrierDown}
Along $\be_+$,
\begin{equation}\label{barrierDown}
\rho_{\be_+}(r)\geq \frac{\theta_{\be_+}}{\overline r}\,r\qquad(0\leq r\leq\overline r).
\end{equation}
\end{lemma}

\begin{proof}
Put $\lambda:=\theta_{\be_+}/\overline r$.

\medskip
\noindent
{\em Step 1: Construction of the comparison helicoid $\mathcal{H}_0$.}
\newline
We use \eqref{helcoord} with
\[
\G=\G_{{\bf z}_+,{\bf u}_+},\qquad
{\bf a}_1={\bf z}_+,\qquad
{\bf a}_2={\bf u}_+,\qquad
{\bf b}_1=-{\bf w}_+,\qquad
{\bf b}_2=N({\bf z}_+).
\]
By \eqref{Nb+}, we have $N(\by_+)=
\cos\theta_{\be_+}\,{\bf b}_2
-\sin\theta_{\be_+}\,{\bf b}_1$.
Consider the one-parameter family of helicoids $\mathcal H_c=\{\theta=\l t+c\}$,
$c\in\R$, all with common axis $\G$ and pitch $\l$. The comparison helicoid $\mathcal H_0$ is parameterized by
\[
X(s,t)=
\cos s\,(\cos t\,{\bf a}_1+\sin t\,{\bf a}_2)
+\sin s\,(\cos(\l t)\,{\bf b}_1
+\sin(\l t)\,{\bf b}_2).
\]
Observe that $\de_+$ is contained in the rule of $\mathcal H_0$ corresponding to $t=0$, since $X(s,0)=\cos s\,{\bf z}_+-\sin s\,{\bf w}_+=\de_+(l-s)$, $0\leq s\leq l$. Along the axis of $\mathcal{H}_0$ we have $X(0,r)=\be_+(r)$, $X_t(0,r)=\be_+'(r)$,
and $X_s(0,r)=\cos(\l r)\,{\bf b}_1+\sin(\l r)\,{\bf b}_2$.
Hence, the unit normal to $\mathcal H_0$ along
$\be_+$ that agrees with $N({\bf z}_+)$ at
${\bf z}_+$ is
\[
N_{\mathcal H_0}(\be_+(r))
=\cos(\l r)\,{\bf b}_2-\sin(\l r)\,{\bf b}_1
=\cos(\l r)\,N({\bf z}_+)+\sin(\l r)\,{\bf w}_+.
\]
Comparing with \eqref{Nb+}, we obtain $\rho_{\mathcal H_0,\be_+}(r)=\l r$.
In particular, $N_{\mathcal H_0}(\by_+)=N(\by_+)$.
Since $\a$ is orthogonal to $\be_+$ at $\by_+$,
the great circle containing $\a$ is the rule
of $\mathcal H_0$ corresponding to $t=\overline{r}$.
More precisely, $\a'(0)=\cos\theta_{\be_+}\,{\bf b}_1+\sin\theta_{\be_+}\,{\bf b}_2$,
where $\a$ is parameterized by arc length
starting at $\by_+$. Indeed, this is the unit vector orthogonal to
$\by_+$, $\be_+'(\overline{r})$ and $N(\by_+)$
pointing towards $\by_-$.

\medskip
\noindent
{\em Step 2: Determination of the angular coordinates.}
\newline
By Lemma~\ref{lem3.13} and the proof of item~\ref{3.30-7} of Theorem~\ref{thm3.30}
(recall that $N({\bf y}_+)={\bf J}_\alpha$ by~\eqref{Ny+}), the two faces of $U_{l,\omega}$ containing $\be_+$ give
$\meta{p}{N({\bf z}_+)}\geq 0$, $\meta{p}{N(\by_+)}\leq 0$ for every $p\in U_{l,\omega}$. In the coordinates $s,\theta$ of \eqref{helcoord},
these inequalities read $\sin s\,\sin\theta\geq 0$, $\sin s\,\sin(\theta-\theta_{\be_+})\leq 0$. Since $\theta_{\be_+}\in(0,\pi/2)$, we can choose a continuous determination of $\theta$ on $U_{l,\omega}\setminus\G$ satisfying
$0\leq\theta\leq\theta_{\be_+}$.

Moreover, the intersection of the above two faces is precisely $\be_+$, and hence
$\Sigma\cap\G=U_{l,\omega}\cap\G=\be_+$. Since $\be_+'(\overline{r})
=-\sin\overline{r}\,{\bf z}_+ +\cos\overline{r}\,{\bf u}_+$, \eqref{helcoord}
yields $\meta{p}{\be_+'(\overline{r})}
=\cos s\,\sin(t-\overline{r})$.

As $\a$ is orthogonal to $\be_+$ at $\by_+$, the vector $\be_+'(\overline{r})$ is orthogonal to both $\by_+$ and $\a'(0)$, and hence to the plane of $\R^4$ containing the great circle of $\a$. In particular, $\meta{\by_+}{\be_+'(\overline{r})}
=\meta{\by_-}{\be_+'(\overline{r})}=0$. On the other hand, by \eqref{zpm} and \eqref{upm}, $\meta{\bk}{\be_+'(\overline{r})}=-\sin\overline{r}\,\cos l<0$,
$\meta{{\bf z}_+}{\be_+'(\overline{r})}=-\sin\overline{r}<0$, and
$\meta{{\bf z}_-}{\be_+'(\overline{r})}=-\sin\overline{r}\,\cos^2l
-\cos\overline{r}\,\sin l\cos\omega<0$.
Since $U_{l,\omega}$ is the spherical convex hull of the five vertices of $\mathcal P_{l,\omega}$ (item~3 of Lemma~\ref{lem3.13}), it follows that $\meta{p}{\be_+'(\overline{r})}\leq 0$ on $U_{l,\omega}$, with equality precisely along $\a$. Consequently, we can choose a continuous determination of $t$ on $U_{l,\omega}\setminus\G^\perp$ satisfying
$\overline{r}-\pi\leq t\leq\overline{r}$.

\medskip
\noindent
{\em Step 3: Definition of $F$ and its behavior
at the axis $\G$ and the polar circle $\G^\perp$.}
\newline
Since $\be_+'(\overline{r})$ lies in the plane of $\G$, we have $U_{l,\omega}\cap\G^\perp\subset\a$. To describe this intersection, let
$\mathrm{pr}$ denote the orthogonal projection from $\mathbb{R}^4$ onto the plane of $\G$. Parameterizing $\a$ by arc length $\sigma\in[0,2\overline{s}]$ starting at $\by_+$, we have $\a(\sigma)=\cos\sigma\,\by_+ +\sin\sigma\,\a'(0)$.
As $\a'(0)$ is orthogonal to the plane of $\G$, $\mathrm{pr}(\a(\sigma))=\cos\sigma\,\by_+$. Hence $\Sigma\cap\G^\perp$ consists of at most one point, namely ${\bf q}_0:=\a(\pi/2)$,
which exists if and only if $2\overline{s}\geq\pi/2$.

Now define $F\colon\Sigma\setminus(\G\cup\G^\perp)\to\R$ by $F(p):=\theta(p)-\l t(p)$. Its level sets are the intersections of $\Sigma\setminus(\G\cup\G^\perp)$ with the leaves of the helicoidal foliation $\{\mathcal H_c\}_c$.
As in the proof of Lemma~\ref{lemBarrierUp}, we extend $F$ continuously to $\be_+$ using the limiting value of $\theta$ determined by the inward unit conormal of $\Sigma$ along $\be_+$. By \eqref{etabeta}, this conormal is $\eta=
\cos\rho_{\be_+}\,{\bf b}_1+\sin\rho_{\be_+}\,{\bf b}_2$.
Therefore, the extension of $F$ to $\be_+$ is given by
\begin{equation}\label{FbetaDown}
F(\be_+(r))=\rho_{\be_+}(r)-\l r,
\qquad 0\leq r\leq\overline{r}.
\end{equation}
In particular, $F({\bf z}_+)=F(\by_+)=0$.

If ${\bf q}_0$ exists, $F$ need not extend continuously to this point. Nevertheless, since $t\leq\overline{r}$, we have $F(p)\geq\theta(p)-\theta_{\be_+}$.
As $\theta$ extends continuously to ${\bf q}_0$ with $\theta({\bf q}_0)=\theta_{\be_+}$ (recall that ${\bf q}_0=\a'(0)=\cos\theta_{\be_+}\,{\bf b}_1
+\sin\theta_{\be_+}\,{\bf b}_2$ by Step~1), we obtain
\begin{equation}\label{FpolarDown}
\liminf_{p\to{\bf q}_0}F(p)\geq 0.
\end{equation}
Thus, if $F$ takes negative values, no minimizing sequence for $F$ can accumulate at ${\bf q}_0$.

\medskip
\noindent
{\em Step 4: $F\geq 0$ along
$\partial\Sigma\setminus\be_+$,
except at ${\bf q}_0$ if this point exists.}
\newline
We examine the boundary arcs separately. Along $\de_+\setminus\{{\bf z}_+\}$
(the rule $t=0$ and $\theta=0$ of $\mathcal{H}_0)$,
we have $F=0$.

Along $\de_-$, we write $\de_-(a)=\cos a\,\bk+\sin a\,{\bf v}_-$, hence $\meta{\de_-(a)}{{\bf a}_1}=\cos a\,\cos l>0$, $\meta{\de_-(a)}{{\bf a}_2}
=-\sin a\,\cos\omega\leq 0$. By \eqref{helcoord}, these inequalities imply
$\cos t>0$ and $\sin t\leq 0$.
Taking into account our choice of the determination
of $t$ in Step~2, we deduce that $t\in(-\pi/2,0]$.
Since $\theta\geq 0$, we conclude that
$F=\theta-\l t\geq 0$ along $\de_-$.

By item~2 of Lemma~\ref{lem3.13}, $\beta_-$ is contained in the totally geodesic sphere $\mathbb S^2_\alpha$, which is orthogonal to $N(\by_+)$ by~\eqref{Ny+}; so $\sin s\,\sin(\theta-\theta_{\be_+})=0$ along $\be_-$, where $\sin s>0$. As $0\leq\theta\leq\theta_{\be_+}$, we deduce that $\theta=\theta_{\be_+}$ along $\be_-$ (except at ${\bf q}_0$ if it coincides with $\by_-$). Since $t\leq\overline{r}$, we obtain $F=\theta_{\be_+}-\l t =\l(\overline{r}-t)\geq 0$.

Finally, recall that $\a$ is contained in the great-circle rule of $\mathcal H_0$ through $\by_+$. By Step~3, the determination of $t$ along $\a$ satisfies
\[
t=
\begin{cases}
\overline{r},&0<\sigma<\pi/2,\\
\overline{r}-\pi,&\pi/2<\sigma\leq 2\overline{s},
\end{cases} \quad \mbox{and thus, }\quad
F(\a(\sigma))=
\begin{cases}
0,&0<\sigma<\pi/2,\\
\l\pi,&\pi/2<\sigma\leq 2\overline{s}.
\end{cases}
\]
In particular, $F\geq 0$ along $\a$ wherever
$F$ is defined, and $F=0$ along $\a_+$,
since $\overline{s}<\pi/2$.
This completes Step~4.

\medskip
\noindent
{\em Step 5: $F\geq 0$ on $\Sigma$,
except at ${\bf q}_0$ if this point exists.}
\newline
Suppose, by contradiction, that $F$ takes negative values. By compactness of $\Sigma$
and \eqref{FpolarDown}, a negative minimum $m<0$ of $F$ is attained at some point $p_0$. By Step~4 and the fact that $F({\bf z}_+)=F(\by_+)=0$, either $p_0\in\operatorname{Int}(\Sigma)$ or $p_0\in \be_+\setminus\{{\bf z}_+,\by_+\}$.

Consider the helicoid $\mathcal H_m=\{\theta=\l t+m\}$. At an interior contact, the interior maximum principle gives local coincidence. At an axial contact, the inward conormals agree and the defining function~\eqref{Psic} satisfies $\Psi_m=\sin s\,\sin(F-m)\geq0$ near $p_0$ by continuity of $F$. Thus the boundary maximum principle applies as in Step~4 of the proof of Lemma~\ref{lemBarrierUp}. In either case, connectedness and the interior maximum principle give $F\equiv m$, contrary to $F=0$ along $\de_+$. This proves Step~5.

Finally, by Step~5 and \eqref{FbetaDown}, we have $0\leq \rho_{\be_+}(r)-\l r$, which proves the lemma.
\end{proof}

\subsubsection{Monotonicity of $L$ along the level curves $\tau=\overline{\tau}$}
\begin{lemma}
\label{lemLtau}
For every fixed $\overline{\tau}\in(0,\pi/2)$, the function $\omega\in (\arctan(\sqrt2\tan\overline\tau),\pi/2)\mapsto 
L_{\overline{\tau}}(\omega)$ satisfies $L_{\overline{\tau}}'(\omega)<0$.
\end{lemma}

\begin{proof}
By linearity, \eqref{primeravar} gives
\[
L_{\overline{\tau}}'(\omega)
=
\meta{{\bf x}_{\overline{\tau}}'}{\g '(L)}
+I_{\overline{\tau}},
\qquad
I_{\overline{\tau}}
:=
\int_0^L\kappa\,u_{\overline{\tau}}\,ds.
\]

By Lemma~\ref{lemtau}, ${\bf x}_{\overline{\tau}}'=c\,(\bk-\meta{\bk}{{\bf x}}\,{\bf x})$ for some $c>0$, and by \eqref{gammaprima}, \eqref{eq126} and $\meta{\bk}{\be_+'(\overline{r})}=-\cos l\,\sin \overline{r}$ (see~\eqref{10a}),
\[
\meta{{\bf x}_{\overline{\tau}}'}{\g '(L)}
=
-c\bigl(
\sin\theta_{\a_+}\sin l\,\sin\theta_{\be_+}
+
\cos\theta_{\a_+}\cos l\,\sin\overline r
\bigr)<0.
\]
For the integral term, $u_{\overline{\tau}}=0$ along $\de_{\pm}$ by Proposition~\ref{datoDirichlet}. Along $\be_+$, as $l_{\overline{\tau}}'(\omega)<0$ by~\eqref{dltau}, equation~\eqref{datoBeta} gives
\[
u_{\overline{\tau}}(\be_+(r))=\cos r\, \cos \rho_{\be_+}(r)\, \Big( \tan r-|l_{\overline{\tau}}'(\omega)|\, \tan \rho_{\be_+}(r)\Big) ,\qquad 0\leq r\leq \overline{r}.
\]
By~\eqref{dltau}, $|l_{\overline{\tau}}'(\omega)|\geq 1$, because $1+\cos 2l\, \cos 2\omega -\sin 2l\, \sin 2\omega =1+\cos (2l+2\omega)\geq 0$. On the other hand, \eqref{valores} gives $\tan \theta_{\be_+}=\tan l\, \tan \omega \, \tan \overline{r}$, which is greater than $\tan \overline{r}$ because $(l,\omega)\in \mathfrak{T}^+$ (item~\ref{rem4.5(3)} of Remark~\ref{rem4.8}). Hence $\theta_{\be_+}>\overline{r}$, and~\eqref{barrierDown} implies that $\rho_{\be_+}(r)\geq r$ for every $r\in [0,\overline{r}]$. Since $|l_{\overline{\tau}}'(\omega)|\geq 1$ and $r\leq \rho_{\be_+}(r)<\pi/2$, the bracket in the above expression of $u_{\overline{\tau}}(\be_+(r))$ is non-positive, and thus $u_{\overline{\tau}}\leq 0$ along $\be_+$.

Along $\a_+$, \eqref{Valpha}, Lemma~\ref{lemtau}, \eqref{NalphaJs} and \eqref{Ny+} give
\[
u_{\overline\tau}(\a_+(s))
=c\,\cos(\overline s-s)\,
\frac{\sin(\vartheta-\rho_{\a_+}(s))}{\sin\vartheta}\,
\meta{\bk}{N(\by_+)}<0,
\]
because $N(\a_+(s))$ is orthogonal to ${\bf x}$ by \eqref{Na+} and \eqref{baseNy}, $\meta{\bk}{{\bf J}_{\bf x}}=0$ by \eqref{Jx}, and $0\leq\rho_{\a_+}(s)<\vartheta<\pi/2$ by \eqref{rhoalphabound}. The values of $u_{\overline{\tau}}$ along $\be_-$ and $\a_-$ follow by $\mathcal R_2$-symmetry.

Summarizing, $u_{\overline{\tau}}\leq 0$ on $\partial \Sigma_{l,\omega}$. Since $u_{\overline{\tau}}$ is a Jacobi function with the regularity stated after \eqref{defu} and is not identically zero, item~(8.A) of Theorem~\ref{thm3.30} and item~\ref{lem5.2.2} of Lemma~\ref{lem:spectralMP} (with $q=|A|^2+2$)
applied to $-u_{\overline{\tau}}$, give $u_{\overline{\tau}}<0$ in the interior of	$\Sigma_{l,\omega}$,
and therefore $L_{\overline{\tau}}'(\omega)<0$.
\end{proof}
\subsubsection{The level set $L^{-1}(\pi/2)$}
\begin{proposition}\label{propXi}
For every $\tau\in (0,\pi/2)$ there is exactly one $\omega_{\tau}\in (\arctan(\sqrt2\tan\tau),\pi/2)$ such that $L_{\tau}(\omega_{\tau})=\pi/2$. The map
\[
\Xi\colon (0,\pi/2)\to L_+^{-1}(\pi/2),\qquad \Xi(\tau)=(l_\tau(\omega_\tau),\omega_\tau),
\]
is an analytic bijection onto the length level $L_+^{-1}(\pi/2):=\{(l,\omega)\in\mathfrak T^+:L(l,\omega)=\pi/2\}$, and its inverse is the restriction of $\tau$.
\end{proposition}
\begin{proof}
Fix $\overline{\tau}\in (0,\pi/2)$ and consider the curve $\omega \in
(\arctan(\sqrt2\tan\overline\tau),\pi/2)\mapsto (l_{\overline\tau}(\omega),\omega)$ where $l_{\overline\tau}$ is given by \eqref{lomega}.	At the endpoint of this curve on $l=\pi/2$, the parameters tend to
$\left(\pi/2,\arctan(\sqrt2\tan\overline\tau)\right)$ where $L>\pi/2$ by~\eqref{lema4.5}, and $L$ is continuous up to $l=\pi/2$ by Lemma~\ref{lemLpi2}. At the other endpoint, $(l,\omega)\to(0,\pi/2)$, and $L$ tends to zero by~\eqref{LengthVertex}.
Moreover, Lemma~\ref{lemLtau} gives $L_{\overline\tau}'(\omega)<0$.
Thus $\omega_{\overline\tau}$ exists and is unique.
Since the curves considered above are the level curves of $\tau$ in $\mathfrak T^+$ (Definition~\ref{deftau} and \eqref{lomega}) and foliate it, $\Xi$ is a bijection onto $L_+^{-1}(\pi/2)$ and $\tau \circ \Xi$ is the identity.
The analytic implicit function theorem and $L_\tau'(\omega_\tau)<0$ imply
that $\omega_\tau$, and hence $\Xi$, is analytic.
\end{proof} 
We write $\Sigma_\tau:=\Sigma_{\Xi(\tau)}$ and $\Sigma^*_\tau$ for its conjugate, normalized by {\rm (\ref{list:conjugate-normalization-1})--(\ref{M3})} and {\rm (\ref{list:conjugate-boundary-1})}. 
By Proposition~\ref{analyticdependence}, the induced metric and the conjugate shape operator $J\circ A$ depend real-analytically on $(l,\omega)$ in every $C^k$ norm up to the vertices (the sign of $J$ prescribed in {\rm (\ref{M2})} is locally constant, since the geodesic curvature of	$\de_+^*$ at $\bk$ never vanishes). Integrating the frame equations with the fixed initial	frame determined by the above normalization gives
conjugate immersions $F^*_{l,\omega}\colon\Sigma_0\to\esf^3$ with the same analytic dependence. By Proposition~\ref{propXi}, the surfaces $\Sigma_\tau$, $\Sigma^*_\tau$ and their vertices depend real-analytically on $\tau$.

\subsection{The angle function $\Theta$}

We are now ready to determine the totally geodesic two-spheres $\esf ^2 _{\be_+^*}$ and $\esf ^2 _{\a^*}$ introduced in (\ref{list:conjugate-boundary-3}), for each conjugate $\Sigma ^*_{\tau}$, $\tau \in (0, \pi /2)$.

Parameterize $\de_+^*$ by arc length, starting at $\bk$. By~{\rm (\ref{list:conjugate-boundary-4})}, its geodesic curvature with respect to $-N^*$ is positive, its length is $l<\pi/2$, and its total curvature is $\pi-\omega<\pi$. Since $-N^*(\bk)=\bj$, item~1 of Lemma~\ref{Embeddedness2} and $d_{\esf^3}(\bk,\de_+^*(t))\le t$ give
\begin{equation}\label{deltapos}
\meta{\de_+^*(t)}{\bj}>0,\qquad
\meta{\de_+^*(t)}{\bk}\ge\cos t>0\qquad(0<t\le l).
\end{equation}

\begin{lemma}
\label{l63}
For every $\tau\in (0,\pi/2)$, we have $\esf ^2 _{\a^*}=\mathcal S _4$. Furthermore, there exists an analytic function $\tau \in (0, \pi /2)
\mapsto \Theta:=\Theta(\tau) \in (-\pi /2,\pi /2)$ such that 
\begin{equation}
\label{18}
\esf ^2 _{\be_+^*}=\set{{\bf v}_{\Theta}}^\perp \cap  \esf ^3,
\end{equation}
where 
\begin{equation}
\label{vtheta}
{\bf v}_{\Theta}:=\cos \Theta \,{\bf e}-\sin  \Theta\, {\bf j}.
\end{equation} 
\end{lemma}
\begin{proof}
As ${\rm Length}(\g)=L(\Xi (\tau))=\pi/2$ by Proposition~\ref{propXi}, \eqref{14a} and~\eqref{15a} give $d_{\esf ^3}({\bf k},\esf ^2 _{\a^*})=\pi/2$. Hence, $\esf ^2 _{\a^*} = \mathcal S _4$.
			
Since conjugation is isometric, $\be_+^*$ meets $\a^*$ at $\by_+^*$ and $\de_+^*$ at ${\bf z}_+^*$ at right angles. As $N^*$ is tangent to the totally geodesic two-spheres that contain these arcs, $\esf^2_{\be_+^*}$ is orthogonal to $\esf^2_{\a^*}=\mathcal S_4$ and to $\mathcal S_2$; hence $\pm\bk,\pm\bi\in\esf^2_{\be_+^*}$.
			
Since ${\bf z}_+^*\in\esf^2_{\be_+^*}$ and $\meta{{\bf z}_+^*}{\bj}>0$ by~\eqref{deltapos}, there is a unique $\Theta\in(-\pi/2,\pi/2)$ satisfying~\eqref{18}, with $\tan\Theta=\meta{{\bf z}_+^*}{\bee}/\meta{{\bf z}_+^*}{\bj}$.
The vertices depend analytically on $\tau$, so $\Theta$ does as well.
\end{proof}

Set $\Xi (\tau) = (l, \omega)$ and $\Theta =\Theta  (\tau)$. Since $\bz_+^*\in\esf^2_{\be_+^*}\cap\mathcal S_2$ has positive $\bj$- and $\bk$-coordinates by~\eqref{deltapos}, it lies in the interior of 
the segment $[\bk , {\bf w}_\Theta]$, where 
\begin{equation}\label{wT}
{\bf w}_\Theta := \cos \Theta \,{\bf j}+\sin  \Theta\, {\bf e};
\end{equation}
that is,
\begin{equation}\label{z*}
{\bf z}^*_+ = \cos a \,{\bf k}+\sin a\,  {\bf w}_{\Theta},
\end{equation}
for some $a=a(\tau)\in (0,\pi/2)$.

\subsubsection{Properties of the function $\Theta(\tau)$}
\label{sec7.3.2}

\begin{lemma}
\label{AreaTheta}
Given $\tau\in (0,\pi/2)$ and $\Xi(\tau)=(l,\omega)$, let $D_{\delta_+^*}=D_{\delta_+^*}(l,\omega)\subset \mathcal S_2$ be the region bounded by $\de_+^*$ together with the minimizing geodesic segment joining ${\bf k}$ and ${\bf z}_+^*$. Then $D_{\delta_+^*}$ is a convex disk contained in an open hemisphere of $\mathcal S_2$, its interior angle at ${\bf z}_+^*$ equals $\pi/2$, its interior angle at ${\bf k}$ equals $\pi/2-\Theta$, and
\begin{equation}\label{AreaThetaEq}
{\rm Area}(D_{\delta_+^*})=\omega-\Theta .
\end{equation}
Moreover, the restriction of $N^*$ to $\de_+^*$ is the outward unit normal of $D_{\delta_+^*}$ along $\de_+^*$, and
\begin{equation}\label{Nz*1}
N^*(\bz_+^*)=
-\sin a\,\bk+\cos a\,{\bf w}_\Theta,
\end{equation}
where $a\in (0,\pi/2)$ and ${\bf w}_\Theta$ are given by~\eqref{z*} and~\eqref{wT}.
\end{lemma}
\begin{proof}
As $\de_+^*$ is strictly convex (see after~\eqref{polygon}), ${\rm Length}(\de_+^*)=l<\pi/2$ and ${\rm Length}(N^*\circ\de_+^*)=\pi-\omega<\pi$ by~\eqref{19}, item~2 of Lemma~\ref{Embeddedness2} applies to $\de_+^*$, and $D_{\delta_+^*}$ is a convex disk contained in an open hemisphere of $\mathcal S_2$.

Since $N^*(\bk)=-\bj$ points to the exterior of the convex disk
$D_{\delta_+^*}$ at $\bk$, continuity of $N^*$ along $\de_+^*$ shows
that $N^*$ is the outward unit normal of $\de_+^*$ in $\mathcal S_2$
along the whole arc. As $\Sigma^*$ is orthogonal at $\bz_+^*$ to $\mathcal S_2$ and to $\esf^2_{\be_+^*}$, $N^*(\bz_+^*)$ is tangent to both, so $N^*(\bz_+^*)=\pm(-\sin a\,\bk+\cos a\,{\bf w}_\Theta)$ by~\eqref{z*}; since $N^*$ is the outward normal, the sign is positive, which is~\eqref{Nz*1}.

By~\eqref{z*} and~\eqref{Nz*1}, the segment $[{\bf k},{\bf z}_+^*]$ arrives at ${\bf z}_+^*$ with velocity $N^*({\bf z}_+^*)$, which is orthogonal to $(\de_+^*)'(l)$; so the interior angle of $D_{\delta_+^*}$ there is $\pi/2$. At ${\bf k}$, the segment leaves in the direction ${\bf w}_\Theta$, while $(\de_+^*)'(0)={\bf e}$ by~(\ref{M3}); as $\langle {\bf e},{\bf w}_\Theta\rangle=\sin\Theta$ by~\eqref{wT}, the interior angle of $D_{\delta_+^*}$ at ${\bf k}$ is $\arccos(\sin\Theta)=\pi/2-\Theta$.

Finally, the Gauss--Bonnet theorem applied to $D_{\delta_+^*}$ 
gives
\[
{\rm Area}(D_{\delta_+^*})+\int_{\de_+^*}\kappa_{\de_+^*}+\frac{\pi}{2}+\Big(\frac{\pi}{2}+\Theta\Big)=2\pi ,
\]
where $\kappa_{\de_+^*}>0$ is computed with respect to the normal pointing into the convex region $D_{\delta_+^*}$. By~\eqref{19}, $\int_{\de_+^*}\kappa_{\de_+^*}=\pi-\omega$, and~\eqref{AreaThetaEq} follows. 
\end{proof}

\begin{lemma}\label{ThetaPos}
For every $\tau\in (0,\pi/2)$, writing $\Xi(\tau)=(l,\omega)$, we have
\begin{equation}\label{ThetaPosBound}
\Theta(\tau)=0\quad\text{ implies }\quad\omega<\overline\omega:=\Big(1-\frac{\sqrt3}{2}\Big)\pi .
\end{equation}
\end{lemma}
\begin{proof}
Let $D_{\delta_+^*}$ be the disk of Lemma~\ref{AreaTheta}, let $\G$ be the great circle containing $[\bk,{\bf z}_+^*]$, and let $\varrho$ denote the reflection of $\mathcal S_2$ across $\G$. Since $D_{\delta_+^*}$ is convex and $[{\bf k},{\bf z}_+^*]\subset \partial D_{\delta_+^*}$, the region $D_{\delta_+^*}$ lies in one of the two closed hemispheres bounded by $\G$. Moreover, $\de_+^*\cap \G=\{{\bf k},{\bf z}_+^*\}$: if $\de_+^*$ met $\G$ at an interior point $p$, then $\de_+^*$ would be tangent to $\G$ at $p$ (it lies on one side of $\G$), and $\G$ would be the tangent great circle of $\de_+^*$ at $p$ containing the two further points ${\bf k},{\bf z}_+^*$ of $\de_+^*$, contradicting item~1 of Lemma~\ref{Embeddedness2}. Therefore
\[
\widetilde{D}_{\delta_+^*}:=D_{\delta_+^*}\cup \varrho(D_{\delta_+^*})
\]
is a topological disk in $\mathcal S_2$ with ${\rm Area}(\widetilde{D}_{\delta_+^*})=2\,{\rm Area}(D_{\delta_+^*})$, whose boundary $\de_+^*\cup\varrho(\de_+^*)$ has length $2l$.
The isoperimetric inequality in $\mathcal S_2$~\cite[(4.23)]{os5}, applied to $\widetilde{D}_{\delta_+^*}$ with $A={\rm Area}(D_{\delta_+^*})$, gives $4l^2\geq 2A(4\pi-2A)$.
If $\Theta=0$, then $A=\omega$ by~\eqref{AreaThetaEq}, hence $l^2\geq\omega(2\pi-\omega)$.
As $l<\pi/2$, we get $\omega^2-2\pi\omega+\pi^2/4>0$, whose smaller root is $\overline{\omega}$; since $\omega<\pi/2<\pi(1+\sqrt3/2)$, this forces $\omega<\overline{\omega}$. This proves~\eqref{ThetaPosBound}.
\end{proof}

\subsubsection{Every zero of $\Theta$ is a solution of the closing problem}
\label{secEmbeddedClosing}

\begin{theorem}
\label{thmEmbeddedClosing}
Let $\tau \in (0,\pi/2)$ with $\Theta (\tau)=0$. Then $\Xi (\tau)$ is a solution of the closing problem (Definition~\ref{defclosing}). More precisely, write $(l,\omega)=\Xi (\tau)$ and let $\mathcal{F}^*$ be the half of $\Sigma^*_{l,\omega}$ bounded by $\g^*$, $\de_+^*$, $\be_+^*$ and $\a_+^*$. Then:
\begin{enumerate}[1.]
\item \label{thmEmbeddedClosing-1}
${\bf x}^*={\bf v}_+$ and
\begin{equation}\label{verticescierre}
{\bf z}_+^*=\cos a\, \bk +\sin a\, \bj ,\qquad \by_+^*=y_i\, \bi +y_j\, \bj ,\qquad N^*(\by_+^*)=-y_j\, \bi +y_i\, \bj ,
\end{equation}
where $a\in (0,\pi/2)$ is the number in~\eqref{z*} and $y_i,y_j>0$.

\item \label{thmEmbeddedClosing-3}
The union $\Sigma^*$ of the sixteen images of $\mathcal{F}^*$ under the group $D_{4h}$ of Section~\ref{sec2.1} is a closed embedded minimal surface of genus two with $\Sigma^*\cap \overline{\B_1^+}\cap \overline{\B_2^+}\cap \overline{\B_3^+}\cap \overline{\B_4^+}=\mathcal{F}^*$. Its unit normal that extends $N^*$ takes the value $-\bj$ at $\bk$, and~\eqref{eq:14} holds. Hence $\Sigma^*$ is the closed surface of Definition~\ref{defclosing}, $\mathcal{F}^*$ is the disk of item~\ref{lem3.2-4} of Proposition~\ref{lem3.2} for $\Sigma^*$, and the arcs $\delta^*$, $\beta^*$, $\alpha^*$ of its item~\ref{lem3.2-5} are $\de_+^*$, $\be_+^*$, $\a_+^*$.
\end{enumerate}
\end{theorem}
\begin{proof}
By (\ref{list:conjugate-boundary-2}), the great circle arc $\g^*$ divides $\Sigma^*_{l,\omega}$ into $\mathcal F^*$ and $\mathcal R^*_+(\mathcal F^*)$, with
\[
\partial\mathcal F^*=\de_+^*\cup\be_+^*\cup\a_+^*\cup\g^*\qquad\text{and}\qquad \partial\mathcal R^*_+(\mathcal F^*)=\de_-^*\cup\be_-^*\cup\a_-^*\cup\g^*,
\]
where $\a_-^*:=\mathcal R^*_+(\a_+^*)$, so that $\a^*=\a_+^*\cup\a_-^*$. We write $(x_1,x_2,x_3,x_4)$ for the coordinates of a point of $\esf^3$ in the basis $\{\bee,\bi,\bj,\bk\}$, and consider the solid tetrahedron

\[
T=\{(x_1,x_2,x_3,x_4)\in\esf^3\mid x_1,x_2,x_3,x_4\geq 0\}.
\]
Until embeddedness has been established, we regard
$\Sigma^*_{l,\omega}$ and $\mathcal F^*$ as immersed
parametric disks.

{\it Step 1: $\partial\mathcal F^*\subset\partial T$.
More precisely, the relative interiors of $\de_+^*,\be_+^*,\a_+^*,\g^*$ lie in the relative interiors of the faces of $T$ contained in $\mathcal S_2,\mathcal S_1,\mathcal S_4,\mathcal S_3$, respectively.}

As ${\rm Length}(\g^*)=L(\Xi(\tau))=\pi/2$ by
Proposition~\ref{propXi}, (\ref{list:conjugate-boundary-1})
gives that $\g^*=[\bk,{\bf x}^*]$ and ${\bf x}^*={\bf v}_+$.
In particular, $\g^*\subset\mathcal S_3\cap T$.

Parameterize $\de_+^*$ by arc length $\de_+^*\colon[0,l]\to\mathcal S_2$ with $\de_+^*(0)=\bk$. By Lemma~\ref{AreaTheta},
$\de_+^*\cup[\bk,{\bf z}_+^*]$ bounds a convex disk
$D_{\delta_+^*}$ in $\mathcal S_2$, with outer normal $N^*$
along $\de_+^*$.
 By~\eqref{deltapos}, $\de_+^*$ lies in $\{x_4>0\}\cap\{x_3\geq 0\}$. Moreover, $\Theta(\tau)=0$, so from~\eqref{z*} and~\eqref{Nz*1} we have
\begin{equation}\label{enz}
{\bf z}_+^*=\cos a\,\bk+\sin a\,\bj,\qquad N^*({\bf z}_+^*)=-\sin a\,\bk+\cos a\,\bj,
\end{equation}
for some $a\in(0,\pi/2)$. 
Since $(\de_+^*)'(0)=\bee$ by (\ref{M3}), and
$[\bk,{\bf z}_+^*]$ lies in the great circle
$\{x_1=0\}$ of $\mathcal S_2$, convexity of $D_{\delta_+^*}$ and item~1
of Lemma~\ref{Embeddedness2} give $x_1\circ\de_+^*>0$ in $(0,l)$.
Together with~\eqref{deltapos}, this proves the desired
assertion for $\de_+^*$.

By Lemma~\ref{l63}, $\be_+^*\subset\mathcal S_1$ and $\a_+^*\subset\mathcal S_4$. Let $\be_+^*\colon[0,\overline r]\to\mathcal S_1$ be the arc-length parameterization of $\be_+^*$ with $\be_+^*(0)={\bf z}_+^*$. The inward conormal of $\mathcal F^*$
along $\de_+^*$ is constantly $\bi$, as can be seen	at $\bk$. Hence $(\be_+^*)'(0)=\bi$. 
The reflective symmetry curves $\de_+^*$ and $\be_+^*$ are lines of curvature of $\Sigma^*_{l,\omega}$ passing through ${\bf z}_+^*$, which is not umbilic (item~\ref{3.30-4} of Theorem~\ref{thm3.30}; conjugate immersions have the same umbilic points). By minimality of $\Sigma^*_{l,\omega}$, the geodesic curvatures of $\de_+^*$ and $\be_+^*$ with respect to $N^*$ have opposite signs at ${\bf z}_+^*$. As there are no umbilic points along $\be_+^*$, the geodesic curvature of $\be_+^*$ with respect to $N^*$ is positive.

By~\eqref{lengthsconj}, both $\be_+^*$ and $N^*\circ\be_+^*$ have length smaller than $\pi/2$; hence Lemma~\ref{Embeddedness2} applies. By item~3 of this lemma,
$a_\beta:=\meta{\be_+^*}{{\bf z}_+^*}>0$, and the quotients
\[
B_\beta:=\frac{\meta{\be_+^*}{\bi}}{a_\beta},
\qquad
C_\beta:=\frac{\meta{\be_+^*}{N^*({\bf z}_+^*)}}{a_\beta}
\]
are strictly increasing, with $B_\beta(0)=C_\beta(0)=0$ (the sign of $C_\beta$ follows from item~1	of the same lemma).	By~\eqref{enz}, we have
\[
\be_+^*=a_\beta\big(
B_\beta\bi+(\sin a+C_\beta\cos a)\bj
+(\cos a-C_\beta\sin a)\bk\big).
\]
Since $\by_+^*=\be_+^*(\overline r)\in\mathcal S_4$, we obtain $C_\beta(\overline r)=\cot a$. Consequently, $x_2,x_3,x_4>0$ in the interior of $\be_+^*$, and
\begin{equation}\label{eny}
\by_+^*=\cos\varphi\,\bi+\sin\varphi\,\bj,
\qquad \varphi\in(0,\pi/2).
\end{equation}
As $N^*(\by_+^*)$ is tangent to both $\mathcal S_1$
and $\mathcal S_4$, and
$\meta{N^*(\by_+^*)}{N^*({\bf z}_+^*)}>0$
because ${\rm Length}(N^*\circ\be_+^*)<\pi/2$,
we have
\begin{equation}\label{Neny}
N^*(\by_+^*)=-\sin\varphi\,\bi+\cos\varphi\,\bj.
\end{equation}
This proves item~\ref{thmEmbeddedClosing-1}, with $y_i=\cos\varphi$ and $y_j=\sin\varphi$, as well as the desired assertion for $\be_+^*$.

Let $\a_+^*\colon[0,\overline s]\to\mathcal S_4$ be the arc-length parameterization of $\a_+^*$ with $\a_+^*(0)=\by_+^*$.
Reasoning as at ${\bf z}_+^*$, we deduce that the geodesic curvature of $\a_+^*$ with respect to $N^*$ is negative in $(0,\overline s)$, and that $(\a_+^*)'(0)=\pm\bee$.
By~\eqref{lengthsconj}, both $\a_+^*$ and $N^*\circ\a_+^*$ have length smaller than $\pi/2$. By item~3 of Lemma~\ref{Embeddedness2}, we can write
\[
\a_+^*=a_\alpha\big(
\pm B_\alpha\bee
+(\cos\varphi-C_\alpha\sin\varphi)\bi
+(\sin\varphi+C_\alpha\cos\varphi)\bj\big),
\]
where $B_\alpha(0)=C_\alpha(0)=0$, $B_\alpha'>0$ and $C_\alpha'<0$ in $(0,\overline s)$ (see the proof of item~3 of Lemma~\ref{Embeddedness2}), and $a_\alpha=(1+B_\alpha^2+C_\alpha^2)^{-1/2}$. 
Since $\a_+^*(\overline s)={\bf x}^*={\bf v}_+$, the sign in front of $B_\alpha$ is positive and $C_\alpha(\overline s)=-\tan\varphi$. 	Consequently, $x_1,x_2,x_3>0$ in the interior of $\a_+^*$, which completes Step~1.
	
We will also need the following consequence of the above expression for $\a_+^*$:	since $a_\alpha'<0$ and $C_\alpha'<0$	in $(0,\overline s)$, we have
\begin{equation}\label{alphaHeightMonotone}
(x_3\circ\a_+^*)'
=\big(a_\alpha(\sin\varphi+
C_\alpha\cos\varphi)\big)'<0
\qquad\mbox{in }(0,\overline s).
\end{equation}

{\it Step 2: The interior of $\mathcal F^*$ lies in
	the interior of $T$.}

Conjugation preserves the metric and $|A|^2$ (Section~\ref{secConjugation}), so item~(8.A) of Theorem~\ref{thm3.30} gives that the first Dirichlet eigenvalue of $-\mathcal J$ on $\Sigma^*_{l,\omega}$ is positive.
By domain monotonicity, the same holds on $\mathcal F^*$, and therefore also for
$-(\Delta+2)=-\mathcal J+|A|^2$ on $\mathcal F^*$. Each coordinate function $x_i$ satisfies $(\Delta+2)x_i=0$ on $\mathcal F^*$, is non-negative on $\partial\mathcal F^*$ by Step~1, and is not identically zero there. Thus item~\ref{lem5.2.2} of Lemma~\ref{lem:spectralMP} (with $q=2$) gives that $x_1,x_2,x_3,x_4>0$ in the interior of
$\mathcal F^*$, as desired.

{\it Step 3: $\Sigma^*_{l,\omega}$ is a rotational graph about $\Upsilon:=\G_{\bj,\bk}$.} 

Consider the Killing field $\mathbf K_{\bj,\bk}({\bf p})=-{\bf p}\wedge\bj\wedge\bk=x_2\bee-x_1\bi$ of~\eqref{Krot1}, and its associated Jacobi function
$u=\meta{\mathbf K_{\bj,\bk}}{N^*}$ on $\Sigma^*_{l,\omega}$.

Clearly, $u$ vanishes along $\de_+^*$ and $\be_+^*$, since $\mathbf K_{\bj,\bk}$ is orthogonal to $\mathcal S_2$ and $\mathcal S_1$ along these arcs, respectively. Write $\a_+^*(t)=x_1(t)\,\bee+x_2(t)\,\bi+x_3(t)\,\bj$. Using the cross product in
$\operatorname{Span}\{\bee,\bi,\bj\}$, we obtain $u\circ\a_+^*=\pm(x_3\circ\a_+^*)'$,
with a constant choice of sign. Hence, by~\eqref{alphaHeightMonotone}, $u$ has constant
nonzero sign in the interior of $\a_+^*$.
%
%
%

Since $\mathcal R^*_+(x_1,x_2,x_3,x_4)=(x_2,x_1,-x_3,x_4)$  fixes $\g^*$ pointwise and is $-1$ on its normal planes, we have
\[
N^*\circ\mathcal R^*_+=-\mathcal R^*_+(N^*),
\qquad
\mathbf K_{\bj,\bk}\circ\mathcal R^*_+
=-\mathcal R^*_+(\mathbf K_{\bj,\bk}).
\]
Thus $u\circ\mathcal R^*_+=u$, and as a consequence of the previous discussion, $u$ does not change sign on $\partial\Sigma^*_{l,\omega}$ and does not vanish identically there.
By Step~2 and item~\ref{lem5.2.2} of Lemma~\ref{lem:spectralMP} (with $q=|A|^2+2$), 	applied to $u$ or to $-u$, we have that $u$ is nowhere vanishing in the interior of $\Sigma^*_{l,\omega}$.


Consider the projection $\operatorname{pr}\colon\esf^3\to\R^2$ given by 	$\operatorname{pr}({\bf p})=(x_3,x_4)$. Its fibers are the orbits of the rotations about
$\Upsilon$, and away from $\Upsilon$ the kernel of its differential is spanned by $\mathbf K_{\bj,\bk}$. Since $u\neq 0$ in the interior of $\Sigma^*_{l,\omega}$ and $\mathbf K_{\bj,\bk}$ vanishes on $\Upsilon$, Int$(\Sigma^*_{l,\omega})$ does not meet $\Upsilon$. Moreover, the restriction of $\operatorname{pr}$ to this interior is a local diffeomorphism.

We next show that $\operatorname{pr}$ is injective on $\partial\Sigma^*_{l,\omega}$.
By Step~1 and the expression for $\mathcal R^*_+$, the projections of $\de_+^*\cup\be_+^*\cup\a_+^*$ and $\de_-^*\cup\be_-^*\cup\a_-^*$ meet only at
their common endpoints $\operatorname{pr}(\bk)=(0,1)$ and $\operatorname{pr}({\bf x}^*)=(0,0)$. Hence it suffices to prove injectivity on $\de_+^*\cup\be_+^*\cup\a_+^*$.

The restrictions of $\operatorname{pr}$ to $\de_+^*$ and to $\be_+^*$ are injective, since these arcs are embedded and contained in $\mathcal S_2\cap T$ and $\mathcal S_1\cap T$, respectively. Moreover, by item~1 of Lemma~\ref{Embeddedness2},
$\cos a\,x_3-\sin a\,x_4=\meta{\cdot}{N^*({\bf z}_+^*)}$ is negative along $\de_+^*\setminus\{{\bf z}_+^*\}$ and positive along $\be_+^*\setminus\{{\bf z}_+^*\}$.
Thus the projections of these two arcs meet only at $\operatorname{pr}({\bf z}_+^*)$.
Finally, by~\eqref{alphaHeightMonotone},
$\operatorname{pr}$ is injective on $\a_+^*$,
and since $\a_+^*\subset\mathcal S_4$, its projection
meets that of $\de_+^*\cup\be_+^*$ only at
$\operatorname{pr}(\by_+^*)$.

Therefore, $\operatorname{pr}$ maps $\partial\Sigma^*_{l,\omega}$ homeomorphically
onto a Jordan curve of $\R^2$. Since it is a local diffeomorphism in the interior,
Lemma~27 in~\cite{CasasRamirezRos2011} implies that $\operatorname{pr}$ is injective on
$\Sigma^*_{l,\omega}$. In particular, $\Sigma^*_{l,\omega}$ is an embedded
rotational graph, which completes Step~3.

{\it Step 4: The closed surface.}

As discussed in Section~\ref{sec2.1},
$\{\mathcal R^*_+,\mathcal R_2,\mathcal R_4\}$
generates the group $D_{4h}$, whose sixteen elements
are the maps
\[
(x_1,x_2,x_3,x_4)\mapsto
(\pm x_1,\pm x_2,x_3,\pm x_4)
\quad\mbox{and}\quad
(x_1,x_2,x_3,x_4)\mapsto
(\pm x_2,\pm x_1,-x_3,\pm x_4).
\]
This group acts simply transitively on the sixteen
open tetrahedra determined by
$\mathcal S_1,\mathcal S_2,\mathcal S_3,\mathcal S_4$.
By Steps~1--3, $\mathcal F^*$ is embedded and its
interior lies in the interior of $T$.
Moreover,
$\mathcal F^*\cap\mathcal S_3=\g^*
\subset\{x_1=x_2\}$,
so the above expression for the elements of $D_{4h}$
shows that the sixteen images of $\mathcal F^*$ by the elements in $D_{4h}$ have
disjoint interiors and meet only along their prescribed edges and vertices.

Schwarz reflection across the edges, and item~\ref{3.30-1} of Theorem~\ref{thm3.30} at
the vertices (conjugation carries the fourfold extension of $\Sigma_{l,\omega}$ to that of
$\Sigma^*_{l,\omega}$), show that their union $\Sigma^*$ is a smooth closed embedded minimal surface with $\Sigma^*\cap T=\mathcal F^*$.
Eight sectors of angle $\pi/4$ meet at each of $\pm\bk$, and four right-angle sectors meet at each of the images of ${\bf z}_+^*,\by_+^*,{\bf x}^*$.
The resulting tessellation of $\Sigma^*$ has $16$ faces, $32$ edges and $2+4+4+4=14$ vertices.
Hence $\chi(\Sigma^*)=14-32+16=-2$. Moreover, $\Sigma^*$ is connected, because $\mathcal R_2,\mathcal R_4,\mathcal R^*_+$ generate $D_{4h}$ and fix pointwise the edges $\de_+^*,\a_+^*,\g^*$ of $\mathcal F^*$, respectively. Since $\Sigma^*$ is closed and embedded in $\esf^3$,
it is orientable and has genus two.

The unit normal of $\Sigma^*$ that extends $N^*$ equals $-\bj$ at $\bk$ by
(\ref{list:conjugate-normalization-1}). Near $\bk$, the curve $\Sigma^*\cap\mathcal S_2$
is $\de_+^*\cup\mathcal R_1(\de_+^*)$, which lies in $\B_3^+\cup\{\bk\}$ by~\eqref{deltapos}, and $\Sigma^*\cap\mathcal S_1$ is its image by $\mathcal R^*_+$, which interchanges $\B_3^+$ and $\B_3^-$. This proves~\eqref{eq:14}.
Hence $\Sigma^*$ is the surface required by Definition~\ref{defclosing}.
\end{proof}

\subsubsection{The rotation of the normal along $\a_+$ at a zero of $\Theta$}
\label{secNx}

\begin{lemma}\label{normalcierre}
Let $\tau \in (0,\pi/2)$ with $\Theta (\tau)=0$, and write $(l,\omega)=\Xi (\tau)$. Then:
\begin{enumerate}[1.]
\item \label{normalcierre-3}
We have $\overline{r}<\pi/4$ and 
\begin{equation}\label{cotaH}
l\, \tan l\, \tan \omega >\pi -\omega .
\end{equation}
\item \label{normalcierre-1} $\tan \theta_{\a_+}>\cos \overline{r}$.
\end{enumerate}
\end{lemma}
\begin{proof}
By Theorem~\ref{thmEmbeddedClosing}, $\de_+^*$, $\be_+^*$ and $\a_+^*$ are the arcs $\delta^*$, $\beta^*$ and $\alpha^*$ of the fundamental disk of a closed embedded surface. Thus Lemmas~\ref{EstimatesN} and~\ref{reduceT-} apply.

{\it Item~\ref{normalcierre-3}.} As $(l,\omega)\in \mathfrak{T}^+$ by Proposition~\ref{propXi}, we have $\sin l>\cos \omega$, hence $\overline{r}<\pi/4$ by~\eqref{valores}. Thus, \eqref{isobeta} in Lemma~\ref{reduceT-} gives $\theta_{\be_+}^2>\frac{3}{16}\pi^2$. 
Since $\theta_{\be_+}>\frac{\sqrt3}{4}\pi$, we have $\cot \theta_{\be_+}<\frac12$, and~\eqref{valores} gives $\cos l=\sin \omega \, \cot \theta_{\be_+}<\frac12 \sin \omega <\sin (\omega/2)$; hence $l>\pi/2-\omega/2$. Finally, $\tan l>\cot\frac{\omega}{2}$ and $\cot\frac{\omega}{2}\tan\omega
=\frac{2}{1-\tan^2(\omega/2)}>2$, hence $l\tan l\tan\omega>2l>\pi-\omega$, which is \eqref{cotaH}.

{\it Item~\ref{normalcierre-1}.} By~\eqref{lengthsconj} and~\eqref{normalalphafund}, we have $\theta_{\a_+}>\arctan(\cos\overline r)$. Since $\theta_{\a_+}\in(0,\pi/2)$, this is the required inequality.
\end{proof}

\begin{theorem}
\label{thmdL}
Let $\tau \in (0,\pi/2)$ with $\Theta (\tau)=0$. Then, at $(l,\omega)=\Xi (\tau)$, the boundary term of~\eqref{primeravar} for $*=l$ is positive,
\begin{equation}\label{blpos}
\meta{\partial_l{\bf x}}{\g '(L)}>0,
\end{equation}
and consequently $\partial L/\partial l>0$.
\end{theorem}
\begin{proof}
By Lemma~\ref{varL}, $\frac{\partial L}{\partial l}=\meta{\partial_l{\bf x}}{\g '(L)}+I_l$ with $I_l>0$, so it suffices to prove~\eqref{blpos}. By~\eqref{bordeterm}, \eqref{uy} and~\eqref{drbar},
\[
\cos \overline{s}\; \meta{\partial_l{\bf x}}{\g '(L)}
=\cos \overline{r}\, \cos \theta_{\a_+}\Bigl( \sin \theta_{\be_+}\tan \theta_{\a_+}-\frac{\sin \overline{r}}{\tan l}\Bigr) .
\]
Since $\cos\overline{s}>0$, $\cos \overline{r}>0$ and $\cos\theta_{\alpha_+}>0$, \eqref{blpos} reduces to proving that the last bracket is positive.
As $(l,\omega)\in\mathfrak T^+$ and $\omega<\overline\omega<\pi/6$ by~\eqref{ThetaPosBound}, \eqref{valores} gives $\sin\theta_{\be_+}>1/\sqrt2>\tan\omega>\tan\overline r\,\cot l$. Together with item~\ref{normalcierre-1} of Lemma~\ref{normalcierre}, this makes the bracket positive.
\end{proof}

\subsection{The derivatives of the area}
\label{secdotA}

Write $\mathcal{A}(l,\omega):={\rm Area}(\Sigma_{l,\omega})$; since conjugation is an intrinsic isometry, $\mathcal{A}(l,\omega)$ is also the area of $\Sigma^*_{l,\omega}$. Since $\Sigma_{l,\omega}$ is minimal, the first variation of its area has only the boundary term:
\begin{equation}\label{varea}
\frac{\partial \mathcal{A}}{\partial *}=\int_{\partial \Sigma_{l,\omega}}\meta{V_*}{\nu}\, ds ,\qquad *\in \{ l,\omega \},
\end{equation}
where $\nu$ is the outward unit conormal of $\Sigma_{l,\omega}$ along its boundary.

\begin{theorem}[Partial derivatives of $\mathcal{A}$]
\label{thmAdot}
Let $(l,\omega)\in \mathfrak{C}_1$. Then
\begin{equation}\label{C1eq}
\begin{array}{rcl}
\dfrac{\partial \mathcal{A}}{\partial l}&=&2\displaystyle\int_0^{\overline{r}}\cos r\, \cos \rho_{\be_+}(r)\, dr
\\[12pt]
&&+\dfrac{2}{\cos \overline{s}}\displaystyle\int_0^{\overline{s}}\cos (\overline{s}-s)\Bigl( u_l(\by_+)\, \sin \rho_{\a_+}(s)+\dfrac{\partial \overline{r}}{\partial l}\, \cos \rho_{\a_+}(s)\Bigr) ds,
\end{array}
\end{equation}
\begin{equation}\label{C0eq}
\begin{array}{rcl}
\dfrac{\partial \mathcal{A}}{\partial \omega}&=&-2\displaystyle\int_0^{\overline{r}}\sin r\, \sin \rho_{\be_+}(r)\, dr
\\[12pt]
&&+\dfrac{2}{\cos \overline{s}}\displaystyle\int_0^{\overline{s}}\cos (\overline{s}-s)\Bigl( u_{\omega}(\by_+)\, \sin \rho_{\a_+}(s)+\dfrac{\partial \overline{r}}{\partial \omega}\, \cos \rho_{\a_+}(s)\Bigr) ds,
\end{array}
\end{equation}

Moreover, $\partial\mathcal A/\partial l>0$ on $\mathfrak C_1$.
\end{theorem}
\begin{proof}
Using~\eqref{varea} and by $\mathcal{R}_2$-symmetry, it suffices to integrate over $\de_+\cup \be_+\cup \a_+$ and to double. 
By item~\ref{lemcontorno-1} of Lemma~\ref{lemcontorno}, $\de_+$ contributes nothing. Substituting \eqref{Vbeta} and \eqref{nubeta} along $\be_+$, and \eqref{Valpha}, \eqref{dxbase} and \eqref{nualpha} along $\a_+$, we get \eqref{C1eq} and \eqref{C0eq}.

To prove that $\partial\mathcal A/\partial l>0$, note that by item~\ref{3.30-7} of Theorem~\ref{thm3.30}, the first summand of~\eqref{C1eq} is strictly larger than $2\cos\theta_{\be_+}\sin\overline r$.
On the other hand, since $u_l(\by_+)>0$ and $\partial_l\overline r<0$ by~\eqref{uy} and~\eqref{drbar}, item~\ref{3.30-8} of the same theorem gives
\[
u_l(\by_+)\sin\rho_{\a_+}(s)
+\frac{\partial\overline r}{\partial l}
\cos\rho_{\a_+}(s)
>\frac{\partial\overline r}{\partial l}
\qquad (0<s\leq\overline s).
\]
Thus~\eqref{C1eq} yields
\[
\frac{\partial\mathcal A}{\partial l}
>2\cos\theta_{\be_+}\sin\overline r
+2\tan\overline s\,
\frac{\partial\overline r}{\partial l}=0,
\]
where the last equality follows from~\eqref{valores} and~\eqref{drbar}, since
$\cos\theta_{\be_+}\sin\overline r=(\cos l\cos\omega)/E=-\tan\overline s\,
\frac{\partial\overline r}{\partial l}$, where $E=E(l,\omega)$ is given by~\eqref{23b}.
%
\end{proof}

\subsubsection{The area along $L^{-1}(\pi/2)$}
For a smooth function $f=f(l,\omega)$, write $f_{\tau}(\omega):= f(l_{\tau}(\omega),\omega)$ and $\dot f:=d(f\circ\Xi)/d\tau$, where $\Xi=\Xi(\tau)$ is the analytic map of Proposition~\ref{propXi}. Since $\partial\tau/\partial l>0$ (item~\ref{lemtau-1} of Lemma~\ref{lemtau}), we have $\partial l_\tau/\partial\tau=(\partial\tau/\partial l)^{-1}>0$.
In the coordinates $(\tau,\omega)$, the chain rule gives
\begin{equation}\label{eq163}
f_{\tau}'(\omega)=l_{\tau}'(\omega)f_l+f_\omega, 
\qquad
\dot f=\frac{\partial l_\tau}{\partial\tau}f_l
+\dot\omega f_{\tau}'(\omega).
\end{equation}
Applying the second equality in~\eqref{eq163} to $f=L$ and using $\dot L=0$ and $L_{\tau}'(\omega)<0$ (by Lemma~\ref{lemLtau}), we have $\dot\omega=-\frac{L_l}{L_{\tau}'(\omega)} \frac{\partial l_\tau}{\partial\tau}$, and the second equality in~\eqref{eq163} with $f=\mathcal{A}$ gives
\begin{equation}\label{Adot}
\frac{|L_{\tau}'(\omega)|}{\partial l_\tau/\partial\tau}\,\dot{\mathcal A}
=
L_l\, \mathcal{A}_{\tau}'(\omega)-L_{\tau}'(\omega)\,\mathcal A_l
=
L_l\, \mathcal{A}_{\omega}-L_{\omega}\,\mathcal A_l.
\end{equation}
Note that the coefficient on the left is positive.

\begin{theorem}
\label{thmThetaA}
For every $\tau \in (0,\pi/2)$,
\begin{equation}
\label{AdotTheta}
\dot{\mathcal{A}}=-\dot{\Theta}\; \Phi ,
\qquad
\Phi :=2\int_{\be_+^*}\meta{p}{{\bf w}_{\Theta}}\, dr ,
\end{equation}
where $p$ denotes the position vector, $r$ is the arc length of $\be_+^*$, and ${\bf w}_{\Theta}$ is the vector \eqref{wT}. If $\Theta (\tau)=0$, then $\Phi >0$; so there $\dot{\Theta}$ and $\dot{\mathcal{A}}$ vanish simultaneously or have opposite signs.
\end{theorem}
\begin{proof}
By the discussion following Proposition~\ref{propXi},
locally in $\tau$ the conjugate disks $\Sigma^*_{\tau}$ are the images of immersions of a fixed disk that depend analytically on $\tau$ up to the vertices. Let $V^*$ be the variational field of this family and $\nu^*$ the outward unit conormal of $\Sigma^*_{\tau}$ along its boundary. As $\mathcal{A}={\rm Area}(\Sigma^*_{\tau})$ and $\Sigma^*_{\tau}$ is minimal,
\[
\dot{\mathcal{A}}=\int_{\partial \Sigma^*_{\tau}}\meta{V^*}{\nu^*}\, ds ,
\qquad
\partial \Sigma^*_{\tau}=\de_+^*\cup \be_+^*\cup \a^*\cup \be_-^*\cup \de_-^*
\]
by \eqref{polygon}; the interior of the geodesic $\g^*$ lies in the interior of $\Sigma^*_{\tau}$.

Along an arc in a mirror $\esf^3\cap{\bf n}^{\perp}$, (\ref{list:conjugate-boundary-3}) gives
$\nu^*=\pm{\bf n}$ and differentiating the mirror equation gives
$\meta{V^*}{{\bf n}}=-\meta{p}{\dot{\bf n}}$.
By (\ref{M2}), (\ref{list:conjugate-boundary-2}) and Lemma~\ref{l63}, the mirrors containing
$\de_+^*,\de_-^*,\a^*$ are fixed, so these arcs contribute zero.
It remains to compute the contribution of $\be_+^*$; the fixed
half-turn about $\g^*$ gives the same contribution on $\be_-^*$.

By \eqref{18}, $\be_+^*\subset \esf^3\cap {\bf v}_{\Theta}^{\perp}$, and $d{\bf v}_\Theta/d\tau=-\dot\Theta\,{\bf w}_\Theta$ by \eqref{vtheta} and \eqref{wT}. Hence $\meta{V^*}{{\bf v}_{\Theta}}=\dot{\Theta}\, \meta{p}{{\bf w}_{\Theta}}$ along $\be_+^*$. At ${\bf z}_+^*$ the outward conormal along $\be_+^*$ is $(\de_+^*)'(l)$, since the interior angle is $\pi/2$. In ${\bf i}^{\perp}$, oriented by $\{\bee,\bj,\bk\}$, we have $(\de_+^*)'=\de_+^*\times N^*$, the sign being fixed at $\bk$ by {\rm (\ref{M3})} and $N^*(\bk)=-\bj$. By~\eqref{z*}, \eqref{Nz*1} and~\eqref{wT}, $(\de_+^*)'(l)=\bk\times{\bf w}_\Theta=-{\bf v}_\Theta$. Thus $\nu^*=-{\bf v}_\Theta$ along $\be_+^*$ and $\meta{V^*}{\nu^*}=-\dot\Theta\,\meta{p}{{\bf w}_\Theta}$ there. 
This proves \eqref{AdotTheta}.

If $\Theta (\tau)=0$, then ${\bf w}_\Theta=\bj$. Item~\ref{thmEmbeddedClosing-3} of Theorem~\ref{thmEmbeddedClosing} places $\be_+^*\subset \partial \mathcal{F}^*$ in $\overline{\B_3^+}$, and \eqref{z*} gives $\meta{{\bf z}_+^*}{\bj}>0$. Hence $\Phi>0$.
\end{proof}

\section{Uniqueness of $\xi_{2,1}$: the proof of Theorem~\ref{mainthm}}\label{secuniq}

Let $\Sigma^*\subset \esf^3$ be a closed embedded $D_{4h}$-symmetric
minimal surface of genus two, normalized as in Section~\ref{SectAnti}, and let $\mathcal F^*$ be its fundamental
disk (item~\ref{lem3.2-4} of Proposition~\ref{lem3.2}). By
Proposition~\ref{candidatePlateauIdentification}, the doubled disk $\mathcal F^*\cup \mathcal R^*_+(\mathcal F^*)$ is the conjugate surface $\Sigma^*_{l,\omega}$, normalized by {\rm (\ref{list:conjugate-normalization-1})--(\ref{M3})} and {\rm (\ref{list:conjugate-boundary-1})}, of a
parameter $(l,\omega )$ of the length level $L_+^{-1}(\pi/2)$, and the arc $\be^*$ of $\partial \mathcal F^*$ is its arc $\be_+^*$. By Proposition~\ref{propXi}, $(l,\omega )=\Xi (\tau )$ with $\tau=\tau(l,\omega)$. As $\be^*\subset \mathcal S_1$ (item~\ref{lem3.2-5} of Proposition~\ref{lem3.2}), \eqref{18} and \eqref{vtheta} give $\Theta (\tau )=0$. The Lawson surface $\xi_{2,1}$, viewed as a $D_{4h}$-invariant surface
as in Section~\ref{SectLawsonD} and normalized in the same way, is one of these surfaces by~\cite[Proposition~6.1]{la3}.

As $\Theta$ is analytic (Lemma~\ref{l63}), it suffices to show that $\dot{\Theta}>0$ at every zero of $\Theta$. Let $\Theta (\tau_0)=0$ and $(l,\omega)=\Xi (\tau_0)\in \mathfrak T^+$; all derivatives below are evaluated there. By Theorem~\ref{thmThetaA}, $\Phi >0$, so $\dot{\Theta}(\tau_0)>0$ if and only if $\dot{\mathcal{A}}(\tau_0)<0$, and by \eqref{Adot} this means
\begin{equation}\label{Dneg}
\frac{\partial L}{\partial l}\, \frac{\partial \mathcal{A}}{\partial \omega}-\frac{\partial \mathcal{A}}{\partial l}\, \frac{\partial L}{\partial \omega}<0 .
\end{equation}
For $*\in \{ l,\omega \}$ write $b_*:=\meta{\partial_*{\bf x}}{\g '(L)}$; $b_l>0$ by \eqref{blpos}. Put $q:=b_{\omega}/b_l$ and write $f_Q:=f_{\omega}-q\, f_l$ throughout. We have chosen $q$ so that the midpoint $\bx$ moves parallel to $N(\bx)$; the endpoint term in the first variation of $L$ then vanishes. Then $b_Q=0$, so $L_Q=I_Q=\int_0^L\kappa \, u_Q\, ds$ by \eqref{primeravar}, and the left-hand side of \eqref{Dneg} is $\frac{\partial L}{\partial l}\, \mathcal{A}_Q-\frac{\partial \mathcal{A}}{\partial l}\, I_Q$. As $\partial L/\partial l>0$ and $\partial \mathcal{A}/\partial l>0$ (Theorems~\ref{thmdL} and~\ref{thmAdot}), it suffices to show
\begin{equation}\label{IQAQ}
I_Q>0\qquad \mbox{and}\qquad \mathcal{A}_Q<0 .
\end{equation}

Put $m:=\cot l\, \cot \omega \in (0,1)$ (item~\ref{rem4.5(3)} of Remark~\ref{rem4.8}). By \eqref{uy}, \eqref{valores} and \eqref{drbar}, $u_{\omega}(\by_+)=m\, u_l(\by_+)$ and $\partial_{\omega}\overline{r}=\partial_l\overline{r}/m$. So \eqref{bordeterm} gives $\cos \overline{s}\, (b_{\omega}-m\, b_l)=(1/m-m)\, \partial_l\overline{r}\, \cos \theta_{\a_+}<0$, that is, $q<m$, and $u_Q(\by_+)=(m-q)\, u_l(\by_+)>0$.
By \eqref{bordeterm}, $\partial_Q\overline{r}=-u_Q(\by_+)\tan\theta_{\a_+}<0$. By Proposition~\ref{datoDirichlet} and \eqref{datoalpha}, $u_Q=0$ on $\de_\pm$ and $u_Q>0$ on $\a$, while \eqref{datoBeta} gives
\[
u_Q(\be_+(r))=\cos r\,\cos\rho_{\be_+}\,\bigl(\tan r-q\tan\rho_{\be_+}\bigr).
\]
By \eqref{cotaH} and Lemma~\ref{lemBarrierUp}, $m\tan \rho_{\be_+}\leq\tan r$ on the interior of $\be_+$; as $q<m$ and $\tan \rho_{\be_+}>0$ there, $u_Q>0$ there. So $u_Q\geq 0$ on $\partial \Sigma_{l,\omega}$ by $\mathcal{R}_2$-symmetry. As $u_Q$ is a Jacobi function, continuous up to the boundary (see after \eqref{defu}), and  positive on $\a$, item~(8.A) of Theorem~\ref{thm3.30} and item~\ref{lem5.2.2} of Lemma~\ref{lem:spectralMP}	(applied to $\mathcal J$) give $u_Q>0$ in the
interior of $\Sigma_{l,\omega}$. Hence $I_Q>0$ by~\eqref{kappapos}.
%

Put
\[
\mu_\beta:=\int_0^{\overline{r}}\sin r\,\sin\rho_{\be_+}(r)\,dr,\qquad \zeta_\beta:=\int_0^{\overline{r}}\cos r\,\cos\rho_{\be_+}(r)\,dr.
\]
Since $u_Q(\by_+)>0$ and $\partial_Q\overline r=-u_Q(\by_+)\tan\theta_{\a_+}$,
item~\ref{3.30-8} of Theorem~\ref{thm3.30} shows that the contribution of $\a_+$ to $\mathcal A_Q$ is non-positive. Thus~\eqref{C1eq} and~\eqref{C0eq} give
%
\begin{equation}\label{AQ}
\frac{\mathcal A_Q}{2}\leq-\mu_\beta-q\,\zeta_\beta.
\end{equation}
Here $\mu_\beta,\zeta_\beta>0$ by item~\ref{3.30-7} of Theorem~\ref{thm3.30}.

Let $\lambda=\theta_{\be_+}/\overline r$ be the pitch of the helicoid in
Lemma~\ref{lemBarrierDown}, and let $\mu_0,\zeta_0$ be the integrals defining
$\mu_\beta,\zeta_\beta$ with $\rho_{\be_+}(r)$ replaced by $\lambda r$.
By~\eqref{barrierDown}, $\mu_\beta\ge \mu_0>0$ and $0<\zeta_\beta\le \zeta_0$.
Since $m=\tan\overline r\,\cot\theta_{\be_+}$, integrating the derivatives
of $\sin r\cos(\lambda r)$ and $\cos r\sin(\lambda r)$ gives
\[
\zeta_0-\lambda \mu_0
=\sin\overline r\cos\theta_{\be_+}
=m\cos\overline r\sin\theta_{\be_+}
=m(\lambda \zeta_0-\mu_0).
\]
Thus $\zeta_0+m\mu_0=\lambda(\mu_0+m\zeta_0)$, and
\eqref{bordeterm}, \eqref{uy} and~\eqref{drbar} give
\[
\frac{\cos\overline s\,(\zeta_0b_\omega+\mu_0b_l)}
     {u_l(\by_+)\cos\theta_{\a_+}}
=(\mu_0+m\zeta_0)\left(\tan\theta_{\a_+}
 -\lambda\,\frac{\sin\overline r}{\sin\theta_{\be_+}}\tan\omega\right).
\]
By~\eqref{ThetaPosBound} and convexity of $\tan$ on $[0,\pi/6]$, 
we have $\tan\omega\leq\frac{6\omega}{\pi}\tan\frac{\pi}{6}	<2\sqrt3-3<\frac12$.
By concavity of $\sin$ on $[0,\pi/2]$ and convexity	of $\tan$ on $[0,\pi/4]$, we have $\sin\theta_{\be_+}\geq 2\theta_{\be_+}/\pi$ and $\tan\overline r\leq 4\overline r/\pi$ (recall that $\overline r<\pi/4$ by item~\ref{normalcierre-3} of Lemma~\ref{normalcierre}). Hence,
%
\[
\lambda\,\frac{\sin\overline r}{\sin\theta_{\be_+}}\tan\omega
=\cos\overline r\,
  \frac{\theta_{\be_+}}{\sin\theta_{\be_+}}\,
  \frac{\tan\overline r}{\overline r}\tan\omega
<\cos\overline r<\tan\theta_{\a_+},
\]
where the last inequality is item~\ref{normalcierre-1} of
Lemma~\ref{normalcierre}. Hence $\zeta_0b_\omega+\mu_0b_l>0$.
As $b_l>0$, we obtain
$\mu_\beta/\zeta_\beta\ge \mu_0/\zeta_0>-q$. By~\eqref{AQ}, $\mathcal A_Q<0$,
which proves~\eqref{IQAQ} and hence $\dot\Theta(\tau_0)>0$.

Therefore $\Theta$ has a single zero $\tau_0$, and by the first paragraph the doubled fundamental disks of $\Sigma^*$ and of $\xi_{2,1}$ are both the normalized surface $\Sigma^*_{l,\omega}$ with $(l,\omega )=\Xi (\tau_0)$. 
Applying the symmetries of $D_{4h}$ to this common disk,
we conclude that $\Sigma^*=\xi_{2,1}$.

\section{Appendix: Convex curves and domains in $\mathbb{S}^2$}\label{appSphericalCurves}

Let $c$ be a $\mathcal C^2$ arc of $\esf^2$ parameterized by arc length, with unit normal $n$ and geodesic curvature $\kappa_g$, so that $c''=-c+\kappa_g\, n$ and $n'=-\kappa_g\, c'$; thus ${\rm Length}(n)=\int|\kappa_g|$. The tangent great circle of $c$ at $c(t)$ is $\{\meta{\cdot}{n(t)}=0\}$.

\begin{lemma}\label{Embeddedness2}
Let $c\colon[0,1]\to\esf^2$ be a regular $\mathcal C^2$ arc whose
geodesic curvature is nonzero in $(0,1)$; it may vanish at its
endpoints. Let $\varepsilon\in\{-1,1\}$ be the sign of the
geodesic curvature of $c$ in $(0,1)$, and let $n$ be its unit normal. If
\[
 \operatorname{Length}(c)\le\pi/2,\qquad
 \operatorname{Length}(n)\le\pi,
\]
then $c$ is an embedding, and:
\begin{enumerate}
\item For every $t\in[0,1]$, the tangent great circle $T_t$ at $c(t)$
meets the arc only at $c(t)$; moreover, $\varepsilon\meta{c(s)}{n(t)}>0$ for $s\neq t$.
\item The arc and the minimizing geodesic joining its endpoints
bound a convex disk contained in an open hemisphere.
\item If moreover ${\rm Length}(n)<\pi/2$, let $p_0=c(0)$, let $t_0$ be the unit tangent
vector of $c$ at $p_0$, and $n_0=n(0)$. Then $\meta{c}{p_0}>0$ on $[0,1]$, and for
$t\in(0,1]$ the tangent great circle $T_t$ contains none of the points $\pm t_0$,
$\pm n_0$. Consequently, the functions
\[
B=\frac{\meta{c}{t_0}}{\meta{c}{p_0}},	\qquad
C=\frac{\meta{c}{n_0}}{\meta{c}{p_0}}
\]
satisfy $B(0)=C(0)=0$, $B'>0$ on $[0,1]$ and $\varepsilon C'>0$ on $(0,1]$.
The same holds for the reversed arc, from $c(1)$.
\end{enumerate}
\end{lemma}
\begin{proof}
Parameterize $c$ by arc length on $[0,L]$, where $L={\rm Length}(c)\leq\pi/2$; this
does not change the assertions. Fix $t\in[0,L]$ and put $a(s)=\meta{c(s)}{n(t)}$,
$e(s)=\meta{n(s)}{n(t)}$. The Frenet equations give $a''+a=\kappa_g\, e$, with
$a(t)=a'(t)=0$; hence
\[
a(s)=\int_t^s\sin(s-\sigma)\,\kappa_g(\sigma)\,e(\sigma)\,d\sigma .
\]
Let $s>t$; the case $s<t$ follows by reversing the parameterization
of $c$ while keeping the same unit normal $n$.
Let $\mathcal K(\sigma)=\int_t^\sigma|\kappa_g|$ be the length of
$n|_{[t,\sigma]}$. Then $0<\mathcal K(\sigma)\leq\pi$ for $\sigma\in(t,s]$. 
As the spherical distance between $n(t)$ and $n(\sigma)$ is at most 
$\mathcal{K}(\sigma)$, we get $e(\sigma)\geq\cos \mathcal K(\sigma)$. As $\varepsilon\kappa_g=|\kappa_g|=\mathcal K'$ and
$\sin(s-\sigma)\geq 0$, an integration by parts gives
\[
\varepsilon\, a(s)\geq\int_t^s\sin(s-\sigma)\,\bigl(\sin \mathcal K\bigr)'(\sigma)\,d\sigma
=\int_t^s\cos(s-\sigma)\,\sin \mathcal K(\sigma)\,d\sigma>0,
\]
because $0<\mathcal K(\sigma)<\pi$ and $\cos(s-\sigma)>0$ for every $\sigma\in(t,s)$.
Thus $\varepsilon\meta{c(s)}{n(t)}>0$ for $s\neq t$. In particular $c(s)\neq c(t)$, so
$c$ is an embedding, and item~1 is proved.

For item~2, let $G$ be the great circle through $c(0)$ and $c(L)$, which are not
antipodal, as their distance is at most $\pi/2$. The arc meets $G$ only at its end
points. Otherwise $G$ contains three points of the arc; as their mutual distances are at
most $\pi/2$, they lie in an arc of $G$ of length at most $\pi/2$, and the middle one,
$c(t_1)$, separates the other two on it. By item~1, $G\neq T_{t_1}$, so the other two points lie on opposite sides of $T_{t_1}$, contrary to item~1. 
Since $c([0,L])$ meets $G$ only at $c(0),c(L)$, $c((0,L))$ lies in one of the open hemispheres bounded by $G$; let $H$ be its closure, and let $E_t=\{\varepsilon\meta{\cdot}{n(t)}\geq 0\}$ for $t\in[0,L]$. The set
\[
D=H\cap\bigcap_{t\in[0,L]}E_t
\]
is an intersection of closed hemispheres, and it contains the minimizing geodesic joining any two of its points that are not antipodal. 

We claim that $D$ contains no pair of antipodal points: If $p,-p\in D$ then $p,-p\in H\cap E_0$ and thus, $p,-p$ both lie in $\partial H=G$ and in $\partial E_0=T_0$. Note that $G\neq T_0$, as $c(L)\in G\setminus T_0$. As $c(0)\in G\cap T_0$, then $\{ p,-p\}=G\cap T_0=\{ \pm c(0)\}$. Applying item~1 to $T_L$ we obtain $\varepsilon \langle c(0),n(L)\rangle >0$, and thus, $-c(0)\notin E_L$. This proves our claim.

The preceding argument also shows that $G\cap T_0\cap T_L=\varnothing$. Let $v$ be the inward unit normal of $H$ and put $h=v+\varepsilon n(0)+\varepsilon n(L)$. For every $p\in D$, the three terms in $\meta{p}{h}$ are non-negative and cannot vanish simultaneously. Hence $D$ lies in the open hemisphere $H_h^+:=\{\meta{\cdot}{h}>0\}$.

By item~1 and the definition of $H$, $D$ contains the arc $c$, which is not contained in a great circle. Thus the central projection $p\in H_h^+\mapsto p/\meta{p}{h}\in \{ x\in \mathbb{R}^3\, : \, \langle x,h\rangle =1\}$ maps homeomorphically $D$ onto a compact
convex planar set with nonempty interior. Consequently, $D$ is a closed disk whose boundary is a Jordan curve.

Since $c(t)\in D\cap T_t$ for every $t\in[0,L]$, the arc $c$ is contained in $\partial D$.
By convexity of $D$, the segment $[c(0),c(L)]$ is contained in $D\cap G$, hence also in $\partial D$. Since $c([0,L])\cup [c(0),c(L)]$ is itself a Jordan curve, it coincides with $\partial D$. This proves item~2.

%

For item~3, note that $d(p_0,c(t))<t\leq L\leq\pi/2$ for every $t\in(0,L]$,	since equality in the first inequality would imply that $c|_{[0,t]}$ is a geodesic.
Hence $\meta{c(t)}{p_0}>0$ for every $t\in[0,L]$.
	
Moreover, since ${\rm Length}(n)<\pi/2$, the spherical distance between $n(t)$ and $n_0$ is smaller than $\pi/2$, so $\meta{n(t)}{n_0}>0$ for every $t\in[0,L]$. In particular, no tangent great circle $T_t$ contains $\pm n_0$. Suppose now that $T_t$ contains $t_0$ for some $t\in (0,L]$, that is, $\meta{n(t)}{t_0}=0$. Then, in the orthonormal basis $\{p_0,t_0,n_0\}$, we can write $n(t)=\lambda p_0+\mu n_0$, where $\mu=\meta{n(t)}{n_0}>0$. Furthermore, applying item~1 to the tangent great	circles $T_t$ and $T_0$, respectively, we obtain $\varepsilon\lambda	=\varepsilon\meta{p_0}{n(t)}>0$, $\varepsilon\meta{c(t)}{n_0}>0$.
Together with $\meta{c(t)}{p_0}>0$, these inequalities give
\[
0=\varepsilon\meta{c(t)}{n(t)}
=\varepsilon\lambda\meta{c(t)}{p_0}
+\mu\varepsilon\meta{c(t)}{n_0}>0,
\]
a contradiction. Thus $T_t$ contains neither $t_0$ 	nor $-t_0$ for $t\in(0,L]$.
	
It remains to prove the monotonicity of the functions $B,C$. Orient $\R^3$ so that $\{p_0,t_0,n_0\}$ is a positive orthonormal basis. Then $n=c\times c'$, $p_0\times t_0=n_0$ and $p_0\times n_0=-t_0$. Differentiating the above quotients, we obtain on $[0,L]$ that
\[
B'=
\frac{\meta{c\times c'}{p_0\times t_0}}
{\meta{c}{p_0}^2}
=\frac{\meta{n}{n_0}}{\meta{c}{p_0}^2}>0, \qquad 
C'=
\frac{\meta{c\times c'}{p_0\times n_0}}
{\meta{c}{p_0}^2}
=-\frac{\meta{n}{t_0}}{\meta{c}{p_0}^2}.
\]

Since $T_t$ does not contain $t_0$ for $t\in(0,L]$, the continuous function $C'$ has constant nonzero sign on $(0,L]$. As $C(0)=0$ and $\varepsilon C(t)>0$ for $t\in(0,L]$ by item~1, we conclude that $\varepsilon C'>0$ on $(0,L]$.
	
The reversed arc satisfies the same hypotheses, so the same conclusions hold for it.
This proves item~3.
\end{proof}

\section*{Use of AI tools}
During the preparation of this work, the authors used Claude (Anthropic) and
ChatGPT/Codex (OpenAI) to assist with the checking of proof arguments, with language editing, and with the preparation of \LaTeX{} code and figures.

\section*{Acknowledgements}
We are very grateful to José A. Gálvez and Antonio Ros for multiple suggestions and discussions.

Jos\'e M. Espinar is partially supported by MINECO/\allowbreak MICINN/\allowbreak FEDER grant no.\ PID2024-\allowbreak160586NB-I00.
Joaqu\'in P\'erez is partially supported by MINECO/\allowbreak MICINN/\allowbreak FEDER grant no.  PID2023-\allowbreak150727NB-I00. Both Jos\'e M. Espinar and Joaqu\'in P\'erez are partially supported by the ``Maria de Maeztu'' Excellence Unit IMAG, reference CEX2020-001105-M, funded by
\allowbreak MCINN/AEI/10.13039/501100011033/CEX2020-001105-M.

\vspace{.3cm}
\par\noindent
{\sc Jos\'e M. Espinar:} jespinar@ugr.es \qquad ORCID: 0000-0003-1323-6648\\
{\sc Joaqu\'\i n P\'{e}rez:} jperez@ugr.es\qquad ORCID:	0000-0003-1877-8884\\
Affiliation of both authors: 
{\begin{center}
\sc Department of Geometry and Topology and Institute of Mathematics (IMAG)\\ 
University of Granada, 18071, Granada, Spain
\end{center}}
											
\bibliographystyle{plain}
\bibliography{bill}
											
\end{document}